\documentclass[a4paper,11pt,reqno]{amsart}

\usepackage[margin=25mm,marginparwidth=2cm]{geometry}
\usepackage[T1]{fontenc}
\usepackage[USenglish]{babel}
\usepackage{lmodern,microtype}
\usepackage{mathtools,amssymb}
\usepackage[shortlabels]{enumitem}
\usepackage{tikz}
\usepackage[hidelinks]{hyperref}
\usepackage[capitalise,noabbrev]{cleveref}
\usepackage{dsfont}

\usetikzlibrary{intersections,arrows.meta}
\colorlet{figblue}{blue!70!black}
\colorlet{figred}{red!70!black}
\colorlet{figorange}{orange!85!red}

\setlist[enumerate]{label=(\roman*)}

\numberwithin{equation}{section}

\theoremstyle{plain}
\newtheorem{theorem}{Theorem}[section]
\newtheorem{lemma}[theorem]{Lemma}
\newtheorem{corollary}[theorem]{Corollary}
\newtheorem{proposition}[theorem]{Proposition}
\newtheorem{conjecture}[theorem]{Conjecture}
\theoremstyle{remark}
\newtheorem{remark}[theorem]{Remark}
\crefname{conjecture}{Conjecture}{Conjectures}

\makeatletter
\renewcommand{\paragraph}{%
  \if@noskipsec\leavevmode\par\nobreak\vskip\smallskipamount\@nobreaktrue\fi
  \@startsection{paragraph}{4}{\z@}{\medskipamount}{-\fontdimen2\font}%
    {\normalfont\bfseries}%
}
\makeatother

\newcommand{\R}{\mathds{R}}
\newcommand{\Z}{\mathds{Z}}
\newcommand{\cH}{\mathcal{H}}
\newcommand{\cF}{\mathcal{F}}
\newcommand{\cW}{\mathcal{W}}
\newcommand{\Ntop}{N_{\mathrm{top}}}
\newcommand{\Naff}{N_{\mathrm{aff}}}
\newcommand{\face}[1]{\Delta(#1)}
\newcommand{\defeq}{\coloneqq}
\newcommand{\ind}[1]{\boldsymbol{1}\{#1\}}  
\newcommand{\tvk}{\kappa_q} 
\newcommand{\rerr}{\rho_n}  
\DeclareMathOperator{\Prob}{\mathbb{P}}
\DeclareMathOperator{\Ex}{\mathbb{E}}
\DeclareMathOperator{\skel}{skel}
\DeclareMathOperator{\inte}{int}
\DeclareMathOperator{\dist}{dist}
\DeclareMathOperator{\sd}{sd}
\DeclareMathOperator{\sgn}{sgn}
\DeclareMathOperator{\conv}{conv}
\DeclareMathOperator{\aff}{aff}
\DeclareMathOperator{\Bin}{Bin}
\DeclareMathOperator{\disc}{disc}
\DeclareMathOperator{\hit}{hit}
\DeclareMathOperator{\real}{real}
\DeclareMathOperator{\supp}{supp}
\DeclarePairedDelimiter{\abs}{\lvert}{\rvert}
\DeclarePairedDelimiter{\norm}{\lVert}{\rVert}

\newcommand{\proofcase}[1]{\par\medskip\noindent\textit{#1}\enspace}
\newcommand{\proofsubcase}[1]{\par\smallskip\noindent\textit{#1}\enspace}

\title{Topological Tverberg theorems with tolerance}
\hypersetup{
  pdftitle={Topological Tverberg theorems with tolerance},
  pdfkeywords={Tverberg partitions, tolerance, topological combinatorics, equivariant gluing}
}

\author[Kim]{Minki Kim}\address{Gwangju Institute of Science and Technology, Gwangju 61005, Republic of Korea}\email{minkikim@gist.ac.kr}

\author[Lopez]{Aleksey Lopez}\address{University of Michigan, Ann Arbor, MI 48109, United States}
\email{lopezag@umich.edu}

\author[Seo]{Jaehyeon Seo}\address{Yonsei University, Seoul 03722, Republic of Korea}\email{jaehyeonseo@yonsei.ac.kr}

\author[Sober\'on]{Pablo Sober\'on}\address{Baruch College, City University of New York, One Bernard Baruch Way, New York, NY 10010, United States} 
\email{psoberon@gc.cuny.edu}

\thanks{The research of M.~Kim is supported by a grant(RS-2025-00555526) from the National
Research Foundation of Korea(NRF) funded by the Ministry of Science and ICT(MSIT) of the Korean Government and GIST Research Project grant funded by the GIST in 2026.
The research of J.~Seo is supported by Samsung STF Grant SSTF-BA2201-02 and the National Research Foundation of Korea (NRF) grant MSIT NRF-2022R1C1C1010300.
The research of P.~Sober\'on is supported by NSF CAREER grant DMS-2237324 and a PSC-CUNY Track 1 award.}



\begin{document}

\begin{abstract}
We study the topological version of Tverberg's theorem with tolerance. Namely, for integers $r\geq2$, $d\geq1$, and $t\geq0$, we give upper bounds on the minimum positive integer $N=N_{\mathrm{top}}(r,d,t)$ such that the following holds: for every continuous map from a simplex with $N$ vertices to $\R^d$, the vertices of the simplex can be partitioned into $r$ parts so that, even after the removal of any $t$ vertices, the images of the faces spanned by the remaining vertices of each part have a point in common. We extend known results for affine maps by showing that $N\leq (t+1)(r-1)(d+1)+1$ when $t$ is small and $r$ is a prime power, and that $N = rt+\Theta_{r,d}(t^{1/2 - 1/(2d)})$ when $r$ and $d$ are fixed and $t \to \infty$. We also prove colorful versions of both cases.
\end{abstract}

\maketitle


\section{Introduction}
\label{sec:intro}

Tverberg's theorem~\cite{Tverberg} states that any $(r-1)(d+1)+1$ points in $\R^d$ can be partitioned into $r$ parts whose convex hulls have a common point, and this number is optimal; the case $r=2$ is Radon's theorem~\cite{Radon}.
Equivalently, consider the points as the images of the vertices of a simplex under an affine map $f$ to $\R^d$.
Then $f$ maps the face spanned by any set of vertices onto the convex hull of their images, so Tverberg's theorem asks for a partition of the vertices into $r$ parts such that the images of the faces spanned by the parts have a common point.
This formulation extends naturally to every continuous map $f$, and the resulting question is known as the topological Tverberg problem.
The tolerance versions ask for the existence of partitions that have this property even after any $t$ vertices are deleted.

For a finite set $V$, let $\Delta(V)$ denote the standard simplex with vertex set $V$, and for $A\subseteq V$ let $\Delta(A)$ be the face spanned by $A$, with $\Delta(\varnothing)=\varnothing$.
For a continuous map $f\colon\Delta(V)\to\R^d$, a \emph{Tverberg $r$-partition with tolerance $t$} of $V$ for $f$ is a partition $V=A_1\sqcup\cdots\sqcup A_r$ such that
\begin{equation}\label{eq:tolerance}
 \bigcap_{i=1}^r f\bigl(\Delta(A_i\setminus Y)\bigr)\ne\varnothing
 \qquad\text{for every }Y\subseteq V\text{ with }\abs{Y}\le t.
\end{equation}
For a partition $V=A_1\sqcup\cdots\sqcup A_r$ and $Y\subseteq V$, we say that deleting $Y$ \emph{destroys the intersection} if $\bigcap_{i=1}^r f(\Delta(A_i\setminus Y))=\varnothing$.
Let $\Ntop(r,d,t)$ (respectively, $\Naff(r,d,t)$) denote the minimum $\abs{V}$ that guarantees the existence of a Tverberg $r$-partition with tolerance $t$ of $V$ for every continuous (respectively, affine) map $f\colon\Delta(V)\to\R^d$.
Since every affine map is continuous, $\Naff(r,d,t)\le\Ntop(r,d,t)$.
Throughout the paper, $r\geq2$, $d\geq1$, and $t\geq0$ are integers.

The problem of bounding $\Naff(r,d,t)$ is well studied, as described below.  The main goal of this manuscript is to prove new bounds for $\Ntop(r,d,t)$, which has not been studied except for $t=0$.  We separate our results into two scenarios: results for small values of $t$ and large values of $t$.

Tolerance for affine maps was introduced by Larman~\cite{Larman}, who proved $\Naff(2,d,1)\le2d+3$.
Confirming a conjecture of Garc\'ia-Col\'in~\cite{GarciaColin}, Sober\'on and Strausz~\cite{SS} proved that $\Naff(r,d,t)\le(t+1)(r-1)(d+1)+1$, saving $t$ vertices over the trivial bound $(t+1)((r-1)(d+1)+1)$ obtained from considering $t+1$ disjoint blocks of size $(r-1)(d+1)+1$ and applying Tverberg's theorem to each.
Sober\'on~\cite{SoberonEqual} also established an affine colorful Tverberg theorem with tolerance and equal barycentric coefficients.
For fixed $r$ and $d$, Garc\'ia-Col\'in, Raggi, and Rold\'an-Pensado~\cite{GCR} proved a surprising upper bound: $\Naff(r,d,t)=rt+o_{r,d}(t)$ using a Ramsey-type argument.  The leading term does not involve the dimension. Sober\'on~\cite[Theorem~3.1]{SoberonRandom} improved the error term to $O_{r,d}\bigl(\sqrt{(t+1)\log(t+2)}\bigr)$ using a random-choice argument.
Recently, using discrepancy theory, Lopez and Sober\'on~\cite[Theorem~1]{LopezSoberon} determined the exact order of the affine error term: $\Naff(r,d,t)=rt+\Theta_{r,d}(t^{1/2-1/(2d)})$ for fixed $r,d\ge2$.

For continuous maps, the case $t=0$ already behaves differently: the classical topological Tverberg bound $\Ntop(r,d,0)\le(r-1)(d+1)+1$ holds when $r$ is a prime power~\cite{BajmoczyBarany,BSS,Ozaydin,Volovikov}, but fails when $r$ is not a prime power and $d$ is sufficiently large~\cite{BFZ,Frick,MabillardWagner}.
Nevertheless, $\Ntop(r,d,0)$ is always finite: if $q\ge r$ is a prime power, then $\Ntop(r,d,0)\le(q-1)(d+1)+1$, since the parts of a Tverberg $q$-partition can be merged into $r$ groups.
When $r$ is a prime power, the trivial bound $\Ntop(r,d,t)\le(t+1)((r-1)(d+1)+1)$ can be obtained by the same block construction.
Sober\'on~\cite[Problem~6.3]{SoberonRandom} asked whether the bound of Sober\'on and Strausz also holds for continuous maps, and B\'ar\'any and Sober\'on~\cite{BaranySoberon} noted that the topological problem with tolerance remains open even for $t=1$.

We first answer this question when $r$ is a prime power and $rt \leq (r-1)(d+1)$.  We also establish a colorful version.
Here, if $V$ is partitioned into color classes of $r$ vertices each, a \emph{rainbow partition} of $V$ is a partition $V=A_1\sqcup\cdots\sqcup A_r$ in which each part contains exactly one vertex of every color, and we write $v_{a,i}$ for the vertex of color $a$ in $A_i$.

\begin{theorem}\label{thm:small}
Let $r,d,t$ be integers such that $r$ is a prime power, $d\ge1$, and $t\geq0$.
\begin{enumerate}
\item\label{it:small-rt-bdd} If $rt\le(r-1)(d+1)$, then $\Ntop(r,d,t) \leq (t+1)(r-1)(d+1)+1$.
\item\label{it:small-rainbow} Let $V$ be a finite set, and let $f\colon\Delta(V)\to\R^d$ be a continuous map.
    If $rt\le(r-1)d$ and $V$ is partitioned into at least $(t+1)(r-1)d+1$ color classes of $r$ vertices each, then $V$ admits a rainbow partition that survives the deletion of any $t$ whole color classes with equal barycentric coefficients.
    That is, for every set $I$ of at most $t$ colors, there exist nonnegative real numbers $\lambda_a$, indexed by the colors $a$, with $\sum_a\lambda_a=1$ and $\lambda_a=0$ for all $a\in I$ such that
\[
 f\!\left(\sum_a\lambda_a v_{a,1}\right)
 =\cdots=
 f\!\left(\sum_a\lambda_a v_{a,r}\right).
\]
\end{enumerate}
\end{theorem}

Since $(r-1)(d+1)\ge r$, $\Ntop(r,d,1)\leq 2(r-1)(d+1)+1$ holds for all $d\geq1$ and prime power $r\geq2$. Note also that the $t=0$ case of Part~\ref{it:small-rainbow} recovers the topological equal-coefficient theorem of Blagojevi\'c, Frick, and Ziegler~\cite[Theorem~8.1]{BFZ}.

The proof of \Cref{thm:small} is based on the inductive gluing argument by Kim and Lew~\cite[Section~6.2]{KimLew}.
Given a partition $V=A_1\sqcup\cdots\sqcup A_r$, Kim and Lew call $C\subsetneq V$ a \emph{Tverberg center} if, for every $v\in V\setminus C$, the partition of $C\cup\{v\}$ induced by $A_1,\ldots,A_r$ is a Tverberg $r$-partition, and they show that every affine map $f\colon\Delta(V)\to\R^d$ with $\abs{V}>(r-1)(d+1)$ admits a partition with a Tverberg center of size $(r-1)(d+1)$~\cite[Theorem~1.10]{KimLew} (see \Cref{rem:center-known}).
Only the induced partition $C=C_1\sqcup\cdots\sqcup C_r$ with $C_i\defeq A_i\cap C$ matters: each outside vertex $v$ merely needs some part $C_j$ such that adding $v$ to $C_j$ gives a Tverberg $r$-partition of $C\cup\{v\}$, and these choices are independent.
We call such a partition of $C$ a \emph{universal center} of~$f$ (\Cref{app:counterexample}); thus $(C_1,\ldots,C_r)$ is a universal center if and only if $C$ is a Tverberg center of some partition of $V$ extending it.
Frick asked whether the Tverberg center theorem extends to continuous maps; Kim and Lew~\cite[Conjecture~7.2]{KimLew} formulated this question as a conjecture for prime powers $r$.
In our terms, it asserts that every continuous map $f\colon\Delta(V)\to\R^d$ with $\abs{V}\ge(r-1)(d+1)+2$ has a universal center of size $(r-1)(d+1)$.
We show that this conjecture fails for $r=d=2$ and, for every prime power $r$, in infinitely many dimensions.
In fact, \Cref{thm:counterexamples}\ref{it:counterex-large} covers every $r\ge2$.

\begin{theorem}\label{thm:counterexamples}
\leavevmode
\begin{enumerate}
\item\label{it:counterex-rd2} For $r=d=2$, there is a continuous map $f\colon\Delta(V)\to\R^2$ with $\abs{V}=8$ that has no universal center of size $3$.
\item\label{it:counterex-large} Let $r\ge2$ and $k\ge2$ with $(r,k)\neq(2,2)$, put $d\defeq rk$, and let $\ell\defeq(r-1)k((r-1)k+1)^{r-1}$.
For every finite set $V$ with $\abs{V}\ge\ell^8$, there is a continuous map $f\colon\Delta(V)\to\R^d$ that has no universal center of size $(r-1)(d+1)$.
\end{enumerate}
\end{theorem}

We present the constructions for \Cref{thm:counterexamples} in \Cref{app:counterexample,app:family}. Part~\ref{it:counterex-rd2} is \Cref{prop:planar} and \ref{it:counterex-large} is \Cref{thm:family}. A brief description of the constructions is provided in Section~\ref{subsec:overview}.
We did not optimize the bound \(\ell^8\) in~\ref{it:counterex-large}.
Despite these counterexamples, \Cref{thm:small} can still be proved by a gluing argument that replaces the universal center argument with a weaker structure that does exist for every equivariant map.
The key point is to count valid vertex--label extension pairs in $(V\setminus C)\times[r]$ and then permute the $r$ labels of an inductively constructed partition with tolerance $t-1$ on $V\setminus C$ uniformly at random. 
Having more than $rt$ valid vertex--label pairs still guarantees at least $t+1$ agreements at distinct vertices.

When $d$ and $r$ are fixed and $t$ is large, we prove the following analogue of the result by Lopez and Sober\'on~\cite[Theorem~1]{LopezSoberon}.

\begin{theorem}\label{thm:asymptotic}
For fixed $r \geq 2$ and $d \geq 1$, and every continuous map $f\colon\Delta(V)\to\R^d$ on
$n \defeq \abs{V} \geq r$ vertices, there is a Tverberg $r$-partition of $V$ with tolerance $t$ for every integer $t$ satisfying
\[
  t<\frac{n}{r}-C_{r, d}n^{1/2 - 1/(2d)}.
\]
For every fixed $r\ge2$ and $d\ge1$, as $t \to \infty$,
\begin{equation}\label{eq:asymptotic}
  \Ntop(r,d,t) = rt+\Theta_{r,d}\bigl(t^{1/2 - 1/(2d)}\bigr).
\end{equation}
\end{theorem}

For $d=1$, Mulzer and Stein~\cite[Corollary~2.2 and Theorem~2.4]{MulzerStein2014} give the exact affine count $rt+2r-1$. The same upper bound holds for continuous maps: order the vertices by their images, breaking ties arbitrarily, and apply the affine result to their distinct ranks. After any deletion, a common rank in the surviving intervals maps under monotone interpolation to a value in each surviving face image, by continuity. For $d\ge2$, the lower bound follows from $\Naff(r,d,t)\le\Ntop(r,d,t)$ and the affine examples of Lopez and Sober\'on~\cite[Theorem~1]{LopezSoberon}.
Our upper bound also applies to partitions of hyperplanes with tolerance.
Lopez and Sober\'on~\cite{LopezSoberon} denote by $N_{\mathrm{hyp}}(t,d,r)$ the hyperplane tolerance number, with the order of arguments reversed relative to ours, and we keep their notation.

\begin{corollary}\label{cor:sharp-hyperplanes}
We have $N_{\mathrm{hyp}}(t,d,r)\le\Ntop(r,d,t)$. In particular, for fixed $r,d\ge2$ it is at most $rt+O_{r,d}(t^{1/2 - 1/(2d)})$ as $t\to\infty$.
\end{corollary}

\begin{proof}
For a nonempty family $Y$ of hyperplanes, its regression hull $D(Y)$ consists of the points from which every closed ray meets or is parallel to a member of $Y$.
This is the region of regression depth at least one, which is contractible by Schnider and Sober\'on~\cite[Lemma~23]{SchniderSoberon}.
Index the vertices of a simplex by the hyperplanes and send each vertex to a point of its hyperplane.
Extend the map over the faces in increasing order of dimension.
On the boundary of $\Delta(Y)$ the map already takes values in $D(Y)$, since $D(Z)\subseteq D(Y)$ whenever $Z\subseteq Y$. Contractibility gives an extension over $\Delta(Y)$ with image in $D(Y)$.
A partition with tolerance for the resulting map therefore gives intersecting regression hulls after every allowed deletion.
The second statement follows from~\eqref{eq:asymptotic}.
This improves the upper bound in~\cite[Theorem~2]{LopezSoberon} by removing the factor $\sqrt{\log(t+1)}$ from the error term.
\end{proof}

Suppose the vertices come in color classes of size $r$, and require each part to contain exactly one vertex of every color. Let $p_r\defeq\sum_{j=1}^r(-1)^{j+1}/j!$ denote the probability that a uniform permutation of $[r]$ has a fixed point.
For fixed $r, d \geq 2$, \Cref{thm:colored-large} shows that the following numbers of color classes suffice.
\begin{itemize}
 \item $t+\Theta_{r,d}(t^{1/2 - 1/(2d)})$ for individual vertex deletions, giving the same order of error in the total vertex count as in \eqref{eq:asymptotic}.
 \item $rt+O_{r,d}(t^{1/2 - 1/(2m)})$ for whole-class deletions with equal barycentric coefficients, when $r$ is a prime power and $m\defeq(r-1)d$.
 \item $p_r^{-1}t+O_{r,d}(t^{1/2 - 1/(2(q-1)(d+1))})$ for ordinary intersections after whole-class deletions, where $q$ is the least prime power at least $r$. The leading coefficient matches Sober\'on's affine bound~\cite[Theorem~4.2]{SoberonRandom} and is optimal for $r\le d+1$~\cite[Theorem~1.3]{SarkarSoberon}.
\end{itemize}

\subsection{Proof overview}
\label{subsec:overview}

\paragraph{Small tolerance: equivariant gluing}
The proof of \Cref{thm:small} adapts the inductive gluing argument of Kim and Lew.
For the affine version, they glue a universal center to a Tverberg partition of the remaining vertices with tolerance $t-1$, obtained by induction.
Since universal centers of size $(r-1)(d+1)$ may not exist, we glue a weaker object instead.
The key point is that we use the equivariant obstruction locally, as certificates attached to individual labeled partitions, rather than only to produce a single Tverberg partition.
We describe the setting of \Cref{thm:small}\ref{it:small-rt-bdd}, where $r=p^a$ and labeled partitions of $V$ with parts indexed by $G\defeq(\Z/p\Z)^a$ are the facets of the join $G^{*V}$. Part~\ref{it:small-rainbow} is identical with color classes in place of vertices, and both are instances of \Cref{lem:gluing}.
\begin{itemize}
\item \emph{Certificates.}
Call a labeled partition of $(r-1)(d+1)+1$ vertices \emph{marked} if, after a generic approximation, the equivariant test map cannot be extended over the corresponding simplex without hitting the diagonal. Marked partitions are Tverberg partitions.
Volovikov's lemma~\cite[Lemma]{Volovikov} implies that every set of $(r-1)(d+1)+1$ vertices carries a marked partition, and an extension argument shows that marked partitions never occur alone. If a vertex--label pair is added to a marked $\tau$, then removing some vertex of $\tau$ gives another marked partition.
\item \emph{Many extensions.}
Fix a marked $\tau$ and add each of the $r\cdot t(r-1)(d+1)$ outside vertex--label pairs in turn.
By the pigeonhole principle over the $(r-1)(d+1)+1$ vertices of $\tau$, the same vertex $w$ is removed at least $rt$ times; this is where $rt\le(r-1)(d+1)$ is needed.
Hence $\sigma_0\defeq\tau\setminus\{w\}$ has at least $rt+1$ marked one-vertex extensions, counting $w$ itself.
Unlike for a universal center, these extensions may concentrate on a few vertices with several labels each.
\item \emph{Gluing by relabeling.}
By induction, the $t(r-1)(d+1)+1$ vertices outside $\sigma_0$ have a labeled partition $\sigma_1$ with tolerance $t-1$.
Shifting all labels of $\sigma_1$ by some $g\in G$ preserves $(t-1)$-tolerance by equivariance, and each extension agrees with exactly one of the $r$ shifts.
Hence some shift agrees with at least $t+1$ extensions, necessarily at distinct vertices, and gluing it to $\sigma_0$ gives a partition with tolerance $t$.
\end{itemize}
Only the $r$ shifts by $G$ are available, rather than all $r!$ permutations of the parts, because the test map is equivariant only with respect to~$G$.

\paragraph{Large tolerance: avoidance nets}
We now outline the proof of \Cref{thm:asymptotic}, which adapts the affine argument of Lopez and Sober\'on~\cite[Lemma~1]{LopezSoberon}.
For an affine map, if deleting $Y$ destroys the intersection of a partition $V=A_1\sqcup\cdots\sqcup A_r$, then separating the face images by half-spaces gives closed half-spaces $G_1,\ldots,G_r$ covering $\R^d$ such that $Y$ contains every vertex of $A_j$ whose image lies in $G_j$.
If every closed half-space contains about the same number of vertices from each part, then $\abs{Y}$ is at least about $n/r$, and the discrepancy of half-spaces gives the sharp error term.

For continuous maps there are no half-spaces to balance against, and we replace them by the fibers of a small family of labelings.
We view an $r$-partition as a labeling $\chi\in[r]^V$, and a deletion as replacing labels by $*$.
A partial labeling is \emph{bad} if its face images have no common point, and \emph{good} otherwise.
Following~\cite{GMRT}, an \emph{avoidance net} is a family $\cF\subseteq[r]^V$ of total labelings such that every bad partial labeling disagrees with some $g\in\cF$ wherever it is defined.
If deleting $Y$ makes $\chi$ bad, then $Y$ contains every vertex where $\chi$ agrees with such a $g$, so the fibers $g^{-1}(j)$ play the role of the $G_j$; compare~\eqref{eq:affine-count} with~\eqref{eq:net-count}.
Choose a prime power $q\ge r$ and put $\tvk\defeq(q-1)(d+1)$.
\begin{itemize}
\item \emph{Bad labelings are simple.}
By the topological Tverberg theorem for the prime power $q$ (\Cref{lem:bad-net}\ref{it:bad-net-good}), every $(\tvk+1)$-subset of $V$ has a good labeling, and all its extensions remain good.  Therefore bad labelings cannot fully $r$-shatter a set of size $(\tvk+1)$.
\item \emph{A small net.}
By a theorem of Gao, Ma, Rong, and Tran~\cite{GMRT} (\Cref{lem:avoidance}), there is an avoidance net $\cF$ with $\log\abs{\cF}=O(r\tvk\log^2(en/\tvk))$.
\item \emph{A random labeling.}
A uniformly random $\chi$ agrees with each $g\in\cF$ on about $n/r$ vertices, and a Chernoff bound with a union bound over $\cF$ gives~\eqref{eq:simple-breaking}.
\end{itemize}

To obtain the sharp error term in~\eqref{eq:asymptotic}, we round $\chi$ so that it is balanced on the fibers of all $g\in\cF$ at once.
Since these fibers may be complicated, we also count disjoint small Tverberg partitions avoided by $g$.
Once $\chi$ realizes such a partition, it forces a deletion at a vertex where $\chi$ and $g$ disagree.
In \Cref{sec:geometric-packing}, product Tverberg theorems, which are Tverberg-type theorems for maps on products of simplices~\cite{Simon,HMMZ}, show that the fibers are well packed away from these witnesses, which replaces the shatter function of half-spaces.
To our knowledge, this is the first application of nets for partial concept classes~\cite{AHHM,GMRT}, here the family of bad partial labelings, to Tverberg-type problems.

\paragraph{Counterexamples to the universal center conjecture}
A map has no universal center of size $(r-1)(d+1)$ if, for every partition $(C_1,\ldots,C_r)$ of a set $C$ of $(r-1)(d+1)$ vertices, some vertex $v\notin C$ \emph{blocks} it, that is, adding $v$ to any single part never gives a Tverberg $r$-partition of $C\cup\{v\}$.
For \Cref{thm:counterexamples}\ref{it:counterex-rd2}, only faces with at most three vertices matter, and we place the eight vertices on a line and map each edge onto an upper or a lower semicircle, chosen so that every partition of three vertices has a blocking vertex.
For \Cref{thm:counterexamples}\ref{it:counterex-large}, let $s\defeq(r-1)k$, so that $(r-1)(d+1)+1=r(s+1)$.
\begin{itemize}
\item \emph{Height.}
We map the faces with at most $s$ vertices into a hyperplane $H$ so that no $r$ pairwise disjoint such faces have a common image point, and the rest of $\Delta(V)$ into an open half-space bounded by $H$.
Then $r$ pairwise disjoint faces on $(r-1)(d+1)+1$ vertices have a common image point only if each has $s+1$ vertices, so it remains to block each partition with part sizes $s,s+1,\ldots,s+1$ by a vertex $v$ whose addition to the part of size $s$ gives faces with no common image point.
\item \emph{Insertions.}
We insert $r$ small disks near $H$ that meet in a single point and attach them to $r$ pairwise disjoint faces with $s$ vertices.
This changes by $\pm z$ the signed count of common image points of every $r$-tuple of faces with $s+1$ vertices containing these faces, one in each.
We choose the integers $z$ at random, and the Lov\'asz local lemma gives, for every partition of this type, a vertex $v$ whose $r$-tuple has vanishing signed count.
\item \emph{Disjunction.}
When $(r,k)\neq(2,2)$, the proof of the global disjunction theorem of Avvakumov, Mabillard, Skopenkov, and Wagner~\cite{AMSW} removes the common image points of every $r$-tuple with vanishing signed count without changing the map on $H$; this is where the condition on $(r,k)$ comes from.
\end{itemize}

\subsection{Notation}\label{subsec:notation}

For a positive integer $m$, let $[m]\defeq\{1,\ldots,m\}$.
For sets $A$ and $S$, we write $A^S$ for the set of maps $S\to A$.
For a map $h$ defined on a set $Z$ and a subset $S\subseteq Z$, we write $h|_S$ for the restriction of $h$ to $S$.
For a family $\cH$ of such maps, we put $\cH|_S\defeq\{h|_S:h\in\cH\}$ and call it the \emph{trace} of $\cH$ on $S$.
For a statement $P$, the indicator $\ind{P}$ equals $1$ if $P$ holds and $0$ otherwise.

We write $\log$ for the natural logarithm.
Subscripts on asymptotic notation and on constants indicate the parameters on which the constants depend.
For example, $O_{r,d}(\cdot)$, $\Theta_{r,d}(\cdot)$, and $o_{r,d}(\cdot)$ hide constants depending only on $r$ and $d$, and $C_{r,d}$ denotes such a constant.
We omit the subscripts when the dependence is clear from the context.
We write $X\lesssim Y$ if $X\le CY$ for a constant $C$ depending only on the parameters fixed in the surrounding argument.

\paragraph{Organization}
\Cref{sec:equivariant-gluing} proves \Cref{lem:gluing,thm:small}.
\Cref{sec:balancing} proves the random and rounding lemmas for assignments, which involve no geometry.
\Cref{sec:large-tolerance} develops the avoidance-net argument and proves \Cref{thm:asymptotic,cor:uniform}.
\Cref{sec:geometric-packing} proves the geometric packing bound (\Cref{sharp:packing}) that gives the sharp exponent.
\Cref{sec:colored-large} applies the rounding argument to prove \Cref{thm:colored-large}.
The proof of the rounding lemma (\Cref{lem:general-round}) is in \Cref{app:rounding-proof}, and explicit finite rainbow bounds are in \Cref{app:finite}.
The counterexamples of \Cref{thm:counterexamples} are constructed in \Cref{app:counterexample,app:family}.


\section{An equivariant gluing lemma}
\label{sec:equivariant-gluing}

Let $a$ be a positive integer, and let $p$ be a prime.
Set
\[
 r\defeq p^a \qquad\text{and}\qquad G\defeq(\Z/p\Z)^a.
\]
For a finite set~$U$, define the simplicial complex $G^{*U}$ as follows:
\begin{itemize}
    \item the vertices of $G^{*U}$ are the pairs $(u,g)\in U\times G$, and
    \item the simplices of $G^{*U}$ are the subsets of $U\times G$ containing at most one vertex $(u,g)$ for each $u \in U$.
\end{itemize}
This complex is the \emph{join} of $\abs{U}$ copies of $G$, or equivalently, it is the \emph{$r$-fold pairwise deleted join} of the simplex $\Delta(U)$.
Note that every facet, or maximal simplex, of $G^{*U}$ has size $\abs{U}$ and assigns a unique label $g\in G$ to every $u \in U$.
For a facet $\sigma$ and a subset $Y$ of its vertices, we write $\sigma\setminus Y$ for the face spanned by the remaining vertices.

The group $G$ acts freely on $G^{*U}$ by shifting the labels via
\[
 g\cdot(u,h)\defeq(u,g+h) \qquad\text{for $g,h\in G$ and $u\in U$.}
\]
Also, for a positive integer $b$, the group $G$ acts orthogonally on the Euclidean space $(\R^b)^G$ by permuting coordinates via
\[
 (g\cdot y)_h\defeq y_{h-g} \qquad\text{for $g,h\in G$ and $y\in(\R^b)^G$.}
\]
The fixed-point subspace of this action is the diagonal subspace $L$ of $(\R^b)^G$, given by
\[
 L\defeq\{(y)_{h\in G}:y\in\R^b\},
\]
which has dimension $b$ and therefore codimension $(r-1)b$.
Because $G$ acts orthogonally and fixes $L$, the orthogonal complement $L^\perp$ of $L$ is isomorphic to $\R^{(r-1)b}$, is $G$-invariant, and contains no nonzero $G$-fixed~points.
Hence the unit sphere $S(L^\perp)$ in $L^\perp$ is an $((r-1)b-1)$-sphere with no $G$-fixed~points.

By Volovikov's lemma~\cite[Lemma]{Volovikov} (see also~\cite[Theorem~2.5]{CDFM}), for every nonnegative integer $s$, there is no continuous $G$-equivariant map from an $s$-connected $G$-CW complex to an $s$-sphere with no $G$-fixed points.
For every subset $W\subseteq U$ with $\abs{W}=(r-1)b+1$, the subcomplex $G^{*W}$ is the join of $(r-1)b+1$ nonempty discrete sets and is therefore $((r-1)b-1)$-connected.
Suppose there is a continuous $G$-equivariant map $F\colon G^{*W}\to(\R^b)^G \setminus L$.
Then the composition of $F$ with the orthogonal projection onto $L^\perp$ followed by the radial projection onto $S(L^\perp)$ is a continuous $G$-equivariant map from $G^{*W}$ to $S(L^\perp)$.
The existence of such a map contradicts Volovikov's lemma.
Therefore, it follows that
\begin{equation}\label{eq:obstruction}
\nexists\;\text{continuous $G$-equivariant map}\;
G^{*W} \to (\R^b)^G\setminus L
 \;\;\;\forall \;W\subseteq U\text{ of size }(r-1)b+1.
\end{equation}

To prove \Cref{thm:small}, we first establish the following lemma. This lemma strengthens \eqref{eq:obstruction} by showing that, on a larger complex $G^{*U}$, the image of some facet under a continuous $G$-equivariant map meets $L$ even after removing any $t$ vertices from the facet.

\begin{lemma}\label{lem:gluing}
Let $t$ and $b$ be integers with $t\geq0$ and $b\ge1$ such that $rt \leq (r-1)b$. If $U$ is a finite set of size $(t+1)(r-1)b+1$, then for every continuous $G$-equivariant map $\varphi\colon G^{*U} \to (\R^b)^G$, there exists a facet $\sigma$ of $G^{*U}$ such that
\[
 \varphi(\sigma\setminus Y)\cap L\ne\varnothing
 \qquad\text{whenever $Y$ consists of at most $t$ vertices of $\sigma$.}
\]
\end{lemma}

The proof adapts the permutation-and-deletion argument of~\cite[Section~6.2]{KimLew}, with marked one-vertex extensions in place of a universal center. See \Cref{subsec:overview} for an outline.

\begin{proof}[Proof of \Cref{lem:gluing}]
Let $m\defeq(r-1)b$.
We proceed by induction on $t$.
First, we note that there exists $\varepsilon>0$ such that $\dist(\varphi(F), L) > \varepsilon$ for every face $F$ of $G^{*U}$ satisfying $\varphi(F) \cap L = \varnothing$.
Such a number $\varepsilon$ exists because $G^{*U}$ has finitely many faces, each $\varphi(F)$ is compact, and $L$ is closed. 

For each nonnegative integer $k$, let $\sd^k G^{*U}$ denote the $k$-fold iterated barycentric subdivision of $G^{*U}$, with $\sd^0 G^{*U}\defeq G^{*U}$.
The simplicial $G$-action on $G^{*U}$ induces a simplicial $G$-action on $\sd^k G^{*U}$.
Because $\varphi$ is uniformly continuous on the compact space $G^{*U}$, we may fix a positive integer $k$ large enough that the map obtained by extending the restriction of $\varphi$ to the vertices of $\sd^k G^{*U}$ linearly on each simplex approximates $\varphi$ within $\varepsilon/2$ in the uniform Euclidean norm~$\norm{\cdot}_\infty$.
A simplex of $\sd^k G^{*U}$ is a \emph{subdivided simplex}.
The vertices of each subdivided simplex are the barycenters of a strict inclusion chain of faces of $\sd^{k-1} G^{*U}$, and these faces have pairwise distinct dimensions.
Since $G$ acts simplicially on $\sd^{k-1} G^{*U}$ and preserves dimension, no two vertices of the same subdivided simplex lie in the same $G$-orbit. Moreover, every vertex of $\sd^k G^{*U}$ has trivial stabilizer because $G$ acts freely on $G^{*U}$.
Thus we may perturb the values of $\varphi$ on one representative vertex per $G$-orbit, extend the perturbed values equivariantly to all vertices of $\sd^k G^{*U}$, and then extend the map linearly on each subdivided simplex.
Let $\pi\colon (\R^b)^G \to L^\perp$ be the orthogonal projection.
The vertices of each subdivided simplex lie in distinct $G$-orbits, so their perturbations can be chosen independently.
Thus sufficiently small generic perturbations give a continuous, piecewise linear, $G$-equivariant map $\psi\colon G^{*U}\to(\R^b)^G$ with the following properties:
\begin{enumerate}
 \item\label{it:psi-close} $\norm{\psi - \varphi}_\infty < \varepsilon$, so $\psi(F) \cap L = \varnothing$ for every face $F$ of $G^{*U}$ with $\varphi(F) \cap L = \varnothing$, and
 \item\label{it:psi-generic} for every subdivided simplex of dimension at most $m-1$, the images of its vertices under $\pi\circ\psi$ are linearly independent in $L^\perp$.
\end{enumerate}
In particular, for every subdivided simplex $S$ of dimension at most $m-1$, the image $(\pi\circ\psi)(S)$ avoids the origin in $L^\perp$, and hence $\psi$ avoids $L$ on the entire $(m-1)$-skeleton of~$G^{*U}$.

We call an $m$-simplex $C$ of $G^{*U}$ \emph{marked} if $\psi|_{\partial C}$ cannot be extended to a continuous map from $C$ to $(\R^b)^G \setminus L$.
Then $\varphi(C) \cap L \neq \varnothing$ for every marked $m$-simplex $C$ of $G^{*U}$.
Indeed, if an $m$-simplex $C$ of $G^{*U}$ satisfies $\varphi(C) \cap L = \varnothing$, then $\psi(C) \cap L = \varnothing$ by~\ref{it:psi-close}.
In that case, $\psi|_{C}$ extends $\psi|_{\partial C}$ to a continuous map from $C$ to $(\R^b)^G \setminus L$, so $C$ is not marked.
We observe the following two properties of marked $m$-simplices.

\begin{enumerate}[(P1), ref=(P\arabic*)]
 \item\label{it:P1} Every subcomplex $G^{*W}$ of $G^{*U}$ with $W\subseteq U$ and $\abs{W}=m+1$ contains at least one marked $m$-simplex.
 \item\label{it:P2} Every $(m+1)$-simplex of $G^{*U}$ has either zero or at least two marked facets.
\end{enumerate}

To prove~\ref{it:P1}, fix a subset $W\subseteq U$ with $\abs{W}=m+1$, and suppose to the contrary that no $m$-simplex of $G^{*W}$ is marked.
Partition the $m$-simplices of $G^{*W}$ into $G$-orbits and choose one representative $C$ from each orbit.
For each chosen representative $C$, since $C$ is not marked, there exists a continuous map $f_C\colon C\to(\R^b)^G\setminus L$ that agrees with $\psi$ on $\partial C$.
Since $G$ acts freely on the $m$-simplices of $G^{*W}$, every $m$-simplex of $G^{*W}$ can be written uniquely as $g\cdot C$ for some $g \in G$ and some chosen representative $C$.
For each $m$-simplex $g\cdot C$ of $G^{*W}$, define a continuous map $h_{g\cdot C}\colon g\cdot C \to (\R^b)^G$ by
\[
h_{g\cdot C}(g \cdot x) \defeq g \cdot f_C(x) \qquad \text{for all } x \in C.
\]
Because $L$ is $G$-invariant and $f_C(x) \notin L$ for every $x\in C$, the image of $h_{g\cdot C}$ lies in $(\R^b)^G \setminus L$.
Moreover, because $\psi$ is $G$-equivariant,
\[
h_{g\cdot C}(g \cdot x) = g \cdot f_C(x) = g \cdot \psi(x) = \psi(g \cdot x) \qquad \text{for all } x \in \partial C.
\]
Thus each map $h_{g\cdot C}$ agrees with $\psi$ on $\partial(g\cdot C)$.
Since the intersection of any two distinct $m$-simplices of $G^{*W}$ lies in both of their boundaries, any two of the maps $h_{g\cdot C}$ agree on the intersection of their domains.
Because $G^{*W}$ is the finite union of these closed $m$-simplices, the maps $h_{g\cdot C}$ paste together to define a continuous map $\tilde{\psi}\colon G^{*W} \to (\R^b)^G \setminus L$, which is $G$-equivariant by construction.
The existence of $\tilde{\psi}$ contradicts~\eqref{eq:obstruction}.

To prove~\ref{it:P2}, suppose to the contrary that an $(m+1)$-simplex $\tau'$ of $G^{*U}$ has a unique marked facet $C$.
Every other facet $F$ of $\tau'$ is not marked, so there exists a continuous map $f_F\colon F \to (\R^b)^G \setminus L$ that agrees with $\psi$ on $\partial F$.
For any two distinct facets $A$ and $B$ of $\tau'$ other than $C$, the intersection $A \cap B$ is an $(m-1)$-face lying in both $\partial A$ and $\partial B$, so $f_A$ and $f_B$ both agree with $\psi$ on $A \cap B$.
Because the union of all facets of $\tau'$ other than $C$ is $\partial\tau' \setminus \inte(C)$, the maps $f_F$ with $F \neq C$ paste together to define a continuous map $f\colon \partial\tau' \setminus \inte(C) \to (\R^b)^G \setminus L$.
Since every $(m-1)$-face of $C$ lies in $\partial F$ for some facet $F$ of $\tau'$ other than $C$, the map $f$ agrees with $\psi$ on $\partial C$.
Because $\partial\tau' \setminus \inte(C)$ is an $m$-ball with boundary $\partial C$, there exists a homeomorphism $h\colon C \to \partial\tau' \setminus \inte(C)$ that fixes $\partial C$ pointwise.
Hence the composition $f\circ h\colon C \to (\R^b)^G \setminus L$ is a continuous map that agrees with $\psi$ on $\partial C$, contradicting the assumption that $C$ is marked.

We now establish the base case and the inductive step.
When $t = 0$, we have $\abs{U} = m+1$.
By~\ref{it:P1}, $G^{*U}$ contains a marked $m$-simplex $\sigma$, which is a facet of $G^{*U}$ and satisfies $\varphi(\sigma) \cap L \neq \varnothing$.

Suppose $t \ge 1$.
Choose a subset $W \subseteq U$ of size $m+1$.
By~\ref{it:P1}, $G^{*W}$ contains a marked $m$-simplex $\tau$.
Since $\abs{U \setminus W} = \abs{U} - (m+1) = tm$, there are $rtm$ vertices in $(U \setminus W) \times G$.
For each $v \in (U \setminus W) \times G$, the union $\tau \cup \{v\}$ is an $(m+1)$-simplex of $G^{*U}$.
By~\ref{it:P2}, $\tau$ is not the only marked facet of $\tau \cup \{v\}$, so we can choose $w_v \in \tau$ such that $(\tau\setminus\{w_v\})\cup\{v\}$ is marked.
For each $w \in \tau$, let
\[
 S_w \defeq \{v \in (U\setminus W)\times G : w_v = w\}.
\]
The sets $S_w$ for $w \in \tau$ partition $(U\setminus W)\times G$ into $m+1$ parts.
Since $rt \le m$, we have
\[
 rtm > (rt-1)(m+1),
\]
and hence by the pigeonhole principle, there is a vertex $w \in \tau$ with $\abs{S_w} \geq rt$.
Set
\[
 \sigma_0 \defeq \tau\setminus\{w\} \qquad\text{and}\qquad U' \defeq \{u\in U : (u,g)\in\sigma_0\text{ for some }g\in G\}.
\]
Since $\abs{U'} = \abs{\sigma_0} = m$, we have $\abs{U\setminus U'} = tm+1$.

Since $w \in (W\setminus U') \times G$ and $S_w \subseteq (U\setminus W) \times G$, we have $w \notin S_w$ and $S_w \cup \{w\} \subseteq (U\setminus U') \times G$.
Let $E \defeq S_w \cup \{w\}$. Then $\abs{E} = \abs{S_w} + 1 \ge rt + 1$, and $\sigma_0 \cup \{v\}$ is a marked $m$-simplex for every $v \in E$.
Since $\abs{U\setminus U'} = ((t-1)+1)m + 1$ and $r(t-1) < rt \le m$, applying the induction hypothesis to the restriction $\varphi|_{G^{*(U\setminus U')}}$ gives a facet $\sigma_1$ of $G^{*(U\setminus U')}$ such that
\[
 \varphi(\sigma_1 \setminus Y') \cap L \neq \varnothing
 \qquad\text{whenever $Y'$ consists of at most $t-1$ vertices of $\sigma_1$.}
\]
Write $\sigma_1 = \{(u, h_u) : u \in U\setminus U'\}$, where $h_u \in G$ for each $u \in U\setminus U'$.

Every vertex $(u, h) \in E$ belongs to a unique translate $g \cdot \sigma_1$ with $g \in G$, namely the one with $g = h - h_u$.
Counting pairs $(g, v) \in G \times E$ with $v \in g \cdot \sigma_1$ therefore gives
\[
 \sum_{g \in G} \abs{E \cap (g \cdot \sigma_1)} = \abs{E} \ge rt + 1.
\]
Since the sum has $r$ terms, by the pigeonhole principle, there is $g \in G$ such that $\abs{E \cap (g \cdot \sigma_1)} \ge t + 1$.
Finally, let $\sigma \defeq \sigma_0 \cup (g \cdot \sigma_1)$, which is a facet of $G^{*U}$, and let $Y$ be a set of at most $t$ vertices of $\sigma$.
\begin{itemize}
 \item If $Y \cap \sigma_0 \neq \varnothing$, then the set $Y_1 \defeq Y \cap (g \cdot \sigma_1)$ has size at most $t-1$, so $(-g) \cdot Y_1$ consists of at most $t-1$ vertices of $\sigma_1$.
     By the induction hypothesis on $\sigma_1$, we have $\varphi(\sigma_1 \setminus ((-g)\cdot Y_1)) \cap L \neq \varnothing$.
     Since $\varphi$ is $G$-equivariant, $L$ is $G$-invariant, and
     \[
      g \cdot (\sigma_1 \setminus ((-g)\cdot Y_1)) = (g \cdot \sigma_1) \setminus Y_1 \subseteq \sigma \setminus Y,
     \]
     it follows that $\varphi(\sigma \setminus Y) \cap L \neq \varnothing$.
 \item If $Y \cap \sigma_0 = \varnothing$, then $\sigma_0$ is contained in $\sigma \setminus Y$.
     Since $\abs{E \cap (g \cdot \sigma_1)} \ge t + 1$ and $\abs{Y} \le t$, at least one vertex $v \in E \cap (g \cdot \sigma_1)$ also lies in $\sigma \setminus Y$.
     Thus the marked $m$-simplex $\sigma_0 \cup \{v\}$ is a face of $\sigma \setminus Y$.
     Because $\sigma_0 \cup \{v\}$ is marked, $\varphi(\sigma_0 \cup \{v\}) \cap L \neq \varnothing$, and hence $\varphi(\sigma \setminus Y) \cap L \neq \varnothing$.
\end{itemize}
In both cases, we have $\varphi(\sigma \setminus Y) \cap L \neq \varnothing$, as desired. This completes the proof.
\end{proof}

\begin{proof}[Proof of \Cref{thm:small}]
Throughout the proof, we index the $r$ parts of a partition by $G$.

For~\ref{it:small-rt-bdd}, let $V$ be a finite set of size $(t+1)(r-1)(d+1)+1$, and consider a continuous map $f\colon\Delta(V)\to\R^d$.
Set $U=V$ and $b=d+1$.
Every point $z\in G^{*V}$ can be written as
\[
 z=\sum_{v\in V}\lambda_v(v,g_v),
\]
where $\lambda_v\ge0$, $\sum_{v\in V}\lambda_v=1$, and $g_v\in G$ for each $v\in V$.
Given such a representation of $z$, set $s_h\defeq\sum_{g_v=h}\lambda_v$ for each $h\in G$, and define $\Phi\colon G^{*V}\to(\R^{d+1})^G$ by
\[
 \Phi_h(z)\defeq
 \begin{cases}
 \left(s_h f\!\left(s_h^{-1}\sum_{g_v=h}\lambda_v v\right),\,s_h\right),
       &\text{if }s_h>0,\\
 (0,0),&\text{if }s_h=0.
 \end{cases}
\]
The choice of $g_v$ does not affect $\Phi(z)$ when $\lambda_v=0$, so $\Phi$ is well-defined.
Because $f$ is continuous on the compact simplex $\Delta(V)$, it is bounded. The boundedness of $f$ ensures continuity of $\Phi$ as $s_h\to0$, so $\Phi$ is continuous.
Moreover, $\Phi$ is $G$-equivariant.

If a point $z\in G^{*V}$ satisfies $\Phi(z)\in L$, then all sums $s_h$ are equal. Since $\sum_{h\in G}s_h=1$ and $\abs{G}=r$, it follows that $s_h=1/r$ for all $h\in G$, and hence the $r$ points $s_h^{-1}\sum_{g_v=h}\lambda_v v$ for $h\in G$ have the same image under~$f$.
Since $rt\le(r-1)(d+1)$, applying \Cref{lem:gluing} gives a facet $\sigma$ of $G^{*V}$ such that $\Phi(\sigma\setminus\widetilde{Y})\cap L\neq\varnothing$ whenever $\widetilde{Y}$ consists of at most $t$ vertices of $\sigma$.
Write $\sigma=\{(v,g_v):v\in V\}$, where $g_v\in G$ for each $v\in V$. Also, define a partition $V=\bigsqcup_{h\in G}A_h$ by setting
\[
 A_h\defeq\{v\in V:g_v=h\} \qquad\text{for each $h\in G$.}
\]
Fix a subset $Y\subseteq V$ of size at most $t$, and let $\widetilde{Y}\defeq\{(v,g_v):v\in Y\}$.
By the choice of $\sigma$, there is a point $z=\sum_{v\in V}\lambda_v(v,g_v)\in\sigma\setminus\widetilde{Y}$ such that $\Phi(z)\in L$.
Since $\Phi(z)\in L$, we have $s_h=1/r$ for all $h\in G$.
Since $z\in\sigma\setminus\widetilde{Y}$, we have $\lambda_v=0$ for all $v\in Y$.
Thus $s_h^{-1}\sum_{g_v=h}\lambda_v v\in\Delta(A_h\setminus Y)$ for each $h\in G$, and all these $r$ points have the same image under~$f$, so
\[
 \bigcap_{h\in G}f(\Delta(A_h\setminus Y))\neq\varnothing.
\]
Since $Y$ was arbitrary, this partition is a Tverberg $r$-partition with tolerance $t$ of $V$ for~$f$, proving $\Ntop(r,d,t)\le(t+1)(r-1)(d+1)+1$.

For~\ref{it:small-rainbow}, we may assume that $V$ is partitioned into exactly $(t+1)(r-1)d+1$ color classes.
Indeed, if there are additional color classes, we just choose $(t+1)(r-1)d+1$ of them, let $V'$ be their union, and apply the equal-size case to the restriction of $f$ to $\Delta(V')$. Distributing the vertices of each remaining color class arbitrarily with one vertex in each part and assigning coefficient~$0$ to those colors then extends the resulting rainbow partition to~$V$, since any set of at most $t$ colors contains at most $t$ of the chosen colors.

Let $U$ be the set of color classes, and for each color $c\in U$, label its $r$ vertices as $w_{c,h}$ for $h\in G$.
Set $b=d$.
Every point $z\in G^{*U}$ can be written as
\[
 z=\sum_{c\in U}\lambda_c(c,g_c),
\]
where $\lambda_c\ge0$, $\sum_{c\in U}\lambda_c=1$, and $g_c\in G$ for each $c\in U$.
Given such a representation of $z$, define $\Phi\colon G^{*U}\to(\R^d)^G$ by
\[
 \Phi_h(z)\defeq f\!\left(\sum_{c\in U}\lambda_c w_{c,h-g_c}\right) \qquad\text{for $h\in G$.}
\]
The choice of $g_c$ does not affect $\Phi(z)$ when $\lambda_c=0$, so $\Phi$ is well-defined. Moreover, $\Phi$ is continuous and $G$-equivariant.

Since $rt\le(r-1)d$, applying \Cref{lem:gluing} with $b=d$ gives a facet $\sigma$ of $G^{*U}$ such that $\Phi(\sigma\setminus Y)\cap L\neq\varnothing$ whenever $Y$ consists of at most $t$ vertices of $\sigma$.
Write $\sigma=\{(c,g_c):c\in U\}$, where $g_c\in G$ for each $c\in U$.
For each $h\in G$, set
\[
 A_h\defeq\{w_{c,h-g_c}:c\in U\}.
\]
Since $h\mapsto h-g_c$ is a bijection on $G$ for each $c\in U$, the sets $A_h$ form a rainbow partition of~$V$ in which the vertex of color $c$ in $A_h$ is $v_{c,h}=w_{c,h-g_c}$.
Fix a subset $I\subseteq U$ of size at most $t$, and let $Y\defeq\{(c,g_c):c\in I\}$.
By the choice of $\sigma$, there is a point $z=\sum_{c\in U}\lambda_c(c,g_c)\in\sigma\setminus Y$ such that $\Phi(z)\in L$.
Since $z\in\sigma\setminus Y$, we have $\lambda_c=0$ for all $c\in I$, and since $\Phi(z)\in L$, the image
\[
 f\!\left(\sum_{c\in U}\lambda_c v_{c,h}\right)
\]
is the same for all $h\in G$.
Since $I$ was arbitrary, this rainbow partition satisfies the conclusion of~\ref{it:small-rainbow}.
\end{proof}
\begin{remark}
When $r=2$, we have $G=\Z/2\Z$. Then the complex $G^{*U}$ is the boundary of the $\abs{U}$-dimensional cross-polytope with the antipodal action $z\mapsto -z$.
For the map $\Phi$ in the proof of \Cref{thm:small}, $G$-equivariance gives $\Phi_1(z)=\Phi_0(-z)$ for every $z\in G^{*U}$. Thus the condition $\Phi(z)\in L$ reduces to $\Phi_0(z)=\Phi_0(-z)$, recovering the standard Borsuk--Ulam setup. See, for example,~\cite[Chapter~4]{Barany}.
\end{remark}

\section{Balanced assignments}
\label{sec:balancing}

This section contains the probabilistic and rounding lemmas behind the large-tolerance results, and involves no geometry.
Let $A$ be a fixed finite alphabet, and consider assignments of its letters to the set $[n]$ of sites, that is, maps $[n]\to A$.
In \Cref{sec:large-tolerance} the sites are the vertices and $A=[r]$, so that assignments are labelings.
In \Cref{sec:colored-large} and \Cref{app:finite} the sites are the color classes, and the letters are shifts or permutations acting on a class.
\Cref{lem:agreement-tail} records what a uniformly random assignment achieves, and \Cref{lem:layered-witnesses} improves it under a packing condition.

\subsection{A random assignment}\label{sec:random-assignment}

Let $\cF$ be a family of assignments.
A uniformly random assignment agrees with each $g\in\cF$ on about $n/\abs{A}$ sites, and a Chernoff bound with a union bound over $\cF$ gives the following.

\begin{lemma}\label{lem:agreement-tail}
Let $A$ be an alphabet of size $r$, let $n\ge1$, and let $\cF\subseteq A^{[n]}$ be a nonempty family.
There is an assignment $\chi\colon[n]\to A$ that agrees with each $g\in\cF$ on at least \((n/r)-\sqrt{2(n/r)\log(2\abs{\cF})}\) sites.
\end{lemma}

\begin{proof}
Put $\mu\defeq n/r$, and choose $\chi(i)\in A$ independently and uniformly at every site.
For each $g\in\cF$, the number of agreements $X_g\defeq\abs{\{i\in[n]:\chi(i)=g(i)\}}$ is binomial with mean $\mu$.
For any $\lambda\ge0$, using $1+x\le e^x$ and $e^{-\lambda}\le 1-\lambda+\lambda^2/2$ gives
\[
 \Ex\bigl[e^{-\lambda(X_g-\mu)}\bigr]
 =e^{\lambda\mu}\biggl(1-\frac{1}{r}+\frac{e^{-\lambda}}{r}\biggr)^{\!n}
 \le e^{\mu(\lambda+e^{-\lambda}-1)}\le e^{\mu\lambda^2/2}.
\]
Put $a\defeq\sqrt{2\mu\log(2\abs{\cF})}$.
Markov's inequality with $\lambda=a/\mu$ gives $\Prob(X_g<\mu-a)\le e^{-a^2/(2\mu)}=1/(2\abs{\cF})$.
By the union bound, some assignment $\chi$ satisfies $X_g\ge\mu-a$ for all $g\in\cF$.
\end{proof}

The error term comes from the union bound over $\cF$.
In our applications $\log\abs{\cF}=O(\log^2(en))$, so it is of order $\sqrt{n}\log(en)$.
To do better, we choose the letters so that the agreements are balanced on the fibers of all $g\in\cF$ at once.
This is possible when the fibers are well packed, as we show next.

\subsection{Rounding under a packing condition}\label{sec:rounding}

Fix $c_0\ge1$, and let $\cF$ be a finite family, not necessarily of assignments, with $\log(2\abs{\cF})\le c_0\log^2(en)$.
For each $g\in\cF$ and $a\in A$, let $I_{g,a}\in\{0,1\}^{[n]}$ be a binary row.
For an assignment $\chi$, a site $i$ is a \emph{hit} for $g$ if $I_{g,\chi(i)}(i)=1$.
In \Cref{sec:sharp} we take $I_{g,a}(i)=\ind{g(i)=a}$, so the hits for $g$ are the vertices where $\chi$ and $g$ agree.
A \emph{partial assignment} is a map $w\colon S\to A$ on a nonempty set $S$ of sites, called its \emph{support}.
An assignment $\chi$ \emph{realizes} $w$ if $\chi|_S=w$.
The uniform fractional assignment gives each letter weight $1/\abs{A}$ at every site.
\Cref{lem:general-round} below, which we call the \emph{rounding lemma}, rounds it to an assignment while keeping every row sum close to its fractional value.
It controls the hits through the packing of the rows, and accommodates realized partial assignments by allowing corrections on marked sets.

For each $g\in\cF$, mark a set $T_g$ and put $u_g\defeq\abs{T_g}$.
Distance between two binary rows counts the entries where they differ, and a family of rows is \emph{$h$-separated} if every two of its members are at distance at least $h$.
For $k>1$, the rows and their marked sets satisfy the \emph{packing condition with exponent $k$} if there are constants $C,\eta>0$ and $E\ge0$ with the following property.
On every restriction to $m$ sites and for every $1\le h\le m$, any $h$-separated family of rows $I_{g,a}$ with $u_g\le\eta h$ has size at most
\begin{equation}\label{eq:general-packing}
 C(m/h)^k\max\{1,m^{1-1/k}/h\}^E.
\end{equation}
The family $\cF$, the rows and the marked sets may depend on $n$, but $A$, $c_0$, $k$, $C$, $\eta$ and $E$ may not.
Otherwise the condition would be empty, since for fixed $n$ every family of rows has size at most $\abs{A}\abs{\cF}$.
Their actual values matter only through the implicit constants below.
We put $\rerr\defeq n^{1/2-1/(2k)}$, which will be the error scale of the rounding.

\begin{lemma}\label{lem:general-round}
Assume the packing condition with exponent $k$.
On any subset $U$ of the sites, take corrected rows $R_{g,a}\defeq I_{g,a}+\theta_{g,a}$, where $0\le \theta_{g,a}\le1$ is supported on $T_g$.
There is an assignment $\chi\colon U\to A$ such that, for every $g\in\cF$ and every $a,b\in A$,
\[
 \abs*{\sum_{i\in U:\,\chi(i)=b} R_{g,a}(i)
      -\frac{1}{\abs{A}}\sum_{i\in U} R_{g,a}(i)}
 =O\!\left(\rerr+\frac{u_g}{\sqrt{\rerr}}\right).
\]
The implicit constant depends only on $\abs{A}$, $c_0$, $k$, $C$, $\eta$ and $E$.
\end{lemma}

The proof of \Cref{lem:general-round} is in \Cref{app:rounding-proof}.
When there are no marked sets and $E=0$, \eqref{eq:general-packing} holds for set systems whose primal shatter function is $O(m^k)$, by Haussler's packing lemma~\cite{Haussler} in the form of~\cite[Lemma~2.1]{MatousekHalfspaces}.
In this case the lemma recovers Matou\v{s}ek's bound $O(n^{1/2-1/(2k)})$ on the discrepancy of such set systems~\cite[Theorem~1.2]{MatousekHalfspaces}.
Half-spaces in $\R^d$ form such a set system with $k=d$, and this is the bound used by Lopez and Sober\'on.
The factor with exponent $E$ equals $1$ for $h\ge m^{1-1/k}$, which is the scale that determines $\rerr$, so it affects only the constant.
The marked sets allow the corrections $\theta_{g,a}$, at the cost of the term $u_g/\sqrt{\rerr}$.

For an assignment $\chi$ of letters to all sites, let $\hit_g(\chi)\defeq\sum_{i}I_{g,\chi(i)}(i)$ be the number of hits for $g$.
For a family $\cW$ of partial assignments, let $\real_{\cW}(\chi)$ be the number of members of $\cW$ realized by $\chi$.

\begin{lemma}\label{lem:layered-witnesses}
Let $p\ge0$, $\varepsilon>0$ and a positive integer $K$ be fixed.
For each $g\in\cF$, let $Q_g$ be a set of sites and $\cW_g$ a family of partial assignments such that
\begin{enumerate}
\item\label{it:layered-hit} at every site, a uniformly random letter is a hit for $g$ with probability at least $p$, and at least $p+\varepsilon$ at the sites of $Q_g$;
\item\label{it:layered-supports} the members of $\cW_g$ have pairwise disjoint supports of at most $K$ sites each.
\end{enumerate}
Assume the packing condition with exponent $k$ for the marked sets $T_g$, where $T_g$ is the union of $Q_g$ and the supports of the members of $\cW_g$.
Then there is an assignment $\chi$ of letters to all sites such that, for every $g\in\cF$,
\[
 \hit_g(\chi)+\real_{\cW_g}(\chi)\ge pn-O(\rerr).
\]
The implicit constant depends only on $\abs{A}$, $c_0$, $k$, $C$, $\eta$, $E$, $K$ and $\varepsilon$.
\end{lemma}

A uniformly random assignment has the required expectation, but as noted after \Cref{lem:agreement-tail}, the union bound over $\cF$ loses $\sqrt{n\log\abs{\cF}}$.
\Cref{lem:general-round} does not apply directly, since realizing a partial assignment is not a sum of contributions of single sites.
The proof therefore splits the sites into $K$ layers so that each relevant partial assignment has at most one site in each layer.
On each layer the conditional expectation is then a sum of corrected rows, and the gain on the marked sites pays for the loss $u_g/\sqrt{\rerr}$.

\begin{proof}
Assign every site independently and uniformly to one of $K$ layers, numbered $1,\ldots,K$, and let $\cW_g'$ be the subfamily of members of $\cW_g$ whose sites lie in distinct layers.
By~\ref{it:layered-supports}, each member of $\cW_g$ lies in $\cW_g'$ with probability at least $K!/K^K$, and for fixed $g$ these events are independent because the supports are disjoint.
A Chernoff bound and a union bound over $\cF$ give a choice of layers for which $\abs{\cW_g'}\ge c\abs{\cW_g}-O(\log^2(en))$ for every $g$, where $c>0$ depends only on $K$.
Since $\real_{\cW_g'}(\chi)\le\real_{\cW_g}(\chi)$, it suffices to bound $\hit_g(\chi)+\real_{\cW_g'}(\chi)$ from below.

We choose the letters one layer at a time, keeping the letters on later layers independent and uniform, and follow the conditional expectation of $\hit_g(\chi)+\real_{\cW_g'}(\chi)$.
Initially all letters are independent and uniform.
By~\ref{it:layered-hit}, the expected number of hits for $g$ is at least $p(n-\abs{Q_g})+(p+\varepsilon)\abs{Q_g}=pn+\varepsilon\abs{Q_g}$.
By~\ref{it:layered-supports}, each member of $\cW_g'$ is realized with probability at least $\abs{A}^{-K}$.
By the choice of layers, the expected number of realized members of $\cW_g'$ is therefore at least $\abs{A}^{-K}\abs{\cW_g'}\ge c\abs{A}^{-K}\abs{\cW_g}-O(\log^2(en))$.
Hence the initial conditional expectation is at least
\[
 pn+\varepsilon\abs{Q_g}+c\abs{A}^{-K}\abs{\cW_g}-O(\log^2(en)).
\]

Let $U$ be the current layer.
A member of $\cW_g'$ consistent with the letters already chosen has at most one site $i$ in $U$.
If it prescribes the letter $a$ at $i$ and has $j$ sites in later layers, then its conditional probability of being realized after this step is $\abs{A}^{-j}\ind{\chi(i)=a}$.
Members with no site in $U$ do not depend on the letters on $U$.
Hence the part of the conditional expectation that depends on the letters on $U$ is
\[
 \sum_{a\in A}\sum_{i\in U:\,\chi(i)=a}\bigl(I_{g,a}(i)+\theta_{g,a}(i)\bigr),
\]
where $\theta_{g,a}(i)$ is $\abs{A}^{-j}$ if $i$ is the site in $U$ of such a member prescribing $a$ at $i$, and $0$ otherwise.
Since the supports are disjoint, $0\le \theta_{g,a}\le1$ and $\theta_{g,a}$ is supported on $T_g$.
Before the letters on $U$ are chosen, this sum has expectation $\abs{A}^{-1}\sum_{a\in A}\sum_{i\in U}\bigl(I_{g,a}(i)+\theta_{g,a}(i)\bigr)$.
By \Cref{lem:general-round} applied to the corrected rows $R_{g,a}=I_{g,a}+\theta_{g,a}$, we can choose the letters on $U$ so that the conditional expectation decreases by $O(\rerr+u_g/\sqrt{\rerr})$ at most, simultaneously for all $g$.

After all $K$ layers the conditional expectation is the actual value, so
\[
 \hit_g(\chi)+\real_{\cW_g'}(\chi)\ge pn+\varepsilon\abs{Q_g}+c\abs{A}^{-K}\abs{\cW_g}-O(\rerr+\log^2(en)+u_g/\sqrt{\rerr}).
\]
Since $u_g\le\abs{Q_g}+K\abs{\cW_g}$, the gain $\varepsilon\abs{Q_g}+c\abs{A}^{-K}\abs{\cW_g}$ is at least a constant multiple of $u_g$, so it absorbs the term $u_g/\sqrt{\rerr}$ once $n$ is large.
Together with $\log^2(en)=O(\rerr)$, this proves the claim for large $n$, and enlarging the implicit constant covers the remaining values of $n$.
\end{proof}

\section{Large tolerance and avoidance nets}
\label{sec:large-tolerance}

In this section we prove the upper bound in \Cref{thm:asymptotic}, since the lower bound and the case $d=1$ were discussed in the introduction.
We record a failure of tolerance by a bad partial labeling, and in \Cref{sec:bad-net} we show that bad partial labelings admit a small avoidance net.
With \Cref{lem:agreement-tail}, a random labeling then already gives the weaker bound of \Cref{prop:finite-tolerance}, together with a range of $t$ independent of $d$ in \Cref{cor:uniform}.
In \Cref{sec:sharp} we reach the sharp error term with \Cref{lem:layered-witnesses}, which rounds a random labeling under a packing condition on the fibers of the net members.
There we also count witnesses, small Tverberg partitions that a deletion must meet, and combine these tools with the packing bound of \Cref{sharp:packing}, which is proved in \Cref{sec:geometric-packing}.

\subsection{An avoidance net for bad labelings}\label{sec:bad-net}

A \emph{partial labeling} of $[n]$ is a vector $h\in([r]\cup\{*\})^{[n]}$, where $*$ marks a deleted coordinate.
A family $\cH\subseteq([r]\cup\{*\})^{[n]}$ \emph{fully $r$-shatters} $S\subseteq[n]$ if $[r]^S\subseteq\cH|_S$.\footnote{We say \emph{fully} to distinguish this from Natarajan shattering, which prescribes only two labels at each coordinate, and from the binary shattering used in \Cref{sec:geometric-packing}. In~\cite{GMRT} this notion is simply called shattering.}
An \emph{avoidance net} for $\cH$ is a family of total labelings $\cF\subseteq[r]^{[n]}$ such that for every $h\in\cH$, some $g\in\cF$ satisfies $g(i)\ne h(i)$ for every $i$ with $h(i)\ne *$.
Such families are called nets in~\cite{GMRT}; we add ``avoidance'' to stress the relation to~$\cH$.
We call the members of $\cF$ \emph{words}, regarding them as words of length $n$ over the alphabet $[r]$.

For real $s\ge0$, write $\binom{n}{\le s}\defeq\sum_{0\le j\le s}\binom{n}{j}$, and for $n\ge\kappa\ge1$ define
\[
 B_{r,\kappa}(n)\defeq\binom{n}{\le \log_{r/(r-1)}\binom{n}{\le\kappa}}.
\]

\begin{lemma}[Gao--Ma--Rong--Tran~{\cite[Theorem~1.2]{GMRT}}; cf.~\cite{AHHM}]\label{lem:avoidance}
For $n\ge\kappa\ge1$, if a family $\cH\subseteq([r]\cup\{*\})^{[n]}$ fully $r$-shatters no set of size $\kappa+1$, then it admits an avoidance net $\cF\subseteq[r]^{[n]}$ of size at most $B_{r,\kappa}(n)$.
\end{lemma}

We will use the following estimate for the size of the net:
\begin{equation}\label{eq:net-entropy}
 \log\bigl(2B_{r,\kappa}(n)\bigr)\le 2r\kappa\log^2(en/\kappa).
\end{equation}
To see this, put $L\defeq\log(en/\kappa)$.
Since $\kappa\le n$, every real $s\ge0$ satisfies
\[
 \binom{n}{\le s}\le\Bigl(\frac{n}{\kappa}\Bigr)^s\Bigl(1+\frac{\kappa}{n}\Bigr)^n\le e^{s(L-1)+\kappa}.
\]
With $s=\kappa$, this gives $\binom{n}{\le\kappa}\le e^{\kappa L}$, so $\log(r/(r-1))\ge 1/r$ shows that the upper limit of the sum defining $B_{r,\kappa}(n)$ is at most $r\kappa L$.
Hence $\log B_{r,\kappa}(n)\le r\kappa L(L-1)+\kappa\le r\kappa L^2$, and adding $\log 2$ and using $r\kappa L^2\ge2$ gives~\eqref{eq:net-entropy}.

Let $f\colon\Delta(V)\to\R^d$ be continuous on $n$ vertices, and identify $V$ with $[n]$.
For a prime power $q\ge r$, we put $\tvk\defeq(q-1)(d+1)$ throughout this section and in \Cref{sec:colored-large,app:finite}.
A partial labeling $h$ is \emph{bad} if $\bigcap_{j=1}^r f(\Delta(h^{-1}(j)))=\varnothing$, and \emph{good} otherwise; let $\cH\subseteq([r]\cup\{*\})^{[n]}$ be the family of bad partial labelings.
For a labeling $\chi\in[r]^V$ and $Y\subseteq V$, we say that deleting $Y$ \emph{makes $\chi$ bad} if replacing the labels of $\chi$ on $Y$ by $*$ gives a bad partial labeling.
Equivalently, deleting $Y$ destroys the intersection for the partition $(\chi^{-1}(1),\ldots,\chi^{-1}(r))$.
The next lemma applies \Cref{lem:avoidance} to $\cH$.

\begin{lemma}\label{lem:bad-net}
Let $q\ge r$ be a prime power, and suppose $n\ge\tvk+1$.
\begin{enumerate}
\item\label{it:bad-net-good} Every set $W$ of $\tvk+1$ vertices has a labeling $\sigma\in[r]^W$ such that every partial labeling $h$ with $h|_W=\sigma$ is good.
\item\label{it:bad-net-net} The family $\cH$ admits an avoidance net $\cF\subseteq[r]^V$ of size at most $B_{r,\tvk}(n)$.
\end{enumerate}
\end{lemma}

\begin{proof}
Let $W$ be a set of $\tvk+1$ vertices.
By the topological Tverberg theorem of Volovikov for the prime power $q$~\cite[Theorem]{Volovikov}, $W$ has a Tverberg $q$-partition.
Merging its $q$ parts into $r$ nonempty groups gives an $r$-partition of $W$ with intersecting face images, and we let $\sigma$ be the corresponding labeling.
If $h|_W=\sigma$, then $h^{-1}(j)\supseteq\sigma^{-1}(j)$ for every $j$, so the face images of $h$ contain those of $\sigma$ and still intersect.
This proves~\ref{it:bad-net-good}.
It follows that $\sigma\notin\cH|_W$, so $\cH$ fully $r$-shatters no $(\tvk+1)$-set, and \Cref{lem:avoidance} gives~\ref{it:bad-net-net}.
\end{proof}

Let $\cF$ be the net of \Cref{lem:bad-net}\ref{it:bad-net-net}.
If deleting $Y$ makes a labeling $\chi$ bad, then some $g\in\cF$ avoids the resulting partial labeling, so $Y$ contains every vertex where $\chi$ and $g$ agree.
Hence, if $\chi$ agrees with every $g\in\cF$ on at least $m$ vertices, then the partition $(\chi^{-1}(1),\ldots,\chi^{-1}(r))$ has tolerance $t$ for every integer $t<m$.
By \Cref{lem:agreement-tail}, a random labeling achieves this with $m$ close to $n/r$.

\begin{proposition}\label{prop:finite-tolerance}
Let $q\ge r$ be a prime power.
For every continuous $f\colon\Delta(V)\to\R^d$ on $n\ge\tvk+1$ vertices there is an $r$-partition that has tolerance $t$ whenever
\begin{equation}\label{eq:simple-breaking}
 t<\frac{n}{r}-2\sqrt{n\tvk}\log(en/\tvk).
\end{equation}
In particular, $\Ntop(r,d,t)\le rt+O_{r,d}(\sqrt{t+1}\log(t+2))$ for fixed $r\ge2$ and $d\ge1$.
\end{proposition}

\begin{proof}
Apply \Cref{lem:agreement-tail}, with the vertices as sites and $A=[r]$, to the net $\cF$ of \Cref{lem:bad-net}\ref{it:bad-net-net}.
Since $\abs{\cF}\le B_{r,\tvk}(n)$, \eqref{eq:net-entropy} shows that the resulting labeling $\chi$ agrees with every $g\in\cF$ on at least $m=n/r-2\sqrt{n\tvk}\log(en/\tvk)$ vertices, which proves~\eqref{eq:simple-breaking} by the discussion above.

Take the least power of two $q\ge r$ and substitute $n=\lceil r(t+1)+C\sqrt{t+1}\log(t+2)\rceil$ for a constant $C>2r\sqrt{r\tvk}$.
Then~\eqref{eq:simple-breaking} holds for all sufficiently large $t$, and enlarging the implicit constant to cover the remaining values of $t$ gives the stated asymptotic upper bound.
\end{proof}

The explicit estimate~\eqref{eq:simple-breaking} also gives a threshold independent of $d$.

\begin{corollary}\label{cor:uniform}
Let $r\ge2$ and $d\ge2$, and put $T_r\defeq\lceil(100r\log(100r))^2\rceil$.
If $t\ge T_r$, then
\begin{equation}\label{eq:uniform-bound}
 \Ntop(r,d,t)
 \le \left\lceil\frac{((r-1)(d+1)+r)t}{2}\right\rceil+(r-1)(d+1)
 \le (t+1)(r-1)(d+1).
\end{equation}
\end{corollary}

\begin{proof}
Let \(D\defeq(r-1)(d+1)\) and choose a power of two $q$ with $r\le q\le 2r-1$ so that $D\le\tvk\le 2D$.
For $t\ge T_r$ and $d\ge2$, set $n=\lceil(D+r)t/2\rceil+D$.
Then $\tvk<2D+r\le n\le D(t+1)$, and the error term in~\eqref{eq:simple-breaking} is at most
\begin{equation}\label{eq:deficit}
 2\sqrt{n\tvk}\log(en/\tvk)\le 2\sqrt{2}\,D\sqrt{t+2}\log\bigl(e(t+2)\bigr).
\end{equation}
Meanwhile, $d,r\ge2$ implies $D\ge 3(r-1)\ge 3r/2$ and hence $D-r\ge D/3$, so
\begin{equation}\label{eq:margin}
 \frac{n}{r}-t\ge\frac{(D-r)t}{2r}+\frac{D}{r}>\frac{Dt}{6r}.
\end{equation}
Both bounds are proportional to $D$, so their ratio does not depend on $d$.
With $L\defeq\log(100r)>5$ and $a\defeq100rL\le\sqrt{t}$, the decreasing function $\phi(z)\defeq\log(2ez^2)/z$ on $[2,\infty)$ satisfies $\log(2ea^2)=\log(2e)+2L+2\log L\le 4L$.
Since $t+2\le 2t$, the ratio of~\eqref{eq:deficit} to $Dt/(6r)$ is at most
\[
 \frac{12\sqrt{2}\,r\sqrt{t+2}\log(e(t+2))}{t}
 \le 24r\,\phi(\sqrt{t})\le 24r\,\phi(a)\le 24r\cdot\frac{4L}{100rL}=\frac{96}{100}<1.
\]
Hence the right-hand side of~\eqref{eq:simple-breaking} exceeds $t$, establishing~\eqref{eq:uniform-bound}.
\end{proof}

\subsection{The sharp bound for fixed dimension}\label{sec:sharp}

The partition in \Cref{prop:finite-tolerance} is the random labeling of \Cref{lem:agreement-tail}, and the union bound over $\cF$ there gives an error term of order $\sqrt{n\log\abs{\cF}}$.
To obtain the sharp error term, we follow the affine argument of Lopez and Sober\'on~\cite[Lemma~1]{LopezSoberon} more closely.
Let $f$ be affine, and let $\chi\in[r]^V$ be a labeling such that deleting $Y$ destroys the intersection.
Then the convex sets $f(\Delta(\chi^{-1}(j)\setminus Y))$ have no common point, so there are open half-spaces $H_1,\ldots,H_r$ with no common point such that $H_j$ contains $f(\Delta(\chi^{-1}(j)\setminus Y))$ for each $j$.
Their closed complements $G_j\defeq\R^d\setminus H_j$ cover $\R^d$, and $Y$ contains every vertex $v$ with $f(v)\in G_{\chi(v)}$.
Let $\disc(\chi)$ be the largest value of $\abs[\big]{\abs{\{v:\chi(v)=j,\ f(v)\in G\}}-\frac{1}{r}\abs{\{v:f(v)\in G\}}}$ over closed half-spaces $G$ and $j\in[r]$.
Since the $G_j$ cover the images of all $n$ vertices,
\begin{equation}\label{eq:affine-count}
 \abs{Y}\ge\sum_{j=1}^r\abs{\{v:\chi(v)=j,\ f(v)\in G_j\}}
 \ge\frac{1}{r}\sum_{j=1}^r\abs{\{v:f(v)\in G_j\}}-r\disc(\chi)
 \ge\frac{n}{r}-r\disc(\chi).
\end{equation}
Lopez and Sober\'on choose $\chi$ with $\disc(\chi)=O_{r,d}(n^{1/2-1/(2d)})$, using the discrepancy of half-spaces, whose shatter function is $O(m^d)$.

For a continuous map $f$, the fibers of the net members replace the half-spaces $G_j$.
If deleting $Y$ makes $\chi$ bad, some $g\in\cF$ avoids the resulting partial labeling, and $Y$ contains every vertex where $\chi$ and $g$ agree.
Let $\disc(\chi)$ now be the largest value of $\abs[\big]{\abs{\chi^{-1}(j)\cap g^{-1}(j)}-\frac{1}{r}\abs{g^{-1}(j)}}$ over $g\in\cF$ and $j\in[r]$.
Since the fibers of $g$ partition $V$,
\begin{equation}\label{eq:net-count}
 \abs{Y}\ge\abs{\{v:\chi(v)=g(v)\}}
 =\sum_{j=1}^r\abs{\chi^{-1}(j)\cap g^{-1}(j)}
 \ge\frac{1}{r}\sum_{j=1}^r\abs{g^{-1}(j)}-r\disc(\chi)
 =\frac{n}{r}-r\disc(\chi).
\end{equation}
Thus we need a labeling that is balanced on the fibers of all net members simultaneously.
\Cref{lem:general-round} provides one when the fibers satisfy a packing condition, which plays the role of the shatter function of half-spaces.

\begin{figure}[htbp]
\centering
\begin{tikzpicture}[x=0.7cm,y=0.6cm]
\def\chirow{1,2,2,1,2,2,1,1,1,1,2,2}
\def\grow{1,1,2,2,1,1,2,1,2,2,1,1}
\foreach \i in {1,3,8} \fill[figred!15] (\i-0.4,-0.45) rectangle (\i+0.4,1.75);
\draw[gray!50] (0.5,0.65)--(12.5,0.65);
\draw[gray!50] (0.5,2.35)--(12.5,2.35);
\foreach \a/\b/\name/\sty in {6/7/w_1/solid,8/9/w_2/dashed,10/12/w_3/solid}{
  \draw[figblue,thick,\sty,rounded corners=2pt] (\a-0.45,-0.5) rectangle (\b+0.45,1.8);
  \node[figblue,font=\footnotesize] at ({(\a+\b)/2},-0.95) {$\name$};}
\foreach \c [count=\i] in \chirow \node[font=\small] at (\i,1.3) {$\c$};
\foreach \c [count=\i] in \grow \node[font=\small] at (\i,0) {$\c$};
\node[font=\small,anchor=east] at (0.3,1.3) {$\chi$};
\node[font=\small,anchor=east] at (0.3,0) {$g$};
\node[font=\small,anchor=east] at (0.3,2.9) {$Y$};
\foreach \i in {1,3,6,8,10} \node[figred,font=\small] at (\i,2.9) {$\times$};
\draw[gray] (5.55,-0.75)--(5.55,-1.2)--(12.45,-1.2)--(12.45,-0.75);
\node[gray,font=\footnotesize,anchor=west] at (12.55,-1.2) {$T_g$};
\end{tikzpicture}
\caption{Deletions forced by $g$ when $r=2$: agreements with $\chi$ (shaded) and one vertex of each realized witness (solid boxes).
The witness $w_2$ (dashed) is not realized.}
\label{fig:witness-count}
\end{figure}
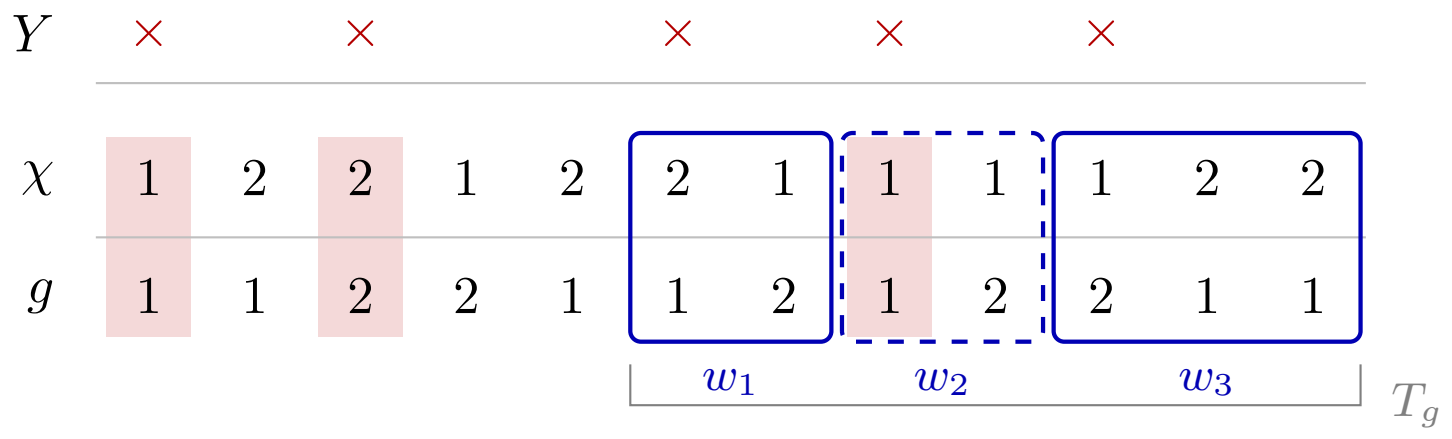

The fibers of an arbitrary net member $g$ need not satisfy it.
We therefore mark a set $T_g$ of vertices, where the fibers of $g$ may be complicated, and require the packing condition only away from $T_g$.
This costs a loss of order $u_g/\sqrt{\rerr}$ in the agreements, where $u_g=\abs{T_g}$ as in \Cref{sec:rounding}.
To pay for it, we take $T_g$ to be the union of the supports of disjoint \emph{witnesses} for $g$, small good partial labelings avoided by $g$ that we define below.
A deletion that makes $\chi$ bad must also meet the support of every witness realized by $\chi$ (see \Cref{fig:witness-count}).
The rounding keeps a constant fraction of the witnesses realized, so these extra deletions are of order $u_g$ and outweigh the loss.
\Cref{lem:layered-witnesses} carries out this exchange.

Fix $r,d\ge2$, let $q$ be the least power of two at least $r$, and fix a continuous map $f\colon\Delta(V)\to\R^d$ on $n\ge\tvk+1$ vertices.
The finitely many smaller values of $n$ are handled at the end of the proofs of \Cref{thm:asymptotic,lem:simultaneous}.
All implicit constants in this argument may depend on $r$ and $d$.
Let $\cF$ be the avoidance net given by \Cref{lem:bad-net}\ref{it:bad-net-net} for the family $\cH$ of bad partial labelings of $f$.
Since $\log(en/\tvk)\le\log(en)$, \eqref{eq:net-entropy} shows that $\log(2\abs{\cF})\le c_0\log^2(en)$, where $c_0=2r\tvk$ depends only on $r$ and $d$.

Fix a positive integer $K$ depending only on $r,d$, to be chosen in \Cref{sharp:packing}.
We apply the setting of \Cref{sec:rounding} with the vertices as sites and $A=[r]$.
We identify a partial labeling $h$ with the partial assignment $h|_S$, where $S$ is the set of vertices at which $h$ is not $*$, and call $S$ the support of $h$.
A \emph{witness} for $g\in\cF$ is a good partial labeling with at most $K$ vertices in its support that is avoided by $g$.
For each $g\in\cF$, choose a maximal family $\cW_g$ of witnesses for $g$ with pairwise disjoint supports.
Let $T_g$ be the union of their supports, so that $u_g=\abs{T_g}\le K\abs{\cW_g}$.

Suppose that deleting $Y$ makes a labeling $\chi$ bad, and that $g$ avoids the resulting partial labeling.
Then $Y$ contains every vertex where $\chi$ agrees with $g$.
It must also meet the support of every member of $\cW_g$ realized by $\chi$, since a surviving witness would give an intersection.
These supports are disjoint and contain no vertex where $\chi$ agrees with $g$, since $g$ avoids each witness.
Hence, counting hits with respect to the rows $I_{g,a}(i)=\ind{g(i)=a}$, we obtain
\begin{equation}\label{eq:witness-count}
 \abs{Y}\ge\hit_g(\chi)+\real_{\cW_g}(\chi),
\end{equation}
as illustrated in \Cref{fig:witness-count} for $r=2$.
It suffices to make the right-hand side large for every $g$.

To apply \Cref{lem:layered-witnesses}, we need a packing bound for the color fibers $g^{-1}(a)$.
By maximality, the support of every witness for $g$ meets $T_g$.
This lets us use product Tverberg theorems~\cite{HMMZ,Simon} to rule out fiber patterns that would otherwise produce another witness outside $T_g$.
\Cref{sec:geometric-packing} turns this into the following packing bound, which we prove there.

\begin{proposition}\label{sharp:packing}
In the setting above, there is a positive integer $K$ depending only on $r$ and $d$ with the following property.
For any choice of the maximal witness families with this $K$, the rows $I_{g,a}(i)=\ind{g(i)=a}$ and the marked sets $T_g$ satisfy the packing condition with exponent $d$, with constants $C$, $\eta$ and $E$ depending only on $r$ and $d$.
\end{proposition}

\begin{proof}[Proof of \Cref{thm:asymptotic}]
Take $I_{g,a}(i)=\ind{g(i)=a}$ and $Q_g=\varnothing$.
A uniformly random letter is a hit with probability $1/r$ at every vertex, so \Cref{lem:layered-witnesses}\ref{it:layered-hit} holds with $p=1/r$.
\Cref{sharp:packing} supplies~\eqref{eq:general-packing} with $k=d$ on every restriction.
\Cref{lem:layered-witnesses} gives a labeling $\chi$ with $\hit_g(\chi)+\real_{\cW_g}(\chi)\ge n/r-O(n^{1/2-1/(2d)})$ for every $g$.
If deleting $Y$ makes $\chi$ bad, then some $g\in\cF$ avoids the resulting partial labeling, and $\abs{Y}\ge\hit_g(\chi)+\real_{\cW_g}(\chi)$ by~\eqref{eq:witness-count}.
Hence the first statement holds for $n\ge\tvk+1$.
For the finitely many $n$ with $r\le n\le\tvk$, its right-hand side is negative once $C_{r,d}\ge\tvk/r$, so the statement holds trivially.
Taking $n=\lceil rt+C(t+1)^{1/2-1/(2d)}\rceil$ for a sufficiently large constant $C$ depending only on $r$ and $d$, the first statement gives tolerance $t$ for all sufficiently large $t$.
Together with the lower bound and the $d=1$ case discussed in the introduction, this proves the theorem.
\end{proof}

The same argument handles several maps on the same vertices at once, since \Cref{lem:layered-witnesses} uses only the size and packing of $\cF$, not that it is a net.
We use this for the rainbow partitions with individual vertex deletions in \Cref{thm:colored-large}.

\begin{lemma}\label{lem:simultaneous}
Fix $r,d\ge2$ and $b\ge1$. For any $b$ continuous maps $\Delta(V)\to\R^d$ on the same $n$ vertices, one $r$-partition has tolerance $t$ for every map whenever $t<n/r-C_{r,d,b}n^{1/2 - 1/(2d)}$.
\end{lemma}

\begin{proof}
For each map $f_j$ from the statement, choose a net $\cF_j$ and witness families as above, and apply the argument to the disjoint union of the families $\{j\}\times\cF_j$, so that a word lying in two nets keeps the witness family of each map.
The logarithm of the total net size is still $O(\log^2(en))$.
On every restriction the size of a separated family of fibers in the union is bounded by the sum of the $b$ packing bounds.
Apply \Cref{lem:layered-witnesses} to this union with $k=d$ and $Q_g=\varnothing$ to obtain one labeling for all the maps.
The deletion count applies separately to each map.
This proves the claim for $n\ge\tvk+1$, and for the finitely many smaller $n$ the right-hand side is negative once $C_{r,d,b}\ge\tvk/r$.
\end{proof}


\section{Geometric packing of clean color fibers}
\label{sec:geometric-packing}

We prove \Cref{sharp:packing} by deriving restrictions on clean words and using them to pack color fibers at the required scale.

For comparison, half-spaces in $\R^d$ have $O(l^d)$ traces on any $l$ points, and Haussler's packing lemma~\cite{Haussler}, in the form of~\cite[Lemma~2.1]{MatousekHalfspaces}, turns this into the packing bound $O((m/h)^d)$.
The color fibers of an arbitrary word have no such structure.
By maximality of the witness family, a word avoids no small good labeling outside the supports of its witnesses; we say that it is clean there.
Product Tverberg theorems~\cite{Simon,HMMZ} show that this rules out certain patterns of fibers.
Applied to single vertices, these restrictions give only polynomially many traces, with an exponent much larger than~$d$.
To reach the exponent $d$, we group the vertices into small packets on which the fibers are mostly constant.

In \Cref{sec:clean-words} we derive these restrictions.
One of them shows that the fibers have as few traces on packets as half-spaces have on points.
The others bound the number of different ways in which sampled words can label the vertices.
In \Cref{sec:packing-fibers} we group the words into balls of words that differ on few vertices.
Inside each ball, the second kind of bound lets us build packets, and the first then gives the required packing.

We use the same sampling argument in two directions, first sampling words to distinguish vertices and then sampling vertices to distinguish words.
In the following lemma the tests have a fixed probability distribution.
A row gives a binary value on every test and marks some tests exceptional.
Its exceptional mass is the probability of a marked test, and the distance between two rows is the probability that their original values differ.
Erasing the marked values gives a partial binary class.
Its VC dimension is the largest number of tests on which all binary patterns occur with no marks.
The following lemma is a version of Haussler's packing lemma for such classes.
If the rows are far apart and rarely marked, a few random tests already distinguish most of them, so a bound on the number of traces bounds the number of rows.
Throughout this section, the constants implied by $O(\cdot)$ and $\lesssim$ depend only on $r$ and $d$.

\begin{lemma}\label{sharp:sampling}
Fix $v$ and $0<\delta\le1$.
Consider $N$ rows that are pairwise $\delta$-separated before erasure and whose partial class has VC dimension at most $v$.
Assume that their mean exceptional mass is at most $c_v\delta$, for a sufficiently small constant $c_v>0$ depending only on $v$.
Then on $l\defeq\lceil16(v+1)/\delta\rceil$ independent tests, the expected number of distinct traces unmarked throughout is at least $N/2$.
\end{lemma}

\begin{proof}
Use the one-inclusion predictor for partial classes~\cite[Lemma~35]{AHHM}.
For a row of exceptional mass $e$, its sample has no marks with probability
at least $1-le$.
Conditional on this event the tests are independent
draws from its clean domain, where the predictor has expected error
at most $v/(l+1)$.
The expected error under the full test distribution is at most $v/(l+1)+e$.
Thus the probability that the row fails to give a clean trace predicting
it within distance $\delta/2$ is at most $le+2(e+v/(l+1))/\delta$.
For small $c_v$ the mean failure probability is below $1/2$.
With distance strictly less than $\delta/2$, the predicted function identifies at most one row by the triangle inequality.
\end{proof}

\subsection{Restrictions on clean words}\label{sec:clean-words}

Return to the notation of \Cref{sec:sharp}.
A \emph{color fiber} is a set $g^{-1}(a)$. We call $g$ \emph{clean} on $W$ if it avoids no good labeling supported on at most $K$ vertices of $W$.
Maximality of the witness family implies that $g$ is clean on $V\setminus T_g$.
We verify \eqref{eq:general-packing} for their indicators with exponent $d$.
Here we establish the trace and profile bounds needed in \Cref{sec:packing-fibers}.

The first three parts below use the same argument.
A product Tverberg theorem gives pairwise disjoint faces whose images have a common point.
Suppose that a clean word equals a label $a$ on $r-1$ of these faces and avoids $a$ on another.
Prescribing $a$ on the latter and the other $r-1$ labels on the former gives a good labeling avoided by the word, which contradicts cleanliness.

Put $k\defeq d+1$ and $J\defeq(2d+1)(q-1)+1$. For any continuous
$F\colon\Delta(\{0,\ldots,k\})\times\Delta([J])\to\R^d$, Simon's product Tverberg theorem~\cite[Theorem~1.3]{Simon} with exponent blocks $\{1\}$ and
$\{2,\ldots,1+\log_2q\}$ gives points $p_+,p_-$ of disjoint support and points
$z_1,\ldots,z_q$ of pairwise disjoint support such that
all $F(p_\pm,z_j)$ coincide. The shared coordinates follow from the test map in Simon's proof, whose entries are $F(p_\pm,z_j)$ minus their common average~\cite[Sections~2.4 and 5.3]{Simon}.
Thus we obtain a $2\times q$ grid of points of the product with pairwise disjoint supports, all with the same image under $F$.
We call this \emph{Simon's coincidence}.

In the notation of~\cite[Theorem~1.3]{Simon}, we take the prime $2$ and split $[1+\log_2q]$ into the blocks $C_1=\{1\}$ and $C_2=\{2,\ldots,1+\log_2q\}$.
These are the exponent blocks above: an element $s$ of $C_j$ contributes the term $d\,2^{s-1}$ to the dimension of the $j$th simplex, and the block $C_j$ itself contributes $2^{\abs{C_j}}-1$.
The block sizes $1$ and $\log_2q$ give the two points $p_\pm$ and the $q$ points $z_j$.
The theorem is then stated for simplices of dimensions $d+1$ and $d(2+4+\cdots+q)+q-1=(2d+1)(q-1)$, which have $d+2$ and $J$ vertices.

Write $A,B$ for the supports of $p_+,p_-$. We use $p\otimes z$ for the point with barycentric coordinates $p_i z_j$. Take
$K=\max\{(d+2)J,\,2^{d+1}J,\,(2q-1)^d\}$.
It bounds the number of sites used in each of the three arguments below.

\paragraph{Repeated sites}

A packet consists of $J$ distinct sites. On $l$ disjoint packets, consider the traces
of the fibers $g^{-1}(a)$ for words clean on the union, counting only fibers that contain or miss each packet in its entirety. Their number is $O((1+l)^d)$.
This is the analogue of the bound $O(l^d)$ for half-spaces, with packets in place of points.

To prove the bound, adjoin the complements of the traces.
We show that the resulting class shatters no $k+1=d+2$ packets.
If $k+1$ packets were shattered, map $(u,z)$ to $f(u\otimes z)$, indexing the vertices by packet and by position within that packet.
At Simon's coincidence, some fiber is one on every packet of $A$ and zero on those of $B$, or
vice versa.
On one side $g$ has the constant label $a$, and on the other it avoids $a$.
Each side has $q$ disjoint supports whose images contain the common point. Prescribe $r-1$ distinct labels other than $a$ on disjoint supports from the constant side, and $a$ on one opposite support.
This contradicts cleanliness on the $(d+2)J$ sites.

Thus the complement-closed trace class has VC dimension at most $d+1$.
Fix one packet.
The traces taking value zero there have VC dimension at most $d$ on the others.
Indeed, if they shattered $d+1$ others, their complements would realize all the same patterns with value one on the fixed packet.
Sauer's lemma bounds the number of pinned traces by $O((1+l)^d)$, and complementation accounts for the other half.

Also, shattering $(d+2)J$ individual sites would shatter $d+2$ disjoint packets.
Consequently, on $l$ individual sites, clean full words have $O((1+l)^v)$ traces for some fixed $v$, by applying Sauer's lemma to each color and multiplying.
This weak bound is used only in the first step of \Cref{sec:packing-fibers}, to obtain a crude packing of the words.

\paragraph{Two small corners}

For half-spaces, the analogous statement is that $d+1$ half-spaces in $\R^d$ always leave at least one of the $2^{d+1}$ cells empty.
For clean words we only show that two cells are small, which suffices for counting profiles below.

A corner of $k$ binary tests is the set of vertices with a given vector of test values. For $k$ tests $\ind{g_j=a_j}$ whose words are clean on $W$, if all $2^k$ corners occur on $W$, at least two contain fewer than $B_0\defeq r^kJ$ sites.

Suppose to the contrary that there is a corner $e$ such that every other corner has at least $B_0$ sites.
We apply Simon's coincidence to a continuous family of mixtures of corners, chosen so that the two sides of the coincidence lie on opposite sides of a single test.
In each other corner retain $J$ sites with identical actual $k$-tuple of labels. At $e$ choose just one representative and identify all $J$ copies with it. For $p=(p_0,\ldots,p_k)$ in the first simplex, let $\beta(p)$ be the product distribution on corners whose $i$th bit agrees with $e_i$ with probability $p_i/\norm{p}_\infty$, $1\le i\le k$. This depends continuously on $p$.

Apply Simon's coincidence to $f(\beta(p)\otimes z)$, identifying the
copies of $e$. Exchange $p_+,p_-$ so $0\notin\supp(p_+)$,
and choose any largest coordinate $i$ of $p_+$. Every corner used
on the plus side has bit $e_i$, and every corner on the minus side
has the opposite bit. If neither side uses $e$, the bit-one side has
constant label $a_i$, which is absent on the other side. If a side uses
$e$, all of its first coordinates indexed by $1,\dots,k$ are positive,
so the opposite point must be vertex $0$. Its distribution is concentrated
on the corner opposite $e$, where $g_i$ has a single label. This label is absent on the side using $e$, since the two sides have opposite values of the test $\ind{g_i=a_i}$.

In either case take $r-1$ supports on the constant side, which omits
$e$, and one on the other. They are pairwise disjoint by the copy
indices and the opposite bits. Prescribing the constant side's label on the opposite support and
assigning the other $r-1$ labels bijectively to the constant-side supports gives an avoided good labeling
on at most $2^{d+1}J$ sites, contradicting cleanliness.

\paragraph{A forbidden grid}

This configuration arises in the counting of profiles below: the coordinates correspond to groups of sampled words, and each level to one word in a group.

Put $b_0\defeq2q-1$. Suppose the vertices of a copy of $[b_0]^d$ have a common reference label $a$, and that for each coordinate and level there is a word clean on the grid that differs from $a$ exactly on that level.
Apply the product Tverberg theorem of Holmsen, McCourt, McGinnis, and Zerbib~\cite[Theorem~1]{HMMZ} to the simplex on this grid. Along one coordinate it gives a partition of $[b_0]$ into $q$ nonempty sets such that the faces on the corresponding slabs have intersecting images.
One set is a singleton since $b_0<2q$. Its word avoids $a$ throughout that slab and equals $a$ everywhere else.
Assign $a$ to the singleton slab and a different one of the remaining $r-1$ labels to each of $r-1$ other slabs. This gives an avoided good labeling on at most $b_0^d\le K$ vertices, contradicting cleanliness.

\paragraph{Counting profiles}

Give the words a probability distribution $\mu$ and fix a reference word $b$. At vertex $i$ write
\[
 e_i\defeq\Prob_{g\sim\mu}(i\in T_g),\qquad t_i\defeq\Prob_{g\sim\mu}(g(i)\ne b(i)).
\]
Sample $l\ge1$ words independently. The profile of $i$ is the tuple of their labels at $i$.
Count distinct profiles only on vertices for which $e_i+t_i\le\xi$ and $i$ lies outside every sampled $T_g$. For some $\lambda=\lambda(r,d)>0$, the expected count satisfies
\begin{equation}\label{sharp:exp}
   \Ex[\text{number of distinct clean profiles}]\lesssim l^{d-1}+l^d\xi^\lambda.
\end{equation}
A profile records how the sampled words label a vertex.
If $\xi$ is small, the counted vertices are rarely exceptional and rarely labeled differently from $b$.
In the proof, the term $l^{d-1}$ comes from monomials of degree less than $d$, and the term $l^d\xi^\lambda$ from the small probability that $d$ sampled words deviate together at some counted vertex.

Fix a reference color $a$ and restrict attention to the vertices with $b(i)=a$. For a fixed sample of $l$ words, encode
their labels by the $(r-1)l$ tests for
labels other than $a$ and retain one site per distinct profile.
Let $L$ be the span over $\mathbb{F}_2$ of monomials of degree at most $d$
in those tests. Then the number of retained sites is at most
$2B_0\dim L$. Indeed, whenever $d+1$ tests are shattered, the indicators
of two small corners have the same top monomial. Their sum has
degree at most $d$ and is supported on at most $2B_0$ sites. Both corners are nonempty, so this sum is a nonzero function in $L$. Deleting its support decreases the dimension of the restricted space by at least one. On the final set
the indicator of a missing corner reduces each degree-$(d+1)$
monomial to lower degrees. Hence all monomials reduce to degree at most $d$. In particular $L$ contains each remaining profile's indicator, a product of tests and their complements. This bounds the remaining number of sites by the remaining dimension and proves the bound $2B_0\dim L$.

It remains to bound the expected number of monomials of degree at most $d$ that are nonzero on the counted vertices.
There are $O(l^{d - 1})$ monomials of lower degree. A nonzero squarefree monomial of degree $d$ requires $d$ distinct word positions to deviate together at a vertex outside all their exceptional sets. Write $\pi$ for the probability that $d$ independent words do so at a vertex of reference color $a$ with $e_i + t_i \leq \xi$, exceptional for none of the $d$ words.

To bound $\pi$, we find vertices at which groups of $d$ words deviate together, and arrange them into the grid excluded above.
Sample $b_0$ independent words in each of $d$ groups, where $b_0=2q-1$ as above. A transversal chooses one word from each group.
With probability at least $\pi^{b_0^d}$ every transversal has such a vertex. To see this, start with one word in each group and replicate one group at a time. Given the other groups, if the conditional probability of success for one copy is $p$, the probability of success for all $b_0$ copies is $p^{b_0}$. Jensen's inequality gives $\Ex p^{b_0}\ge(\Ex p)^{b_0}$ at each replication.

Choose a site for each successful transversal using only its own words.
Unconditionally, the probability that any outside word marks or deviates at a chosen site is at most $d b_0^{d+1}\xi$ by the union bound.
If every transversal succeeds and no outside word marks or deviates at its chosen vertex, the vertices are distinct.
Indeed, a word belonging to one transversal but not another deviates at the first vertex and agrees with $a$ at the second.
The vertices therefore form a grid on which every sampled word is clean and deviates exactly on its own level.
The forbidden-grid argument above excludes this configuration.
Cleanliness therefore forces $\pi^{b_0^d}\le d b_0^{d+1}\xi$.
Each of the $O(l^d)$ degree-$d$ monomials is nonzero with probability $O(\xi^\lambda)$ for $\lambda=b_0^{-d}$.
Summing over the $r$ reference colors proves \eqref{sharp:exp}.

Since $L$ is spanned by $O((1+l)^d)$ monomials, the bound $2B_0\dim L$ alone shows that, even without the restriction on $e_i+t_i$, there are $O((1+l)^d)$ clean profiles.
Thus the partial binary rows obtained by testing membership in one color have bounded VC dimension when vertices are rows and words are tests.

\subsection{Packing the color fibers}\label{sec:packing-fibers}

Restrict the words and their fibers to any $m$ vertices, and put $k_m\defeq m^{1-1/d}$. The distance between two words is the number of vertices where they differ. For two fibers it is the size of their symmetric difference. A family is $h$-separated if every pair is at distance at least $h$.

The proof has three steps.
First, the weak trace bound for clean full words gives a crude packing of the words, which we use to cover them by few balls.
Inside one ball the words are close to the center, and~\eqref{sharp:exp} lets us group most vertices into packets on which the fibers of most words are constant.
Finally, the packet trace bound gives the sharp packing inside each ball.

\begin{proof}[Proof of \Cref{sharp:packing}]
Take a packing of $N$ fibers of one color, choosing one full word per
fiber. Set $U\defeq\eta h$. At any full-word separation $h\le D\le m$, these
words have packing number $O((m/D)^v)$ for a fixed $v$.
Indeed, testing whether the label at a uniformly random vertex equals an independently chosen uniform color gives separation at least $2D/(rm)$ and gives exceptional
mass at most $U/m$. The clean full-word trace bound and
\Cref{sharp:sampling} apply, since the number of clean traces on $l$ such tests is bounded by the number of clean words on the sampled vertices. For $m<J$ the proposition follows by
enlarging the constant.

We cover the words by balls of radius $T\defeq m\min\{1,(h/(A k_m))^{d/\lambda}\}$ for a large
constant $A$. This choice will keep the expected number of marked vertices below a small multiple of $h$.
The exponent $v$ is large, but it enters only through the number of balls, that is, through the factor with exponent $E$ in~\eqref{eq:general-packing}.

If $T<h$, the full words are already $h$-separated and $N\lesssim(m/h)^v\le(m/T)^v$. Since $(m/T)^v\lesssim\max\{1,k_m/h\}^{dv/\lambda}$, this proves the claim in this case. Assume $T\ge h$. Then a maximal $T$-packing covers them by $O((m/T)^v)$ balls. Since $(m/T)^v\lesssim\max\{1,k_m/h\}^{dv/\lambda}$, it suffices to bound the number of fibers in one ball by $O((m/h)^d)$.

Let $\mu$ be uniform on the packed words in the ball, with center $b$.
Then $\sum_i e_i\le U$ and $\sum_i t_i\le T$. For the fixed fiber color $a$, give the sites the distance $\Prob_\mu[\ind{g(i)=a}\ne \ind{g(j)=a}]$. We group them into disjoint packets of size $J$.

Write $e^*_j$ for the $j$th largest exceptional probability among all
$m$ sites. Of any $w\ge J$ remaining sites, at least half satisfy
$e_i\le e^*_{\lceil w/4\rceil}$ and $e_i+t_i\le4(T+U)/w$. For a sufficiently large constant $D_0$, put
\[
 \delta_w\defeq D_0\big(e^*_{\lceil w/4\rceil}
                   + T^{\lambda/d}w^{-(1+\lambda)/d}\big).
\]
If $\delta_w<1$, \Cref{sharp:sampling} and \eqref{sharp:exp} bound a
$\delta_w$-packing of these sites by
$O(\delta_w^{-(d-1)}+\delta_w^{-d}(T/w)^\lambda)$.
Indeed, an unmarked binary trace is a projection of the full word
profile. For large $D_0$ this bound is less than $w/(2J)$, since
$T\ge1$ and $(1+\lambda)/d\le1/(d-1)$. The balls around a maximal packing cover at least $w/2$ sites, so one ball contains $J$ of them. Under $\mu$, the probability that any of their membership bits differs from the center's bit is at most $J\delta_w$. If
$\delta_w\ge1$, any $J$ sites suffice. Remove this packet and repeat.

For each word mark every site in a packet meeting $T_g$ or having
nonconstant fiber bits, and mark the fewer than $J$ leftover sites.
Disjointness bounds the first contribution by $J u_g$.
As $w$ decreases, each $e_j^*$ is charged at most four times, so the
expected total number of marked sites is
\[
 O\!\left(1+U+\sum_w\delta_w\right)
 =O\!\left(U+T^{\lambda/d}m^{1-(1+\lambda)/d}\right)
 =O\!\left((\eta+1/A)h\right).
\]
Here $(1+\lambda)/d<1$ and $T\ge1$. At a uniform site the fibers still
have separation $h/m$. Taking $\eta$ small and $A$ large, apply
\Cref{sharp:sampling} with these marks. On an unmarked sample each word is clean on the union of the sampled packets and its membership bit is constant on each packet. Repeated draws from a packet
repeat its bit, so the traces satisfy the $O((1+l)^d)$ packet bound. This gives $O((m/h)^d)$ fibers in the ball.
Summing over the $r$ colors completes the proof.
\end{proof}


\section{Colorful partitions with large tolerance}
\label{sec:colored-large}

Let $V=C_1\sqcup\cdots\sqcup C_N$, where each color class $C_a$ has $r$ vertices.
A partition $V=A_1\sqcup\cdots\sqcup A_r$ is \emph{rainbow} if $\abs{A_i\cap C_a}=1$ for all $i$ and $a$.
We distinguish between deleting $t$ whole color classes and deleting $t$ individual vertices, and between ordinary face intersections and intersections with equal barycentric coefficients.

For whole-class deletions, we apply \Cref{sec:balancing} with the color classes as sites, so that $n=N$ there, and the letters of $A$ are shifts or permutations acting on a class; we call them \emph{actions}.
Each net word $g$ specifies a list $L_g(i)\subseteq A$ of actions compatible with avoidance on class $i$.
The hit indicator for action $a$ is $I_{g,a}(i)=\ind{a\notin L_g(i)}$.
If $g$ avoids the surviving labeling, every hit class must have been deleted.
For each $g$, we choose witnesses that are good assignments using only actions in the lists.
A deletion that destroys the intersection must also meet the support of every realized witness.
These supports are disjoint and contain no hits, so the realized witnesses count additional deletions.

\begin{corollary}\label{cor:class-deletions}
In \Cref{lem:layered-witnesses}, the packing hypothesis may be replaced by the following trace condition.
Fix $k>1$.
For each action $a\in A$ and every set of $l$ sites, the hit rows $I_{g,a}$ have $O((1+l)^k)$ distinct traces realized by words unmarked on all $l$ sites.
\end{corollary}

\begin{proof}
The trace bound gives bounded VC dimension after the marked entries are erased, since a shattered $l$-set has $2^l$ unmarked traces.
Consider an $h$-packing on $m$ sites with $u_g\le\eta h$, for one fixed action.
Apply \Cref{sharp:sampling} at distance $h/m$ with uniform tests.
For sufficiently small $\eta$, at least half the packing size is bounded by the expected number of unmarked traces on $O(m/h)$ draws.
Thus \eqref{eq:general-packing} holds with $E=0$, also after summing over the finitely many actions.
Apply \Cref{lem:layered-witnesses} to these hit indicators and the given witnesses.
\end{proof}

\begin{theorem}\label{thm:colored-large}
Fix $r,d\ge2$.
For continuous maps $\Delta(V)\to\R^d$, the following guarantees for rainbow partitions hold as $t\to\infty$.
\begin{enumerate}
\item\label{it:individual} \emph{Individual vertex deletions.}
The minimum number of classes guaranteeing tolerance $t$ is $t+\Theta_{r,d}(t^{1/2-1/(2d)})$.
\item\label{it:whole-equal} \emph{Whole-class deletions with equal coefficients.}
For prime-power $r$, put $m\defeq(r-1)d$.
Then $rt+O_{r,d}(t^{1/2-1/(2m)})$ classes suffice to retain an intersection with equal barycentric coefficients after any deletion of $t$ classes.
\item\label{it:whole-ordinary} \emph{Whole-class deletions with ordinary intersections.}
Let $q$ be the least prime power at least $r$.
Then $p_r^{-1}t+O_{r,d}(t^{1/2-1/(2\tvk)})$ classes suffice to retain an intersection after any deletion of $t$ classes.
\end{enumerate}
\end{theorem}

\begin{proof}
\ref{it:individual} Write $C_u=\{v_{u,j}:j\in\Z/r\Z\}$.
For each $j$ restrict $f$ to the face on the vertices $v_{u,j}$, identifying this face with $\Delta([N])$.
Apply \Cref{lem:simultaneous} to these $r$ maps and let $c(u)\in\Z/r\Z$ be the common part label of $u$.
Assign $v_{u,j}$ to part $c(u)+j$.
Each class is rainbow, and within each column $j$ the parts have undergone a common cyclic relabeling.
An intersection surviving in any column is an intersection for the full partition.
A deletion that destroys the intersection must therefore remove at least $N/r-O_{r,d}(N^{1/2 - 1/(2d)})$ vertices in each of the $r$ disjoint columns.
This gives the upper bound.
Conversely, a guarantee on $N$ classes gives an ordinary guarantee on $rN$ vertices, so \eqref{eq:asymptotic} gives the lower bound.

For \ref{it:whole-equal} and~\ref{it:whole-ordinary}, we use the whole-class setup above, with shifts and permutations as the respective actions.
To apply \Cref{cor:class-deletions}, we bound the number of different hit patterns a fixed action can produce on $l$ unmarked classes.
A bound of order $l^k$ gives a rounding loss of order $N^{1/2 - 1/(2k)}$.

\ref{it:whole-equal} Write $r=p^a$, let $G\defeq(\Z/p\Z)^a$, and index each class as $C_u=\{v_{u,h}:h\in G\}$.
A shift $s_u\in G$ puts $v_{u,h-s_u}$ in part $h$.
Call a partial shift assignment good if the surviving faces have an intersection with equal coefficients.
On any $m+1$ classes the shift construction in the proof of \Cref{thm:small}\ref{it:small-rainbow} gives a good assignment at $t=0$.
Adding classes preserves goodness by giving them coefficient zero.
\Cref{lem:avoidance} and \eqref{eq:net-entropy} give a net of size $\exp(O_{r,d}(\log^2(eN)))$ for the bad shifts.
Here $L_g(u)=G\setminus\{g(u)\}$, so a uniform shift lies outside its list with probability $1/r$.

For each $g$ choose a maximal disjoint family of good assignments on at most $m+1$ classes using only shifts in its lists.
Mark their supports.
For a fixed shift $s$, the fibers $\{u:g(u)=s\}$, with marked entries erased, have VC dimension at most $m$.
Indeed, on $m+1$ shattered classes take a good assignment $h$.
Some word, unmarked on these classes, would satisfy $g(u)=s$ exactly where $h(u)\ne s$.
It would avoid $h$ on all of them, contradicting maximality.
Sauer's lemma gives $O((1+l)^m)$ unmarked traces on $l$ classes.
\Cref{cor:class-deletions} with $Q_g=\varnothing$ now forces at least $N/r-O_{r,d}(N^{1/2 - 1/(2m)})$ deletions.

\ref{it:whole-ordinary} Order the vertices within each class, and let $\cF$ be an avoidance net for the bad partial vertex labelings given by \Cref{lem:bad-net}\ref{it:bad-net-net}.
Applying \eqref{eq:net-entropy} with $n=rN$ and $\kappa=\tvk$ gives $\log(2\abs{\cF})=O_{r,d}(\log^2(eN))$.
An action $\pi\in S_r$ puts vertex $j$ in part $\pi(j)$.
Thus $L_g(u)$ consists of the permutations differing from $g$ at every vertex of $C_u$.
By Sober\'on's permutation lemma~\cite[Lemma~4.3]{SoberonRandom}, its largest possible size is $M\defeq(1-p_r)r!$.
A class with a smaller list has hit probability at least $p_r+1/r!$.
Let $Q_g$ be the set of such classes, and mark them first.
Every unmarked class then has a list of size $M$.
On the remaining classes choose a maximal disjoint family of good rainbow assignments on at most $\tvk+1$ classes using only permutations in their lists, and mark their supports as well.

Two distinct lists of size $M$ together allow every label at some vertex position.
Otherwise, at each position choose a label missed by both lists.
Both would be contained in the avoidance list of the resulting word, whose size is at most $M$.
Now suppose that on $\tvk+1$ classes one could specify two distinct lists at each class and realize every choice between the two by a word unmarked throughout.
In each class select the vertex position just described.
By \Cref{lem:bad-net}\ref{it:bad-net-good}, the $\tvk+1$ selected vertices admit a good $r$-labeling.
At each class choose a list and a permutation in it giving the selected vertex its prescribed label.
A word realizing those lists would admit a further disjoint good rainbow assignment, contradicting maximality.

Thus on any sample the family of list patterns realized without marks has Natarajan dimension at most $\tvk$.
Its alphabet is finite for fixed $r$, so the multiclass Sauer lemma~\cite{HausslerLong} gives $O_{r,d}((1+l)^{\tvk})$ such patterns on $l$ classes.
For each fixed $\pi$, the indicators $\ind{\pi\notin L_g(u)}$ have at most as many unmarked traces.
\Cref{cor:class-deletions}, with the surplus $1/r!$ on smaller lists, forces at least $p_rN-O_{r,d}(N^{1/2 - 1/(2\tvk)})$ deletions.
Inverting the two bounds on deletions proves~\ref{it:whole-equal} and~\ref{it:whole-ordinary}.
\end{proof}

\Cref{prop:colored-finite} gives explicit finite bounds in all three cases, including $d=1$.


\section{Concluding remarks}
\label{sec:conclusion}

We showed that the main affine bounds for Tverberg partitions with tolerance have topological counterparts: the bound of Sober\'on and Strausz for small tolerance when $r$ is a prime power, and the sharp asymptotic $rt+\Theta_{r,d}(t^{1/2 - 1/(2d)})$ for fixed $r,d\ge2$.
The most natural remaining problem is to connect these two regimes.
For a prime power $r$, \Cref{thm:small} gives $\Ntop(r,d,t)\le(t+1)(r-1)(d+1)+1$ only when $rt\le(r-1)(d+1)$, a restriction that comes from a single pigeonhole step in the proof of \Cref{lem:gluing}, while \Cref{cor:uniform} recovers the same bound once $d\ge2$ and $t\ge T_r$.
Is it true that $\Ntop(r,d,t)\le(t+1)(r-1)(d+1)+1$ for every prime power $r$ and every $t\ge0$?

\Cref{cor:uniform} also shows that, when $r$ is not a prime power, the failure of the topological Tverberg bound at $t=0$ does not persist: the affine bound holds again for all $t\ge T_r$, independently of the dimension.
It would be interesting to know how small this threshold can be taken.
For whole-class deletions, what is the optimal order of the error term in each of the two rainbow bounds?

We highlight that a Tverberg-type question closely related to tolerance is the existence of higher-order Tverberg cores.  In this case, we seek to find a point $x$ in $\R^d$ such that for any deletion of $t$ vertices the restriction of $f$ still has a Tverberg $r$-partition such that $x$ lies in the common intersection of all parts.  In other words, the partition is allowed to change while the point of intersection remains fixed.  The existence of higher-order Tverberg cores for continuous maps has been studied recently~\cite{SoberonCores}.  There might be interesting versions of Tverberg that combine tolerance with higher-order cores.

\paragraph{Statement of AI use}
ChatGPT (OpenAI) was used to assist with proof development and manuscript preparation. The authors developed the initial proof strategies, and subsequent discussions with ChatGPT contributed to developing and revising the  arguments. Claude (Anthropic) was also used to assist with revising the exposition.
The authors have verified all arguments and take full responsibility for the final content.


\bibliographystyle{plainurl}
\bibliography{references}


\appendix
\crefalias{section}{appendix}

\section{A planar counterexample to the universal center conjecture}
\label{app:counterexample}

We start by recalling universal centers from the introduction.
Let $f\colon\Delta(V)\to\R^d$ be continuous, and let $C=C_1\sqcup\cdots\sqcup C_r$ be a partition of a subset $C\subseteq V$ into possibly empty parts.
A vertex $v\in V\setminus C$ \emph{blocks} $(C_1,\ldots,C_r)$ if
\begin{equation}\label{eq:blocks}
 f\bigl(\Delta(C_j\cup\{v\})\bigr)\cap\bigcap_{i\ne j}f\bigl(\Delta(C_i)\bigr)=\varnothing
 \qquad\text{for every }j\in[r],
\end{equation}
that is, if $v$ cannot be added to any part to give a Tverberg $r$-partition of $C\cup\{v\}$.
If no vertex of $V\setminus C$ blocks $(C_1,\ldots,C_r)$, we call it a \emph{universal $\abs{C}$-vertex center} of $f$.
We call such an ordered partition $(C_1,\ldots,C_r)$ with $\abs{C}=(r-1)(d+1)$ a \emph{candidate center}, and we say that a vertex is \emph{outside} it if the vertex lies in $V\setminus C$.
By monotonicity, adding an outside vertex to any part of a universal center gives a universal center, so if $\abs{V}\ge(r-1)(d+1)$, then $f$ has a universal center with at most $(r-1)(d+1)$ vertices if and only if it has a universal center that is a candidate center.
As noted in the introduction, for $C\neq V$, $(C_1,\ldots,C_r)$ is a universal center if and only if $C$ is a Tverberg center~\cite{KimLew} of some partition $V=A_1\sqcup\cdots\sqcup A_r$ with $A_i\cap C=C_i$.

We disprove the following conjecture of Kim and Lew.

\begin{conjecture}[{Kim and Lew~\cite[Conjecture~7.2]{KimLew}}]\label{conj:KimLew}
Let $d\ge 1$ and let $r\ge 2$ be a prime power.
Every continuous map $f\colon\Delta(V)\to\R^d$ with $\abs{V}\ge(r-1)(d+1)+2$ has a universal $((r-1)(d+1))$-vertex center.
\end{conjecture}

Kim and Lew phrase \Cref{conj:KimLew} in terms of faces: there exist pairwise disjoint sets $A_1,\ldots,A_r\subseteq V$ and a set $C\subseteq V$ with $\abs{C}=(r-1)(d+1)$ such that $\bigcap_i f\bigl(\Delta(A_i\cap(C\cup\{v\}))\bigr)\ne\varnothing$ for every $v\in V\setminus C$.
By monotonicity, the vertices in no $A_i$ may be added to $A_1$, so this asks exactly for a Tverberg center of size $(r-1)(d+1)$, which by the equivalence above amounts to a universal $((r-1)(d+1))$-vertex center.

This appendix section gives a counterexample for the above conjecture by Kim and Lew for $r=d=2$. 
For every \(r\ge2\), \Cref{app:family} gives counterexamples in infinitely many dimensions.

\begin{remark}\label{rem:center-known}
Universal $((r-1)(d+1))$-vertex centers exist for every affine map~\cite[Theorem~1.10]{KimLew}.
Kim and Lew state this for finite point sets; if $f$ has repeated vertex images, we apply it to affine maps with distinct vertex images converging to $f$, and since there are only finitely many candidate centers, a single $(C_1,\ldots,C_r)$ is a universal center for infinitely many of them.
For each outside vertex $v$, a further subsequence fixes a part $C_j$ to which $v$ can be added, and by compactness a limit of the corresponding common points lies in $f(\Delta(C_j\cup\{v\}))\cap\bigcap_{i\ne j}f(\Delta(C_i))$.
They also exist for every continuous map when $d=1$: if $f(v_1)\le\cdots\le f(v_m)$, then the parts $C_i\defeq\{v_i,v_{m+1-i}\}$ for $i<r$ and $C_r\defeq\varnothing$ form a universal $2(r-1)$-vertex center, since by the intermediate value theorem every remaining vertex can be added to $C_r$.
Hence $d=2$ is the first dimension in which a counterexample can occur, and by the affine case the drawing used below cannot be a straight-line drawing.
\end{remark}

\begin{proposition}\label{prop:planar}
There is a continuous map $f\colon\Delta(V)\to\R^2$ with $\abs{V}=8$ that has no universal $3$-vertex center for $r=2$.
In particular, \Cref{conj:KimLew} fails for $r=d=2$ and $\abs{V}=8$.
\end{proposition}

\begin{proof}
Let $V=\{L_1,\ldots,L_4,R_1,\ldots,R_4\}$ and write $f=(f_1,f_2)$.
Let $f_1\colon\Delta(V)\to\R$ be the affine map determined by
\begin{equation}\label{eq:planar-f1}
    f_1(L_i)\defeq i,\qquad
    f_1(R_i)\defeq 4+i\qquad (i\in[4]),
\end{equation}
and set $f_2(v)\defeq0$ for every $v\in V$, so that $f$ places $L_1,\ldots,L_4,R_1,\ldots,R_4$ at the points $(1,0),\ldots,(8,0)$ of the horizontal axis.
We identify each vertex with its image under $f$, and we call $\{L_1,\ldots,L_4\}$ and $\{R_1,\ldots,R_4\}$ the left and right halves of $V$.
Write $a<b$ when $f_1(a)<f_1(b)$.
On each edge $ab$, choose $f_2$ so that the edge maps onto a semicircle $E_{ab}$ with diameter $f(a)f(b)$.
Choose the lower semicircle precisely for the edges $L_iR_j$ with
\begin{equation}\label{eq:semicircle-rule}
    \abs{i-j}=1
    \qquad\text{or}\qquad i=j\in\{1,4\},
\end{equation}
and choose the upper semicircle for every other edge, as shown in \Cref{fig:planar}(a).
We call an edge \emph{upper} or \emph{lower} according to its semicircle, and refer to this as its \emph{side}.
To reduce cases, we use the reflection in the vertical line midway between $L_4$ and $R_1$, which exchanges $L_i$ with $R_{5-i}$ and preserves~\eqref{eq:semicircle-rule}.
Two independent semicircles intersect exactly when their endpoints alternate along the axis and their sides agree, as shown in the first three panels of \Cref{fig:planar}(b).

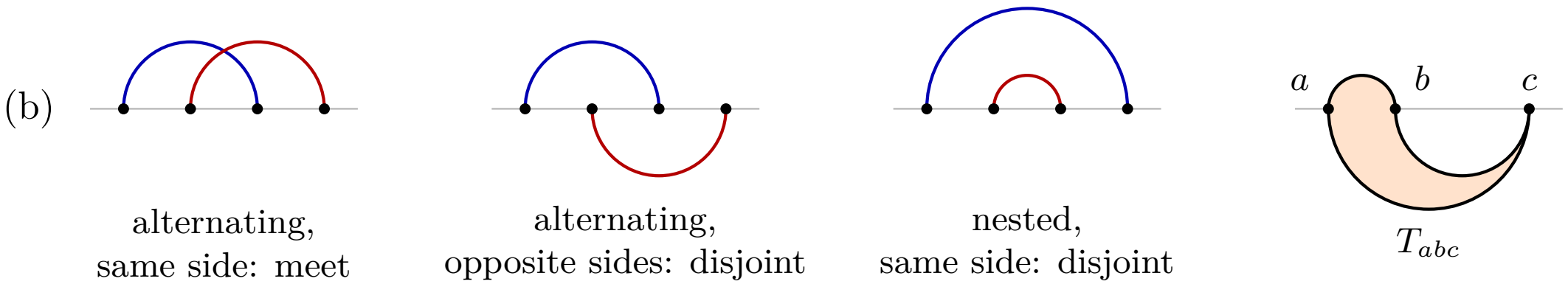
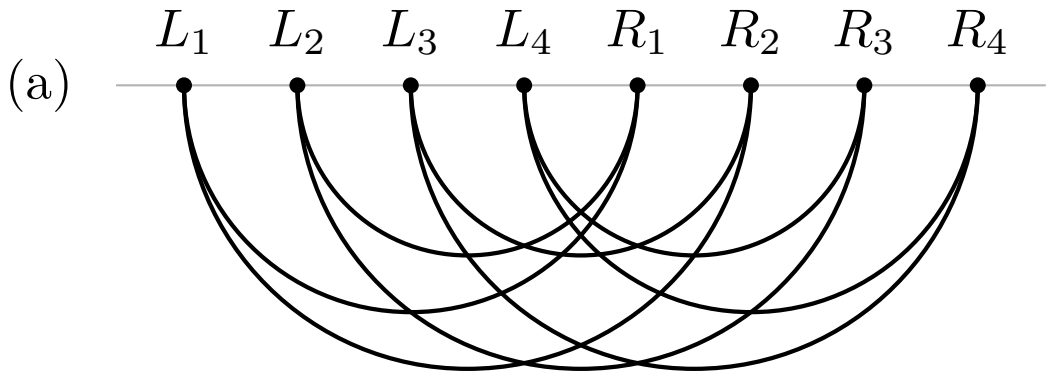
\begin{figure}[htbp]
\centering
\begin{tikzpicture}[x=0.75cm,y=0.75cm,baseline=(current bounding box.center)]
\node[font=\small,anchor=east] at (0.2,0) {(a)};
\draw[gray!60] (0.4,0)--(8.6,0);
\foreach \a/\b in {1/5,1/6,2/5,2/7,3/6,3/8,4/7,4/8}
  \draw[thick] (\a,0) arc[start angle=180,end angle=360,radius={(\b-\a)/2}];
\foreach \x/\n in {1/L_1,2/L_2,3/L_3,4/L_4,5/R_1,6/R_2,7/R_3,8/R_4} {
  \fill (\x,0) circle (1.5pt);
  \node[above=2pt,font=\small] at (\x,0) {$\n$};
}
\node[anchor=west,font=\small] at (9.6,-1) {$\begin{array}{c|cccc}
 & R_1 & R_2 & R_3 & R_4\\\hline
L_1 & - & - & + & +\\
L_2 & - & + & - & +\\
L_3 & + & - & + & -\\
L_4 & + & + & - & -
\end{array}$};
\end{tikzpicture}

\bigskip
\begin{tikzpicture}[x=0.6cm,y=0.6cm]
\node[font=\small,anchor=east] at (0.2,0) {(b)};
\foreach \s/\pa/\pb/\qa/\qb/\qs/\t in {
    0/1/3/2/4/180/{alternating,\\ same side: meet},
    6/1/3/2/4/-180/{alternating,\\ opposite sides: disjoint},
    12/1/4/2/3/180/{nested,\\ same side: disjoint}} {
  \begin{scope}[shift={(\s,0)}]
  \draw[gray!60] (0.5,0)--(4.5,0);
  \draw[figblue,thick] (\pa,0) arc[start angle=180,end angle=0,radius={(\pb-\pa)/2}];
  \draw[figred,thick] (\qa,0) arc[start angle=180,end angle=180-\qs,radius={(\qb-\qa)/2}];
  \foreach \x in {1,...,4} \fill (\x,0) circle (1.4pt);
  \node[font=\footnotesize,align=center] at (2.5,-2) {\t};
  \end{scope}
}
\begin{scope}[shift={(18,0)}]
\draw[gray!60] (0.5,0)--(4.5,0);
\fill[figorange!20] (1,0) arc[start angle=180,end angle=0,radius=0.5] arc[start angle=180,end angle=360,radius=1] arc[start angle=0,end angle=-180,radius=1.5];
\draw[thick] (1,0) arc[start angle=180,end angle=0,radius=0.5];
\draw[thick] (2,0) arc[start angle=180,end angle=360,radius=1];
\draw[thick] (1,0) arc[start angle=180,end angle=360,radius=1.5];
\foreach \x/\n/\p in {1/a/above left,2/b/above right,4/c/above} {
  \fill (\x,0) circle (1.4pt);
  \node[\p=1pt,font=\footnotesize] at (\x,0) {$\n$};
}
\node[font=\footnotesize,align=center] at (2.5,-2) {$T_{abc}$};
\end{scope}
\end{tikzpicture}
\caption{The map of \Cref{prop:planar}.
(a)~The lower edges, marked~$-$ in the table.
(b)~Pairs of independent semicircles, and the image $T_{abc}$ of a triangle.}
\label{fig:planar}
\end{figure}

On the $2$-face $\Delta(\{a,b,c\})$ of $\Delta(V)$ with $a<b<c$, which we call the triangle $abc$, each level set of $f_1$ is a segment joining the edge $ac$ to the path formed by $ab$ and $bc$.
Extend $f_2$ by linear interpolation on these segments, as illustrated in \Cref{fig:triangle}, where the triangle is drawn with $f_1$ as the horizontal coordinate.
The endpoint values vary continuously and coincide where a segment reduces to a vertex, so this defines a continuous extension.
Thus the triangle image $T_{abc}$ consists of the vertical segments from $E_{ac}$ to $E_{ab}\cup E_{bc}$.
Finally, extend $f_2$ over the faces of dimension at least $3$ by contractibility of $\R$.
The values of $f$ on these faces play no role: for a $3$-vertex candidate center, a face with four vertices arises in~\eqref{eq:blocks} only when $v$ is added to a part containing all of $C$, and then the other part is empty.

We use the following membership test for $T_{abc}$ throughout.
A vertex outside $[a,c]$ lies outside $T_{abc}$.
A vertex in $(a,b)$ lies in $T_{abc}$ exactly when $ab$ and $ac$ have opposite sides, and for a vertex in $(b,c)$ the same test uses $bc$ and $ac$.
Indeed, over each point of $(a,b)\cup(b,c)$, the vertical segment of $T_{abc}$ joins two nonzero heights, which have opposite signs exactly when the corresponding edges have opposite sides.

\begin{figure}[htbp]
\centering
\begin{tikzpicture}[x=1cm,y=1cm,scale=0.66]
\begin{scope}[shift={(0,2.7)}]
\fill[gray!10] (0,0)--(2,1.3)--(5,0)--cycle;
\draw[thick] (0,0)--(2,1.3)--(5,0)--cycle;
\draw[figblue,very thick] (1.2,0)--(1.2,0.780);
\draw[figred,very thick] (3.6,0)--(3.6,0.607);
\foreach \x/\y/\n/\p in {0/0/a/left,2/1.3/b/above,5/0/c/right} {
  \fill (\x,\y) circle (1.6pt);
  \node[\p=1pt,font=\small] at (\x,\y) {$\n$};
}
\node[font=\small,anchor=west] at (6.8,0.5) {$\Delta(\{a,b,c\})$};
\end{scope}
\draw[figblue!50,densely dotted] (1.2,0.980)--(1.2,2.7);
\draw[figred!50,densely dotted] (3.6,-1.497)--(3.6,2.7);
\draw[->,thick] (-1.2,2.5)--(-1.2,0.6) node[midway,left,font=\small] {$f$};
\draw[gray!60] (-0.5,0)--(5.5,0);
\fill[figorange!20] (0,0) arc[start angle=180,end angle=0,radius=1] arc[start angle=180,end angle=360,radius=1.5] arc[start angle=0,end angle=-180,radius=2.5];
\draw[thick] (0,0) arc[start angle=180,end angle=0,radius=1];
\draw[thick] (2,0) arc[start angle=180,end angle=360,radius=1.5];
\draw[thick] (0,0) arc[start angle=180,end angle=360,radius=2.5];
\draw[figblue,very thick] (1.2,-2.135)--(1.2,0.980);
\draw[figred,very thick] (3.6,-2.245)--(3.6,-1.497);
\foreach \x/\n/\p in {0/a/above left,2/b/above right,5/c/above right} {
  \fill (\x,0) circle (1.6pt);
  \node[\p=1pt,font=\small] at (\x,0) {$\n$};
}
\node[font=\small] at (1,1.45) {$E_{ab}$};
\node[font=\small,anchor=west] at (5.3,-0.7) {$E_{bc}$};
\node[font=\small] at (0.1,-1.75) {$E_{ac}$};
\node[font=\small,anchor=west] at (6.8,-1.3) {$T_{abc}$};
\end{tikzpicture}
\caption{The extension of $f$ to a triangle $abc$ with $a<b<c$, where $ab$ is upper and $bc$ and $ac$ are lower.}
\label{fig:triangle}
\end{figure}
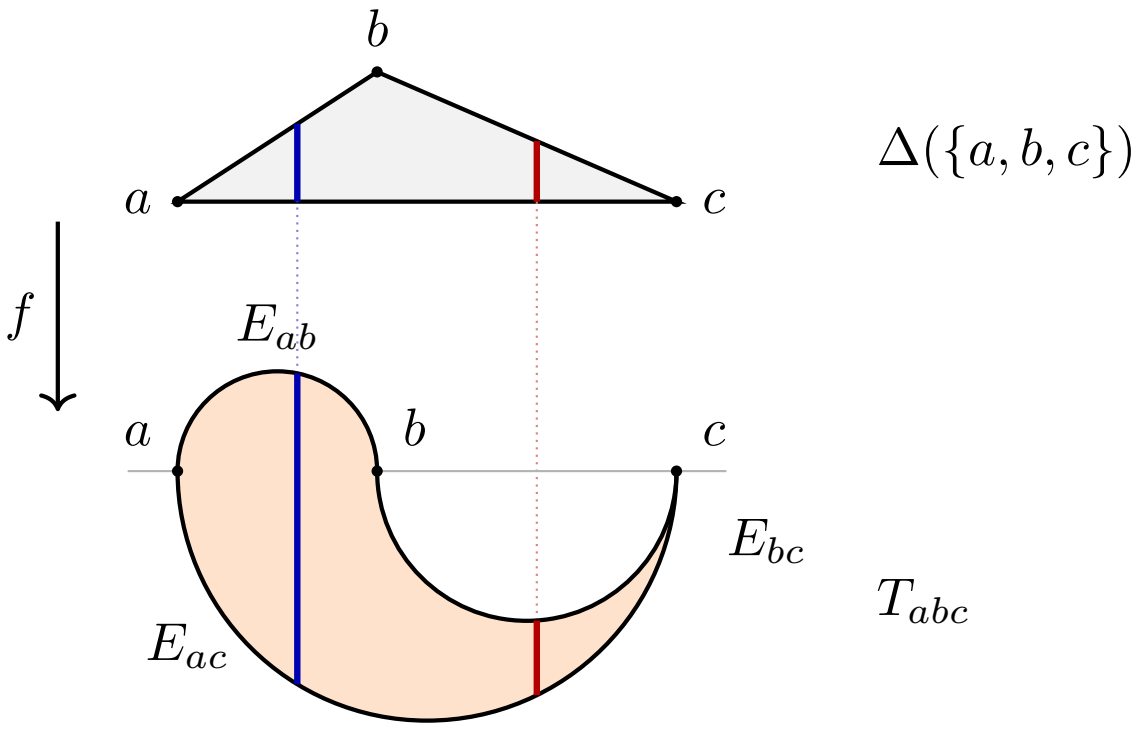

Call the vertices in the opposite half joined to a vertex by an upper or a lower edge its upper or lower neighbors, respectively.
By~\eqref{eq:semicircle-rule}, the indices of the two lower neighbors of $R_j$ are $\max\{1,j-1\}$ and $\min\{4,j+1\}$.
Replacing each index $i$ by $5-i$ gives the two upper neighbors.
Thus the rightmost lower neighbor is nondecreasing in $j$, and the rightmost upper neighbor is nonincreasing in $j$.
Distinct right vertices have distinct neighbor pairs of each side.
Since the rule is symmetric in $i,j$, the neighbor pairs of distinct left vertices are distinct as well.

It remains to show that every candidate center \((C_1,C_2)\) is blocked by some outside vertex.
Since~\eqref{eq:blocks} is symmetric in the two parts, we may order the parts so that the larger one comes first.
Then the candidate center is $(\{a,b,c\},\varnothing)$ or $(\{a,b\},\{c\})$ with $a<b$, and we treat these in turn.

\proofcase{Case 1: $(\{a,b,c\},\varnothing)$.}
Only adding a vertex to the empty part can give two nonempty parts, so any vertex outside $T_{abc}$ blocks the candidate center.
An extreme vertex, $L_1$ or $R_4$, works whenever it is outside the candidate center.
If both extremes are in $\{a,b,c\}$, reflection lets us assume the third vertex is $L_i$.
If $i>2$, then $L_2\notin T_{L_1L_iR_4}$ because $L_1L_i$ and $L_1R_4$ are both upper.
If $i=2$, then all three edges are upper and $L_3\notin T_{L_1L_2R_4}$.

\proofcase{Case 2: $(\{a,b\},\{c\})$ with $a<b$.}
An outside vertex $v$ blocks the candidate center exactly when $E_{ab}$ and $E_{cv}$ are disjoint and $c\notin T_{abv}$.
By reflection, assume $c$ is in the left half.
We distinguish three cases according to the position of $c$ relative to $a$ and $b$.

\proofsubcase{Case 2a: $c<a$.}
Choose a right vertex $v\notin\{a,b\}$ for which $cv$ has the opposite side to $ab$.
Then $E_{ab}$ and $E_{cv}$ are disjoint and $c$ lies to the left of $T_{abv}$.
If no such $v$ exists, then both right vertices of the required side lie in $\{a,b\}$, so $a,b$ are the two lower neighbors of $c=L_i$, since $ab$ is upper.
Take $v=L_{5-i}$, which is an upper neighbor of both $a$ and $b$.
The diameter intervals of $ab$ and $cv$ are disjoint, and $c\notin T_{abv}$ because it lies either to the left of $v$ or between $v$ and $a$ with both $va$ and $vb$ upper.

\proofsubcase{Case 2b: $b<c$.}
All three vertices lie on the left.
If $a\ne L_1$, take $v=L_1$, so $c$ is to the right of $T_{abv}$ and the diameter interval of $cv$ contains that of $ab$.
Otherwise $a=L_1$ and $b\in\{L_2,L_3\}$.
By~\eqref{eq:semicircle-rule}, $a$ and $b$ share a lower neighbor $v$.
The diameter intervals of $ab$ and $cv$ are disjoint, and $c\notin T_{abv}$ because $av$ and $bv$ are both lower.

\proofsubcase{Case 2c: $a<c<b$.}
Suppose first that $b$ is on the left.
Take a lower neighbor $v$ of $c$ that is an upper neighbor of $a$, which exists because $a$ and $c$ have distinct pairs of lower neighbors.
Then $ab$ and $cv$ have opposite sides, while $ab$ and $av$ have the same side.

Now suppose that $b$ is on the right.
Let $b'$ be the other right vertex for which $ab'$ has the same side as $ab$.
Then $c\notin T_{abb'}$, so $b'$ blocks the candidate center unless $b<b'$ and $cb'$ has the same side as $ab$.
In that case $a$ and $c$ are the two neighbors of $b'$ on that side, so the rightmost is $c$.
Let $v$ be the other neighbor of $b$ on the side of $ab$.
By monotonicity of the rightmost neighbor, $v\le c$ if $ab$ is lower, and $v\ge c$ if $ab$ is upper.
Both inequalities are strict because $b$ and $b'$ have distinct neighbor pairs.
In the lower case, $cv$ is upper and $c$ lies outside $T_{abv}$ because $ab$ and $vb$ are both lower.
In the upper case, the diameter interval of $cv$ is contained in that of $ab$, and $c$ lies outside $T_{abv}$ because $ab$ and $av$ are both upper.
\end{proof}


\section{Counterexamples in infinitely many dimensions}
\label{app:family}

We give examples which show that \Cref{conj:KimLew} by Kim and Lew may not hold for all $r\geq2$, even if $d$ is sufficiently large.
We keep the terminology of \Cref{app:counterexample}: a candidate center is an ordered partition $(C_1,\ldots,C_r)$ of a subset $C\subseteq V$ with $\abs{C}=(r-1)(d+1)$, and an outside vertex $v\in V\setminus C$ blocks it if~\eqref{eq:blocks} holds.
Since \Cref{thm:family} holds for every $r\ge2$, it shows that \Cref{conj:KimLew} fails in infinitely many dimensions for every prime power $r$.

\begin{theorem}\label{thm:family}
Let $r\ge2$ and $k\ge2$ with $(r,k)\neq(2,2)$, and define
\begin{equation}\label{eq:parameters}
 d\defeq rk,\qquad s\defeq(r-1)k,\qquad
 \ell\defeq s(s+1)^{r-1}.
\end{equation}
For every finite set $V$ with $n\defeq\abs{V}\ge\ell^8$, there is a continuous map $f\colon\Delta(V)\to\R^d$ that has no universal $((r-1)(d+1))$-vertex center.
\end{theorem}

We outline the construction.
We map the $(s-1)$-skeleton of $\Delta(V)$ into a hyperplane $H$ and the rest of $\Delta(V)$ strictly to one side of $H$.
Then pairwise disjoint faces on a total of $(r-1)(d+1)+1$ vertices can have a common image point only if each of them has exactly $s+1$ vertices (\Cref{lem:height}).
Hence, up to a permutation of the parts, an outside vertex $v$ can fail to block a candidate center $(C_1,\ldots,C_r)$ only if $\abs{C_1}=s$ and $\abs{C_2}=\cdots=\abs{C_r}=s+1$, and then only because $\face{C_1\cup\{v\}},\face{C_2},\ldots,\face{C_r}$ have a common image point.
We control the signed $r$-fold intersection numbers of such $r$-tuples by inserting new $r$-fold points inside small balls near $H$ (\Cref{lem:insertion}).
The Lov\'asz local lemma gives a choice of insertions for which every candidate center of this form has an outside vertex with vanishing intersection number (\Cref{prop:vanishing}).
Finally, for $(r,k)\neq(2,2)$, the global disjunction theorem of Avvakumov, Mabillard, Skopenkov, and Wagner~\cite{AMSW} removes the common image points of every $r$-tuple with vanishing intersection number (\Cref{lem:disjunction}), so the corresponding outside vertex blocks the candidate center.
The figures in this appendix illustrate the constructions in low dimensions, outside the range of \Cref{thm:family}.

\subsection{A height constraint forcing balanced intersections}

Set $H\defeq\R^{d-1}\times\{0\}$, $H_+\defeq\R^{d-1}\times(0,\infty)$, and let $L\defeq\skel_{s-1}\face{V}$ be the $(s-1)$-skeleton of $\face{V}$.
Let $g_0\colon L\to H$ be a generic affine map determined by placing the vertices of $V$ in general position in $H$.
For any $r$ pairwise disjoint faces $\tau_1,\ldots,\tau_r$ of $L$, general position in $H\cong\R^{d-1}$ gives
\begin{equation}\label{eq:low-dimension}
 \sum_{i=1}^r\dim\tau_i-(r-1)(d-1)
 \le r(s-1)-(r-1)(d-1)=-1,
\end{equation}
so $g_0(\tau_1)\cap\cdots\cap g_0(\tau_r)=\varnothing$.
For a map $f$ and pairwise disjoint faces $\sigma_1,\ldots,\sigma_r$, we call a point of $f(\sigma_1)\cap\cdots\cap f(\sigma_r)$ an \emph{$r$-fold point} of $(\sigma_1,\ldots,\sigma_r)$.
Following~\cite{AMSW}, a \emph{global $r$-fold point} of $f$ is an $r$-fold point of some such tuple, so $g_0$ has no global $r$-fold points.
An ordered $r$-tuple of pairwise disjoint faces on $(r-1)(d+1)+1 = r(s+1)$ vertices is called \emph{balanced} if each face has $s+1$ vertices (dimension $s$), and \emph{unbalanced} otherwise.

\begin{lemma}\label{lem:height}
Suppose $g\colon L\to H$ has no global $r$-fold points and an extension $f\colon\face{V}\to\overline{H_+}$ satisfies $f^{-1}(H)=L$.
Then every $r$-tuple $(\sigma_1,\ldots,\sigma_r)$ of pairwise disjoint faces of $\face{V}$ on a total of $(r-1)(d+1)+1$ vertices with a common image point under $f$ is balanced.
\end{lemma}

\begin{proof}
Let $x$ be a common image point under $f$, and suppose $\dim\sigma_i\le s-1$ for some $i$.
Then $\sigma_i\subseteq L$, so $x\in g(\sigma_i)\subseteq H$, and since $f^{-1}(H)=L$, every preimage of $x$ in $\sigma_1,\ldots,\sigma_r$ lies in $L$.
Choosing one such preimage in each $\sigma_j$, the smallest faces of the $\sigma_j$ containing them are pairwise disjoint faces of $L$ whose images under $g$ all contain $x$.
This contradicts the assumption that $g$ has no global $r$-fold points.
Thus $\dim\sigma_i\ge s$ for all $i$.
Since $\sum_{i=1}^r\dim\sigma_i=(r-1)(d+1)+1-r=rs$, equality must hold throughout.
\end{proof}

We record what \Cref{lem:height} leaves to check, for a map $f$ as in the lemma.
Let $(C_1,\ldots,C_r)$ be a candidate center and let $v$ be an outside vertex.
Adding $v$ to $C_j$ gives the faces $\face{C_j\cup\{v\}}$ and $\face{C_i}$ with $i\ne j$, which are pairwise disjoint and have $(r-1)(d+1)+1=r(s+1)$ vertices in total.
By \Cref{lem:height}, their images can have a common point only if each of these faces has $s+1$ vertices.
Up to a permutation of the parts, this is possible only for candidate centers with
\begin{equation}\label{eq:center-pattern}
 \abs{C_1}=s,\qquad \abs{C_2}=\cdots=\abs{C_r}=s+1,
\end{equation}
and then only for $j=1$.
Hence every outside vertex blocks every candidate center not of type~\eqref{eq:center-pattern}.
An outside vertex $v$ blocks a candidate center of this type exactly when $\face{C_1\cup\{v\}},\face{C_2},\ldots,\face{C_r}$ have no common image point.

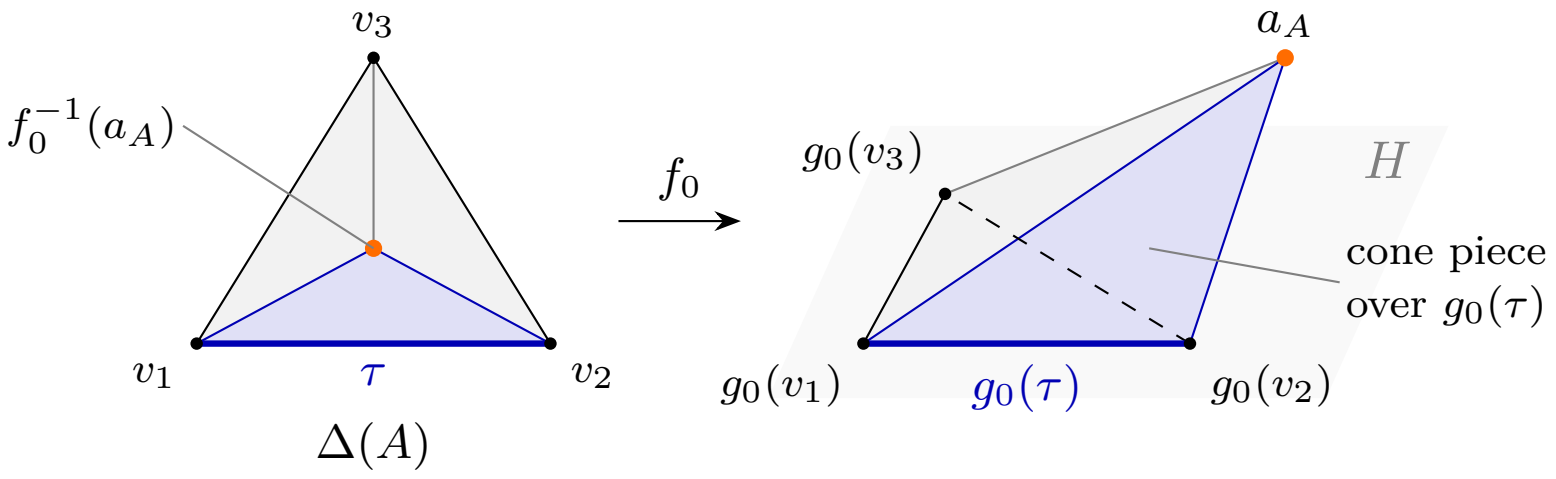
\begin{figure}[htbp]
\centering
\begin{tikzpicture}[scale=0.9]
\coordinate (v1) at (-4.9,0);
\coordinate (v2) at (-2.3,0);
\coordinate (v3) at (-3.6,2.1);
\coordinate (b) at (-3.6,0.7);
\fill[gray!10] (v1)--(v2)--(v3)--cycle;
\fill[figblue!12] (v1)--(v2)--(b)--cycle;
\draw[gray] (b)--(v3);
\draw (v1)--(v3)--(v2);
\draw[figblue] (b)--(v1) (b)--(v2);
\draw[figblue,very thick] (v1)--(v2);
\foreach \p in {v1,v2,v3} \fill (\p) circle (1.3pt);
\fill[figorange] (b) circle (1.8pt);
\node[font=\scriptsize,anchor=north east] at (v1) {$v_1$};
\node[font=\scriptsize,anchor=north west] at (v2) {$v_2$};
\node[font=\scriptsize,anchor=south] at (v3) {$v_3$};
\draw[gray] (b)--(-5.0,1.6) node[anchor=east,font=\scriptsize,black,inner sep=1pt] {$f_0^{-1}(a_A)$};
\node[figblue,font=\footnotesize,below] at (-3.6,0) {$\tau$};
\node[font=\footnotesize] at (-3.6,-0.75) {$\face{A}$};
\draw[-{Stealth[length=5pt]}] (-1.8,0.9)--(-0.9,0.9) node[midway,above,font=\footnotesize] {$f_0$};
\fill[gray!5] (-0.7,-0.4)--(3.4,-0.4)--(4.3,1.6)--(0.2,1.6)--cycle;
\node[gray,font=\small] at (3.85,1.35) {$H$};
\coordinate (p1) at (0,0);
\coordinate (p2) at (2.4,0);
\coordinate (p3) at (0.6,1.1);
\coordinate (a) at (3.1,2.1);
\fill[gray!10] (p2)--(p3)--(a)--cycle;
\fill[gray!10] (p3)--(p1)--(a)--cycle;
\fill[figblue!12] (p1)--(p2)--(a)--cycle;
\draw[gray] (p3)--(a);
\draw[figblue] (p1)--(a) (p2)--(a);
\draw (p3)--(p1);
\draw[dashed] (p2)--(p3);
\draw[figblue,very thick] (p1)--(p2);
\fill[figorange] (a) circle (1.8pt) node[above,font=\footnotesize,black] {$a_A$};
\foreach \p in {p1,p2,p3} \fill (\p) circle (1.3pt);
\node[font=\scriptsize,anchor=north east] at (p1) {$g_0(v_1)$};
\node[font=\scriptsize,anchor=north west] at (p2) {$g_0(v_2)$};
\node[font=\scriptsize,anchor=south east] at (p3) {$g_0(v_3)$};
\node[figblue,font=\footnotesize,below] at (1.2,0) {$g_0(\tau)$};
\draw[gray] (2.1,0.7)--(3.5,0.45) node[anchor=west,font=\scriptsize,black,align=left,inner sep=1pt] {cone piece\\over $g_0(\tau)$};
\end{tikzpicture}
\caption{The cone construction for an $s$-face $\face{A}$, for $(r,k)=(3,1)$ with $A=\{v_1,v_2,v_3\}$.
The face is divided into cones from its barycenter $f_0^{-1}(a_A)$, one over each facet $\tau$.
Its boundary maps into $H$ by $g_0$, and each cone maps affinely onto the cone piece over $g_0(\tau)$ with apex $a_A$.
The cone over $\tau=\face{\{v_1,v_2\}}$ and its image are shaded.}
\label{fig:cone}
\end{figure}

Extend $g_0$ to a map $f_0\colon K\to\overline{H_+}$ on the $s$-skeleton $K\defeq\skel_s\face{V}$ by coning the boundary of each $s$-face $\face{A}$ to a generic point $a_A\in H_+$.
That is, for each facet $\tau$ of $\face{A}$, the map $f_0$ sends the cone over $\tau$ from the barycenter of $\face{A}$ affinely onto the \emph{cone piece} $\conv(g_0(\tau)\cup\{a_A\})$, so that
\[
 f_0(\face{A})=\bigcup_{\tau}\conv\bigl(g_0(\tau)\cup\{a_A\}\bigr)
\]
and $f_0$ maps the interior of $\face{A}$ into $H_+$ (\Cref{fig:cone}).

Fix a total order on $V$ and orient each $s$-face by the increasing order of its vertices, which we call its \emph{increasing orientation}.
Let $(\face{A_1},\ldots,\face{A_r})$ be a balanced tuple.
No $r$-fold point of the tuple under $f_0$ lies in $H$, since $f_0(\face{A_i})\cap H=g_0(\partial\face{A_i})$ and $g_0$ has no global $r$-fold points.
In $H_+$, moving an apex moves every face of its cone containing it in all directions, so for generic apices these faces are in general position.
Each $f_0(\face{A_i})$ is a union of $s+1$ cone pieces, and $r(d-s)=d$.
Hence the tuple has only finitely many $r$-fold points, and each lies in the relative interior of exactly one cone piece $\kappa_i$ of each $\face{A_i}$, where $\kappa_1,\ldots,\kappa_r$ meet transversally.

We assign a sign to such a point $x$ as in~\cite[Section~1.1]{AMSW}.
Orient $\kappa_i$ by $\face{A_i}$ via $f_0$, and orient its normal space $N_i$ so that the orientation of $\kappa_i$ followed by that of $N_i$ is the standard orientation of $\R^d$.\footnote{If $\face{A_i}$ has vertices $v_0<\cdots<v_s$, its increasing orientation is given by the ordered basis $(v_1-v_0,\ldots,v_s-v_0)$.
The cone piece $\kappa_i$ is the image of an $s$-simplex in $\face{A_i}$ on which $f_0$ is an affine isomorphism, and $\kappa_i$ is oriented by pushing this orientation forward along $f_0$.
The normal space $N_i$ is the orthogonal complement of the tangent space of $\kappa_i$.}
By transversality,
\[
 \R^d=N_1\oplus\cdots\oplus N_r,
\]
and $x$ has sign $+1$ if concatenating oriented bases of $N_1,\ldots,N_r$ in this order gives the standard orientation, and $-1$ otherwise.
Write $c_0(A_1,\ldots,A_r)$ for the sum of these signs.

The same definition applies to any piecewise linear (PL) map $f$ under which the $r$-fold points of a balanced tuple are finitely many, each a transverse intersection of the relative interiors of $s$-simplices on which $f$ is affine.
We call the resulting sum of signs the \emph{intersection number} of the tuple under $f$, so $c_0(A_1,\ldots,A_r)$ is the intersection number under $f_0$.

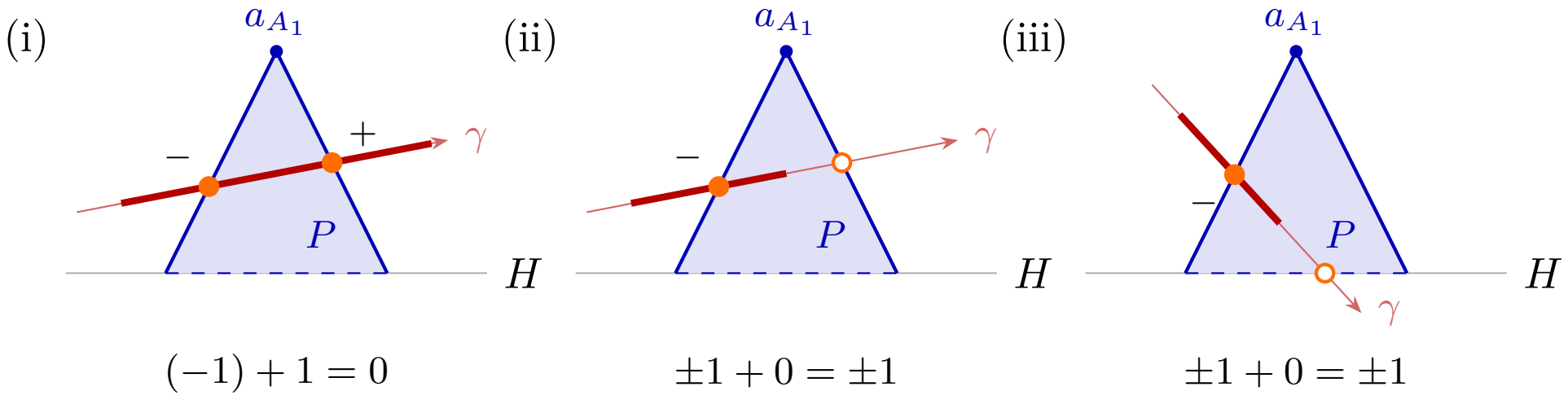
\begin{figure}[htbp]
\centering
\begin{tikzpicture}[x=0.9cm,y=0.9cm]
\foreach \shift/\lab/\lstart/\lend/\pstart/\pend/\res/\sanchor in {
  0/(i)/{(-0.3,0.55)}/{(3.05,1.20)}/{(0.1,0.63)}/{(2.9,1.17)}/{$(-1)+1=0$}/{above left},
  4.6/(ii)/{(-0.3,0.55)}/{(3.05,1.20)}/{(0.1,0.63)}/{(1.5,0.9)}/{$\pm1+0=\pm1$}/{above left},
  9.2/(iii)/{(0.2,1.7)}/{(2.09,-0.36)}/{(0.45,1.43)}/{(1.35,0.45)}/{$\pm1+0=\pm1$}/{below left}} {
\begin{scope}[shift={(\shift,0)}]
  \node[font=\small,anchor=east] at (-0.4,2.1) {\lab};
  \draw[gray!60] (-0.4,0)--(3.4,0) node[right,font=\small,black] {$H$};
  \fill[figblue!12] (0.5,0)--(1.5,2)--(2.5,0)--cycle;
  \path[name path=boundary] (0.5,0)--(1.5,2)--(2.5,0)--cycle;
  \draw[figblue,dashed] (0.5,0)--(2.5,0);
  \draw[figblue,thick,name path=side] (0.5,0)--(1.5,2)--(2.5,0);
  \fill[figblue] (1.5,2) circle (1.5pt) node[above,font=\footnotesize] {$a_{A_1}$};
  \node[figblue,font=\footnotesize] at (1.9,0.35) {$P$};
  \draw[figred!60,-{Stealth[length=4pt]},name path=line] \lstart--\lend node[right,font=\footnotesize] {$\gamma$};
  \draw[figred,ultra thick,name path=piece] \pstart--\pend;
  \filldraw[fill=white,draw=figorange,thick,name intersections={of=line and boundary,name=Y,total=\t}]
    \foreach \i in {1,...,\t} {(Y-\i) circle (2pt)};
  \path[name intersections={of=side and piece,name=X,total=\t}] \pgfextra{\xdef\ntot{\t}};
  \fill[figorange] (X-1) circle (2pt);
  \node[font=\scriptsize,\sanchor] at (X-1) {$-$};
  \ifnum\ntot>1
    \fill[figorange] (X-2) circle (2pt);
    \node[font=\scriptsize,above right] at (X-2) {$+$};
  \fi
  \node[font=\footnotesize] at (1.5,-0.9) {\res};
\end{scope}}
\end{tikzpicture}
\caption{Each choice of fixed pieces in the proof of~\eqref{eq:baseline} contributes at most one point up to sign, drawn schematically in $\aff P$.
The thick red segment is the intersection of the fixed pieces with $\aff P$.
Filled dots are crossings that contribute; hollow dots do not.}
\label{fig:baseline}
\end{figure}

To bound $c_0(A_1,\ldots,A_r)$, note that each $r$-fold point lies in exactly one cone piece of each of $\face{A_2},\ldots,\face{A_r}$.
We show that for each of the $h\defeq(s+1)^{r-1}$ choices of these pieces, the points using them contribute $-1$, $0$ or $1$ to $c_0(A_1,\ldots,A_r)$, which gives
\begin{equation}\label{eq:baseline}
 \abs{c_0(A_1,\ldots,A_r)}\le h.
\end{equation}
Fix such pieces, and let $P$ be the solid $(s+1)$-simplex spanned by $g_0(A_1)$ and the apex $a_{A_1}$.
The side facets of $P$ are the cone pieces of $\face{A_1}$, while the relative interior of its bottom facet, spanned by $g_0(A_1)$ in $H$, is not part of $f_0(\face{A_1})$.
If the fixed pieces meet a side facet, by transversality their common affine space, of dimension $k$, meets $\aff P$ in a line $\gamma$, and the fixed pieces meet $\aff P$ in a segment of $\gamma$.
Orient $\gamma$ by the fixed pieces.
Since $\face{A_1}$ orients the side facets of $P$ as $\partial P$ up to a common sign, all contributing points where $\gamma$ leaves $P$ have the same sign, and those where it enters have the opposite sign.
As $P$ is convex, $\gamma$ crosses $\partial P$ at most twice, entering at one and leaving at the other, so the contribution is $0$ or $\pm1$.
\Cref{fig:baseline} shows the cases, with $P$ drawn as a triangle instead of a tetrahedron as in \Cref{fig:cone}.

\subsection{Changing intersection numbers in a collar}

We now modify $f_0$ near $H$ so that the intersection numbers of balanced tuples can be shifted by prescribed integers.
For each $r$-tuple $U$ of pairwise disjoint facets, we insert $\abs{z_U}$ new $r$-fold points, each created by $r$ disks meeting in a single point inside a small ball near $H$, which shift the intersection number of every balanced tuple whose faces contain these facets by $\pm z_U$.
The insertions preserve $f^{-1}(H)=L$ and the absence of global $r$-fold points on $L$, so \Cref{lem:height} still applies, and the integers $z_U$ are chosen at random in \Cref{prop:vanishing}.

Let $\mathcal{U}$ be the collection of unordered $r$-tuples of pairwise disjoint $s$-element subsets of $V$.
For a balanced tuple $\mathbf{A}=(A_1,\ldots,A_r)$, let $\mathcal{U}(\mathbf{A})$ consist of the tuples formed by choosing one facet of each $\face{A_i}$, identified with its vertex set.

\begin{lemma}\label{lem:insertion}
For every $z=(z_U)_{U\in\mathcal{U}}\in\Z^{\mathcal{U}}$, there is a piecewise linear map $f_z\colon K\to\overline{H_+}$ with $f_z^{-1}(H)=L$ and no global $r$-fold points on $L$.
For each balanced tuple $\mathbf{A}$, the intersection number $c_z(\mathbf{A})$ under $f_z$ is defined and satisfies
\begin{equation}\label{eq:insertion}
 c_z(\mathbf{A})
 = c_0(\mathbf{A})+\sum_{U\in\mathcal{U}(\mathbf{A})}\eta_{\mathbf{A},U}z_U,
 \qquad \eta_{\mathbf{A},U}\in\{-1,1\},
\end{equation}
where the signs $\eta_{\mathbf{A},U}$ do not depend on $z$.
\end{lemma}

\begin{proof}
Translate $f_0$ up by one unit, and attach to each $s$-face $\face{A}$ a boundary collar, that is, a product $\partial\face{A}\times[0,1]$ along its boundary, using the map $(y,t)\mapsto(g_0(y),t)$ on $L\times[0,1]$.
The collars of two $s$-faces sharing a facet meet only along that facet, and their parts over that facet have the same image (\Cref{fig:collar}).
We modify this map only on the prisms $\face{J}\times[0,1]$ over facets $\face{J}$ of $L$, keeping their top and side faces fixed.
Each modification depends only on $J$, so every $s$-face containing $\face{J}$ inherits the same modified prism.

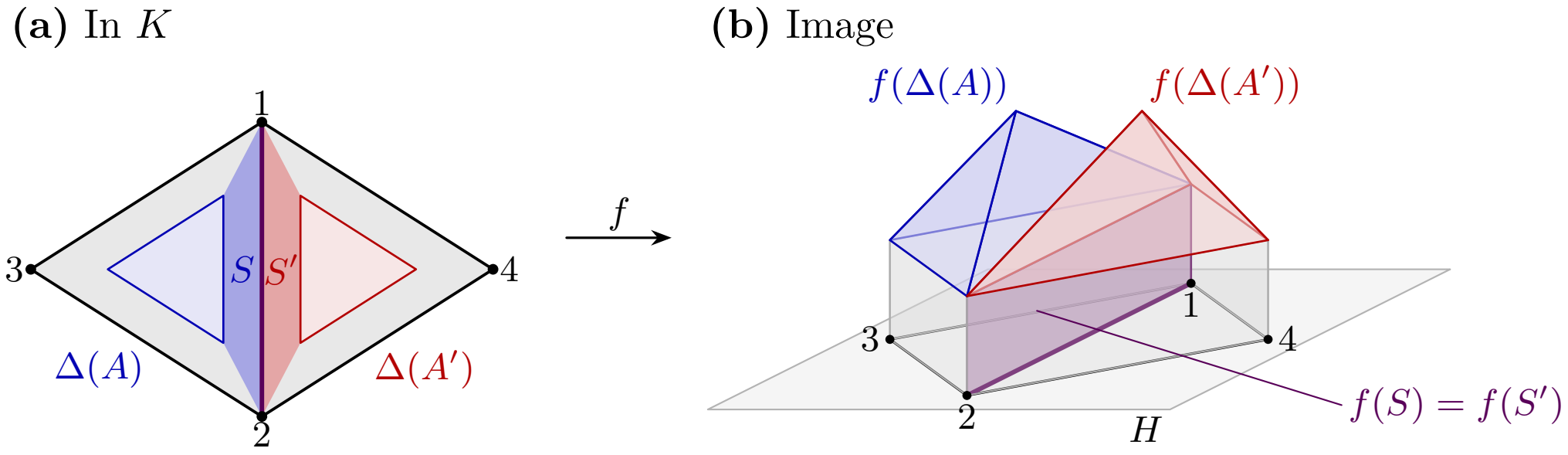
\begin{figure}[htbp]
\centering
\begin{tikzpicture}[
  x=0.9cm,y=0.9cm,line cap=round,line join=round,
  panel title/.style={font=\small,anchor=west,inner sep=0pt},
  diagram label/.style={font=\footnotesize,inner sep=1.5pt}
]
\colorlet{figshared}{figblue!50!figred}
\begin{scope}
\node[panel title] at (-2.4,2.3) {\textbf{(a)} In $K$};
\coordinate (v1) at (0,1.4);
\coordinate (v2) at (0,-1.4);
\coordinate (v3) at (-2.2,0);
\coordinate (v4) at (2.2,0);
\coordinate (a1) at (-0.367,0.7);
\coordinate (a2) at (-0.367,-0.7);
\coordinate (a3) at (-1.467,0);
\coordinate (b1) at (0.367,0.7);
\coordinate (b2) at (0.367,-0.7);
\coordinate (b4) at (1.467,0);
\fill[gray!18] (v1)--(v2)--(v3)--cycle (v1)--(v2)--(v4)--cycle;
\fill[figblue!10] (a1)--(a2)--(a3)--cycle;
\fill[figred!10] (b1)--(b2)--(b4)--cycle;
\fill[figblue!35] (v1)--(v2)--(a2)--(a1)--cycle;
\fill[figred!35] (v1)--(v2)--(b2)--(b1)--cycle;
\draw[figblue,line width=0.5pt] (a1)--(a2)--(a3)--cycle;
\draw[figred,line width=0.5pt] (b1)--(b2)--(b4)--cycle;
\draw[line width=0.7pt] (v1)--(v3)--(v2)--(v4)--cycle;
\draw[figshared,line width=1.1pt] (v1)--(v2);
\foreach \v/\pos/\lab in {v1/above/1,v2/below/2,v3/left/3,v4/right/4}
  \fill (\v) circle (1.3pt) node[diagram label,\pos] {$\lab$};
\node[diagram label,text=figblue] at (-0.19,0) {$S$};
\node[diagram label,text=figred] at (0.19,0) {$S'$};
\node[diagram label,text=figblue] at (-1.55,-0.95) {$\face{A}$};
\node[diagram label,text=figred] at (1.55,-0.95) {$\face{A'}$};
\end{scope}
\draw[-{Stealth[length=5pt]},line width=0.6pt] (2.9,0.3)--(3.9,0.3) node[diagram label,midway,above] {$f$};
\node[panel title] at (4.25,2.3) {\textbf{(b)} Image};
\begin{scope}[xshift=7.0cm,yshift=-0.6cm,x={(0.9cm,0cm)},y={(0.6cm,0.3cm)},z={(0cm,0.85cm)},
  wall/.style={fill=gray!30,fill opacity=0.3,draw=gray!65,line width=0.4pt},
  left cone/.style={fill=figblue!18,fill opacity=0.6,draw=figblue,line width=0.5pt},
  right cone/.style={fill=figred!18,fill opacity=0.6,draw=figred,line width=0.5pt}]
\coordinate (g1) at (0,1.6,0);
\coordinate (g2) at (0,-1.6,0);
\coordinate (g3) at (-1.8,0,0);
\coordinate (g4) at (1.8,0,0);
\coordinate (h1) at (0,1.6,1);
\coordinate (h2) at (0,-1.6,1);
\coordinate (h3) at (-1.8,0,1);
\coordinate (h4) at (1.8,0,1);
\coordinate (pA) at (-0.6,0,2.3);
\coordinate (pB) at (0.6,0,2.3);
\fill[gray!8] (-2.2,-2.0,0)--(2.2,-2.0,0)--(2.2,2.0,0)--(-2.2,2.0,0)--cycle;
\draw[gray!60] (-2.2,-2.0,0)--(2.2,-2.0,0)--(2.2,2.0,0)--(-2.2,2.0,0)--cycle;
\node[diagram label,below left] at (2.2,-2.0,0) {$H$};
\draw[line width=0.6pt] (g1)--(g3)--(g2)--(g4)--cycle;
\draw[wall] (g1)--(g3)--(h3)--(h1)--cycle;
\draw[wall] (g1)--(g4)--(h4)--(h1)--cycle;
\draw[fill=figshared!45,fill opacity=0.75,draw=figshared,line width=0.5pt] (g1)--(g2)--(h2)--(h1)--cycle;
\draw[figshared,line width=1.1pt] (g1)--(g2);
\draw[wall] (g2)--(g3)--(h3)--(h2)--cycle;
\draw[wall] (g2)--(g4)--(h4)--(h2)--cycle;
\draw[left cone] (h1)--(h3)--(pA)--cycle;
\draw[right cone] (h1)--(h4)--(pB)--cycle;
\draw[left cone] (h1)--(h2)--(pA)--cycle;
\draw[right cone] (h1)--(h2)--(pB)--cycle;
\draw[left cone] (h2)--(h3)--(pA)--cycle;
\draw[right cone] (h2)--(h4)--(pB)--cycle;
\foreach \v/\pos/\lab in {g1/below/1,g2/below/2,g3/left/3,g4/right/4}
  \fill (\v) circle (1.1pt) node[diagram label,\pos,outer sep=1pt] {$\lab$};
\draw[figshared,line width=0.4pt] (0,-0.6,0.5)--(2.9,-0.6,-0.45) node[diagram label,right,text=figshared] {$f(S)=f(S')$};
\node[diagram label,above left,text=figblue] at (pA) {$f(\face{A})$};
\node[diagram label,above right,text=figred] at (pB) {$f(\face{A'})$};
\end{scope}
\end{tikzpicture}
\caption{Collars of two $s$-faces $\face{A}$ and $\face{A'}$ sharing the facet $\face{U}$, for $(r,k)=(3,1)$ with $U=\{1,2\}$.
(a) The parts $S$ and $S'$ of their collars over $\face{U}$ meet only along $\face{U}$.
(b) Both parts map onto the wall $g_0(\face{U})\times[0,1]$ below the translated cones.}
\label{fig:collar}
\end{figure}

For each $U=\{U_1,\dots,U_r\}\in\mathcal{U}$, choose $\abs{z_U}$ small PL $d$-balls in $\overline{H_+}$ below height $1$, each shaped like a half-ball whose flat boundary disk lies in $H$, and disjoint from the image of the collars and from all other balls.
Let $B^k\defeq[-1,1]^k$, so that $(B^k)^r=[-1,1]^d$ by~\eqref{eq:parameters}, and let $Q_i\defeq(B^k)^{i-1}\times\{0\}\times(B^k)^{r-i}$ be the coordinate $s$-dimensional cubes, which meet only at the origin.
The union of the $\partial Q_i$ misses a small disk $E$ in $\partial([-1,1]^d)$ around the vertex $(1,\dots,1)$.
Hence some PL homeomorphism from $[-1,1]^d$ onto each ball maps $E$ onto the curved part of its boundary.
It maps every $\partial Q_i$ into the flat boundary disk and the interiors of the $Q_i$ into $H_+$.
\Cref{fig:ball} shows this for $r=2$ and $k=1$.
Inside each ball, the images of the $Q_i$ meet transversally in a single interior point, of sign $\pm1$.

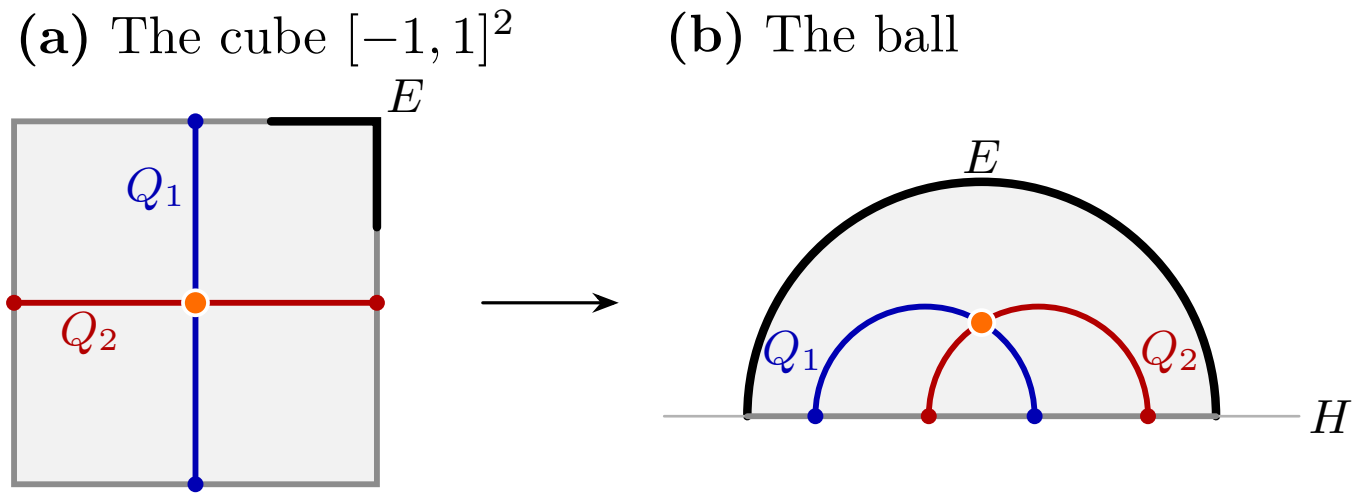
\begin{figure}[htbp]
\centering
\begin{tikzpicture}[
  x=1cm,y=1cm,line cap=round,
  left strand/.style={figblue,line width=1.1pt},
  right strand/.style={figred,line width=1.1pt},
  cap arc/.style={black,line width=1.6pt},
  bottom part/.style={black!45,line width=1.1pt},
  point/.style={fill=figorange,draw=white,line width=0.7pt},
  panel title/.style={font=\small,anchor=west,inner sep=0pt},
  diagram label/.style={font=\footnotesize,inner sep=1.5pt}
]
\pgfmathsetmacro{\cubehalf}{1.2}
\pgfmathsetmacro{\capstart}{5/12*\cubehalf}
\begin{scope}
\node[panel title] at (-\cubehalf,\cubehalf+0.55) {\textbf{(a)} The cube $[-1,1]^2$};
\fill[gray!10] (-\cubehalf,-\cubehalf) rectangle (\cubehalf,\cubehalf);
\draw[bottom part] (\cubehalf,\capstart)--(\cubehalf,-\cubehalf)--(-\cubehalf,-\cubehalf)--(-\cubehalf,\cubehalf)--(\capstart,\cubehalf);
\draw[left strand] (0,-\cubehalf)--(0,\cubehalf);
\draw[right strand] (-\cubehalf,0)--(\cubehalf,0);
\draw[cap arc] (\cubehalf,\capstart)--(\cubehalf,\cubehalf)--(\capstart,\cubehalf);
\fill[figblue] (0,\cubehalf) circle[radius=1.5pt] (0,-\cubehalf) circle[radius=1.5pt];
\fill[figred] (\cubehalf,0) circle[radius=1.5pt] (-\cubehalf,0) circle[radius=1.5pt];
\draw[point] (0,0) circle[radius=2.35pt];
\node[diagram label,above right] at (\cubehalf,\cubehalf) {$E$};
\node[diagram label,text=figblue,left] at (0,0.625*\cubehalf) {$Q_1$};
\node[diagram label,text=figred,below] at (-0.58*\cubehalf,0) {$Q_2$};
\end{scope}
\draw[-{Stealth[length=5pt]},line width=0.6pt] (\cubehalf+0.7,0)--(\cubehalf+1.6,0);
\begin{scope}[xshift=(\cubehalf+4.0)*1cm,yshift=(\cubehalf-1.95)*1cm]
\node[panel title] at (-2.1,2.5) {\textbf{(b)} The ball};
\fill[gray!10] (-1.55,0) arc[start angle=180,end angle=0,radius=1.55]--cycle;
\draw[cap arc] (-1.55,0) arc[start angle=180,end angle=0,radius=1.55];
\draw[gray!60,line width=0.5pt] (-2.1,0)--(2.1,0) node[diagram label,right,black] {$H$};
\draw[bottom part] (-1.55,0)--(1.55,0);
\draw[left strand] (-1.1,0) arc[start angle=180,end angle=0,radius=0.725];
\draw[right strand] (-0.35,0) arc[start angle=180,end angle=0,radius=0.725];
\fill[figblue] (-1.1,0) circle[radius=1.5pt] (0.35,0) circle[radius=1.5pt];
\fill[figred] (-0.35,0) circle[radius=1.5pt] (1.1,0) circle[radius=1.5pt];
\draw[point] (0,0.619) circle[radius=2.35pt];
\node[diagram label,above] at (0,1.55) {$E$};
\node[diagram label,text=figblue] at (-1.25,0.42) {$Q_1$};
\node[diagram label,text=figred] at (1.25,0.42) {$Q_2$};
\end{scope}
\end{tikzpicture}
\caption{The PL homeomorphism in the proof of \Cref{lem:insertion} for $(r,k)=(2,1)$.
The arc $E$ around $(1,1)$ avoids $\partial Q_1\cup\partial Q_2$, and it becomes the upper boundary of the ball.
The rest of the boundary becomes the flat bottom in $H$.}
\label{fig:ball}
\end{figure}

For each ball and each $i\in\{1,\ldots,r\}$, choose an arc in $H$ joining a small $(s-1)$-dimensional patch of $\partial Q_i$ to one of $g_0(\face{U_i})$, as indicated by the dashed arcs in \Cref{fig:insertion}(a).
Choose the patches away from the other disk boundaries or the images of the other faces of $L$, respectively, and use different patches of $g_0(\face{U_i})$ for different balls.
The arcs can be chosen disjoint and away from the other disk boundaries and the images of the other faces of $L$, since these disk boundaries and images are $(s-1)$-dimensional and thus have codimension $d-s=k\ge2$ in $H$.
To join $Q_i$ to its prism by a boundary connected sum, cut off a small $s$-dimensional half-ball at each end of the arc and join the exposed hemispheres by a thin tube, with the new boundary in $H$ and the interior in $H_+$ (\Cref{fig:insertion}(b)).
Each prism, together with its tubes and the attached disks, is again an $s$-ball, and the tubes can be kept disjoint from the rest of the image except at their attaching patches.

\begin{figure}[htbp]
\centering
\begin{tikzpicture}[
  x=0.92cm,y=0.96cm,line cap=round,
  left strand/.style={figblue,line width=1.1pt},
  right strand/.style={figred,line width=1.1pt},
  left page/.style={figblue,line width=0.65pt},
  right page/.style={figred,line width=0.65pt},
  attaching arc/.style={dash pattern=on 2.2pt off 1.4pt,line width=0.7pt},
  attachment/.style={fill=white,line width=0.7pt},
  point/.style={fill=figorange,draw=white,line width=0.7pt},
  panel title/.style={font=\small,anchor=west,inner sep=0pt},
  diagram label/.style={font=\footnotesize,inner sep=1.5pt}
]
\pgfmathsetmacro{\crossheight}{sqrt(0.77^2-0.35^2)}
\def\insertionframe{%
  \fill[gray!10] (1.85,0) arc[start angle=180,end angle=0,radius=1.55]--cycle;
  \draw[gray!70,line width=0.55pt] (1.85,0) arc[start angle=180,end angle=0,radius=1.55];
  \draw[gray!75] (0.12,0)--(6.54,0) node[diagram label,right,black] {$H$};
  \draw[gray!65,densely dashed] (0.12,1.86)--(6.54,1.86);
  \node[diagram label,above,text=black!60] at (3.4,1.86) {height $1$};
  \draw[left page,densely dashed] (1.13,1.86)--(0.43,2.53);
  \draw[left page] (1.13,1.86)--(1.83,2.53);
  \draw[right page] (5.67,1.86)--(4.97,2.53);
  \draw[right page,densely dashed] (5.67,1.86)--(6.37,2.53);
  \node[diagram label,above,text=figblue] at (0.43,2.53) {$A'_1$};
  \node[diagram label,above,text=figblue] at (1.83,2.53) {$A_1$};
  \node[diagram label,above,text=figred] at (4.97,2.53) {$A_2$};
  \node[diagram label,above,text=figred] at (6.37,2.53) {$A'_2$};
}

\begin{scope}
\node[panel title] at (0.12,3.17) {\textbf{(a)} Before attachment};
\insertionframe
\draw[left strand] (1.13,1.86)--(1.13,0);
\draw[right strand] (5.67,1.86)--(5.67,0);
\draw[left strand] (2.28,0) arc[start angle=180,end angle=0,radius=0.77];
\draw[right strand] (2.98,0) arc[start angle=180,end angle=0,radius=0.77];
\draw[figblue,attaching arc] (1.13,0)--(2.28,0);
\draw[figred,attaching arc] (4.52,0)--(5.67,0);
\fill[figblue] (3.82,0) circle[radius=1.45pt];
\fill[figred] (2.98,0) circle[radius=1.45pt];
\draw[figblue,attachment] (1.13,0) circle[radius=2pt] (2.28,0) circle[radius=2pt];
\draw[figred,attachment] (4.52,0) circle[radius=2pt] (5.67,0) circle[radius=2pt];
\node[diagram label,below] at (1.13,-0.06) {$g_0(u_1)$};
\node[diagram label,below] at (5.67,-0.06) {$g_0(u_2)$};
\node[diagram label,text=figblue] at (2.56,0.96) {$Q_1$};
\node[diagram label,text=figred] at (4.24,0.96) {$Q_2$};
\draw[point] (3.4,\crossheight) circle[radius=2.35pt];
\node[diagram label,above] at (3.4,\crossheight+0.05) {$x$};
\end{scope}

\begin{scope}[xshift=6.66cm]
\node[panel title] at (0.12,3.17) {\textbf{(b)} After attachment};
\insertionframe
\draw[figblue!45,densely dotted,line width=0.8pt] (1.13,0.22)--(1.13,0)
  (2.28,0) arc[start angle=180,end angle=163.4,radius=0.77];
\draw[figred!45,densely dotted,line width=0.8pt] (5.67,0.22)--(5.67,0)
  (4.52,0) arc[start angle=0,end angle=16.6,radius=0.77];
\draw[left strand,line join=miter] (1.13,1.86)--(1.13,0.22)--(2.312,0.22)
  arc[start angle=163.4,end angle=0,radius=0.77];
\draw[right strand,line join=miter] (5.67,1.86)--(5.67,0.22)--(4.488,0.22)
  arc[start angle=16.6,end angle=180,radius=0.77];
\fill[figblue] (3.82,0) circle[radius=1.45pt];
\fill[figred] (2.98,0) circle[radius=1.45pt];
\node[diagram label,above,text=figblue] at (1.78,0.28) {tube};
\node[diagram label,above,text=figred] at (5.02,0.28) {tube};
\draw[point] (3.4,\crossheight) circle[radius=2.35pt];
\node[diagram label,above] at (3.4,\crossheight+0.05) {$x$};
\end{scope}
\end{tikzpicture}
\caption{The collar insertion in \Cref{lem:insertion}, for $(r,k)=(2,1)$ with $U_i=\{u_i\}$.
(a) The disks $Q_1$ and $Q_2$ meet at $x$, and the dashed arcs in $H$ join the attaching patches (open circles).
(b) The tubes join each disk to its prism, so both modified prisms contain $x$.
The faces $\face{A_i}$ and $\face{A_i'}$ share the prism over $u_i$.}
\label{fig:insertion}
\end{figure}
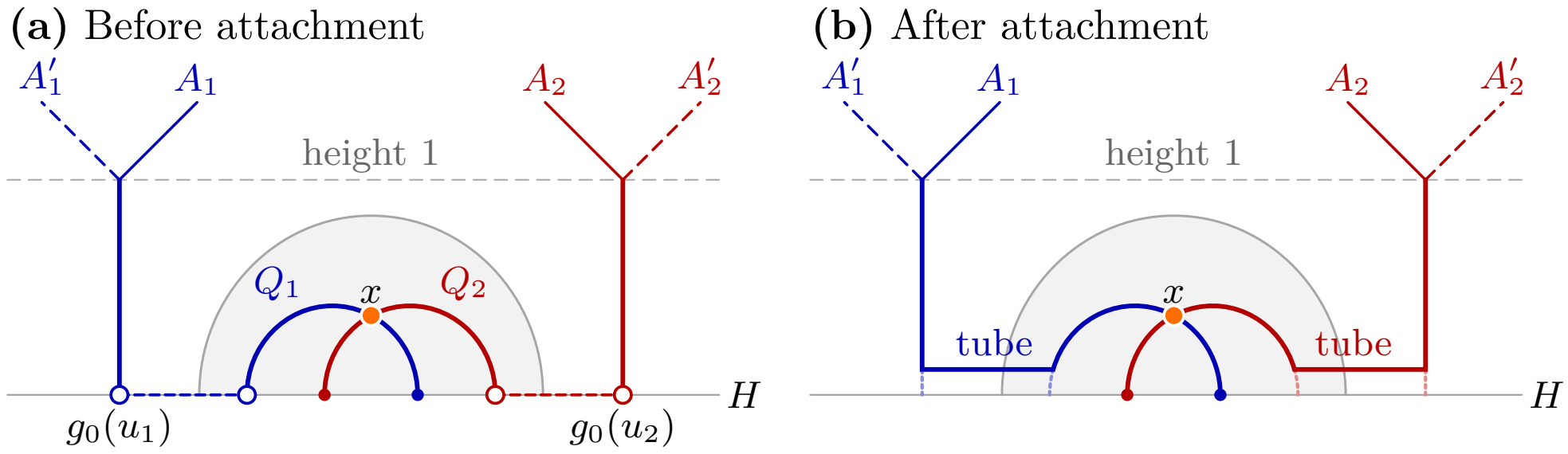

Fix an ordering and orientations of the prisms for each $U$, independently of $\mathbf{A}$, since the $s$-faces sharing a prism may induce opposite orientations on it.
Through the tubes, these orientations induce orientations on the attached disks.
Reversing the orientation induced on one disk reverses the sign of the common point in its ball.
Each tube can induce either orientation.
Indeed, along its arc the tube is determined by a path of $(s-1)$-frames in the $(d-2)$-dimensional normal space of the arc in $H$, starting and ending with frames that span the two patches.
This space of frames is connected since $s-1<d-2$, so the final frame can be chosen with either orientation.
Thus we can arrange that each ball for $U$ contributes a common point of sign $\sgn(z_U)$ in these orientations.

The modified map on $L$ has no global $r$-fold points.
Outside the insertions it agrees with $g_0$, inside the balls the disk boundaries have empty common intersection, and the tube boundaries meet nothing else.

Fix a balanced tuple $\mathbf{A}$ and a ball for $U\in\mathcal{U}$.
Below height $1$, the common point $x$ of this ball lies only on the modified prisms over $\face{U_1},\ldots,\face{U_r}$, since the tubes are disjoint from the rest of the image.
Hence it lies in the image of $\face{A_j}$ exactly when $A_j$ contains some $U_i$.
Each $U_i$ lies in at most one $A_j$, since the $A_j$ are disjoint, and each $A_j$ contains at most one $U_i$, since an $(s+1)$-set cannot contain two disjoint $s$-sets.
Thus $x$ is common to all faces of $\mathbf{A}$ exactly when $U\in\mathcal{U}(\mathbf{A})$, and then the containments $U_{\sigma(j)}\subseteq A_j$ define a bijection $\sigma$.
In this case, the sign of $x$ in the orientations of $\mathbf{A}$ is $\sgn(z_U)\,\eta_{\mathbf{A},U}$, where $\eta_{\mathbf{A},U}\in\{-1,1\}$ depends only on $\sigma$ and on whether $\partial\face{A_j}$ induces on $\face{U_{\sigma(j)}}$ the orientation of its prism, for each $j$.
Summing over the $\abs{z_U}$ balls for $U$ gives the term $\eta_{\mathbf{A},U}z_U$ in~\eqref{eq:insertion}.

Above height $1$ the intersections are those of the translated $f_0$, and at or below height $1$ there are no global $r$-fold points outside the balls by the choice of $g_0$.
Finally, take a subdivision with $L$ a full subcomplex and perturb the free vertices slightly in $H_+$ to obtain general position there.
This preserves $f_z^{-1}(H)=L$ and, by the signs at the isolated common points, the signed count for each tuple.
\end{proof}

\subsection{Probabilistic blocking of all candidate centers}

By the discussion after \Cref{lem:height}, it remains to treat the candidate centers of type~\eqref{eq:center-pattern}, and for each of them only the balanced extension that adds the outside vertex to $C_1$.
We use the asymmetric Lov\'asz local lemma in the following form.

\begin{lemma}[{\cite[Theorem~1.1]{MoserTardos}}]\label{lem:lll}
Let $\mathcal{E}$ be a finite family of events, each determined by a subset of a fixed family of mutually independent random variables, and call two events neighbors if their subsets intersect.
If each $E\in\mathcal{E}$ has a weight $x(E)\in[0,1)$ such that
\[
 \Prob(E)\le x(E)\prod_{E'}\bigl(1-x(E')\bigr),
\]
where $E'$ runs over the neighbors of $E$, then with positive probability no event in $\mathcal{E}$ occurs.
\end{lemma}

\begin{proposition}\label{prop:vanishing}
If $n\ge\ell^8$, there is $z\in\Z^{\mathcal{U}}$ such that every candidate center $(C_1,\ldots,C_r)$ of type~\eqref{eq:center-pattern} has an outside vertex $v$ for which the balanced tuple $(C_1\cup\{v\},C_2,\ldots,C_r)$ has intersection number $c_z(C_1\cup\{v\},C_2,\ldots,C_r)=0$ under the map $f_z$ of \Cref{lem:insertion}.
\end{proposition}

\begin{proof}
We choose $z$ at random and apply \Cref{lem:lll}.
For each candidate center, the intersection numbers of its extensions split into a part shared by all extensions and parts depending on the outside vertex, which are independent for different outside vertices (Step~2).
If the shared part is not too large, each extension has vanishing intersection number with probability bounded below, so among about $n$ outside vertices some vertex succeeds with high probability (Steps~3 and~4), and the local lemma makes this hold for all candidate centers simultaneously (Step~5).

\proofcase{Step 1: Random choice of $z$.}
Recall that $h=(s+1)^{r-1}$ and $\ell=sh$.
Let $\rho\defeq r+\tfrac{1}{4}$.
Since $k\ge2$ and $(r,k)\neq(2,2)$, we have $s=(r-1)k\ge r$ and $s\ge3$, so every candidate center satisfies $\abs{C}+1=r(s+1)\le\ell$, and we have $r^2\le\ell$ and $\ell\ge12$.
Take
\[
 b\defeq\begin{cases}
  1 & \text{if } r=2 \text{ or } (r,k)=(3,2),\\
  \lceil4h^2\log n/\ell\rceil & \text{otherwise}.
 \end{cases}
\]
When $b=1$, the shared part is automatically bounded by $h$, and otherwise $b$ is large enough that the spread of each vertex-dependent part dominates its target.
Choose each $z_U$ independently with distribution $\Bin(2b,\tfrac{1}{2})-b$.

\proofcase{Step 2: Splitting the intersection numbers.}
We separate the part of the intersection number shared by all extensions of a candidate center from the parts depending on the outside vertex.
Fix a candidate center $(C_1,\ldots,C_r)$ of type~\eqref{eq:center-pattern}.
In the increasing orientation, the boundary of $\face{C_1\cup\{v\}}$ induces on $\face{C_1}$ the increasing orientation times $(-1)^{\abs{\{u\in C_1:u<v\}}}$, so this orientation depends on $v$.
In each balanced extension $\mathbf{A}_v\defeq(C_1\cup\{v\},C_2,\ldots,C_r)$, orient the first face so that its boundary induces the increasing orientation on $\face{C_1}$, and keep the original orientations of the other faces.
This changes each intersection number at most by a sign, so it does not affect whether it vanishes, and it makes the signs of the terms using $\face{C_1}$ independent of $v$.
Write $X_C$ for the signed sum of the $h$ terms using $\face{C_1}$, which are the same for all extensions, and $Y_{C,v}$ for the signed sum of the $\ell=sh$ terms using a facet containing $v$.
The variables in each sum are distinct, since the faces of $\mathbf{A}_v$ are disjoint, so different choices of their facets give different tuples $U$.
By~\eqref{eq:insertion}, each $\mathbf{A}_v$ satisfies, in these orientations,
\begin{equation}\label{eq:decomposition}
 c_z(\mathbf{A}_v)=c_0(\mathbf{A}_v)+X_C+Y_{C,v},
\end{equation}
so $c_z(\mathbf{A}_v)=0$ exactly when $Y_{C,v}=-c_0(\mathbf{A}_v)-X_C$.
The variables in $Y_{C,v}$ have $v$ as their only vertex outside $C$, so the sums $Y_{C,v}$ are mutually independent and independent of the variables in $X_C$.
By symmetry of the coefficient distribution, $X_C$ has law $\Bin(2bh,\tfrac{1}{2})-bh$, and each $Y_{C,v}$ has law $\Bin(2m,\tfrac{1}{2})-m$, where $m\defeq b\ell$.

\proofcase{Step 3: Bad events.}
We define the events to be avoided and reduce the bound on the second one to a lower bound on the probability that a single $Y_{C,v}$ hits its target.
Set
\[
 T\defeq\begin{cases}
  h & \text{if } b=1,\\
  \sqrt{\rho bh\log n} & \text{otherwise}.
 \end{cases}
\]
Let $B_C$ be the event $\abs{X_C}>T$ and let $F_C$ be the event that $\abs{X_C}\le T$ and no outside vertex gives an extension with vanishing intersection number.
The event $B_C$ is impossible when $b=1$, and otherwise Hoeffding's inequality~\cite[Theorem~2]{Hoeffding} gives $\Prob(B_C)\le 2n^{-\rho}$.
The central binomial probability satisfies $4^{-m}\binom{2m}{m}\ge 1/(2\sqrt{m})$ by induction, using the ratio $(2m+1)/(2m+2)\ge\sqrt{m/(m+1)}$.
For any integer $a$ with $\abs{a}\le m$, this gives
\[
 \Prob(Y_{C,v}=a)
 = 4^{-m}\binom{2m}{m+\abs{a}}
 = 4^{-m}\binom{2m}{m}\prod_{j=1}^{\abs{a}}\frac{m-j+1}{m+j}
 \ge \frac{1}{2\sqrt{m}}\prod_{j=1}^{\abs{a}}\frac{m-j+1}{m+j}.
\]
Each factor equals $1/(1+x_j)$ with $x_j\defeq(2j-1)/(m-j+1)\le(2j-1)/(m-\abs{a}+1)$.
Hence $\log(1+x)\le x$ and $\sum_{j=1}^{\abs{a}}(2j-1)=a^2$ give
\begin{equation}\label{eq:binomial-estimate}
 \Prob(Y_{C,v}=a)
 \ge \frac{1}{2\sqrt{m}}\exp\!\left(-\frac{a^2}{m-\abs{a}+1}\right).
\end{equation}
Condition on the variables in $X_C$, assuming $\abs{X_C}\le T$.
By~\eqref{eq:decomposition} and~\eqref{eq:baseline}, the target $a_v\defeq-c_0(\mathbf{A}_v)-X_C$ of each $Y_{C,v}$ has $\abs{a_v}\le T+h$.
Let $p$ be a lower bound on $\Prob(Y_{C,v}=a)$ for all integers $a$ with $\abs{a}\le T+h$.
Since the $n-\abs{C}\ge n/2$ sums $Y_{C,v}$ are independent of each other and of the variables in $X_C$, we get $\Prob(F_C)\le(1-p)^{n-\abs{C}}\le\exp(-np/2)$.

\proofcase{Step 4: The hitting probability.}
We show that $p$ can be chosen with $np/2\ge(r+2)\log n$, so that $\Prob(F_C)\le n^{-(r+2)}$.
In the first two cases below we have $b=1$, so $m=b\ell=\ell$, and since $T=h$, it suffices to consider integers $a$ with $\abs{a}\le T+h=2h\le m$.
In these cases $p$ will not depend on $n$, and $n/\log n$ is increasing for $n\ge3$, so it suffices to check $np/2\ge(r+2)\log n$ at $n=\ell^8$.

\proofsubcase{Case $r=2$.}
The exponent $a^2/(m-\abs{a}+1)$ in~\eqref{eq:binomial-estimate} is at most $64/5$ at $s=3$ and at most $4(s+1)/(s-2)\le10$ for $s\ge4$, so we can take $p=e^{-64/5}/(2\sqrt{\ell})$.
At $n=\ell^8$, the required inequality becomes $\ell^{15/2}e^{-64/5}\ge128\log\ell$, which holds for all $\ell\ge12$.

\proofsubcase{Case $(r,k)=(3,2)$.}
Here $s=4$ is too small for the argument of the next case.
We have $\ell=100$ and $\abs{a}\le50$, so we can take $p=4^{-100}\binom{200}{50}>10^{-13}$.
At $n=100^8$, this gives $np/2>500>5\log(100^8)$.

\proofsubcase{Case $r\ge3$ and $(r,k)\ne(3,2)$.}
Here $b>1$, and we have $s\ge6$, $\ell\ge294$, and $\rho/s\le17/24$.
Since $\ell\le h^2$, we have $4h^2\log n\le m\le5h^2\log n$.
Using $T^2/m=(\rho/s)\log n$ and $\abs{a}\le T+h$, we obtain
\[
 \frac{\abs{a}}{m}\le\frac{1}{2h}
 \qquad\text{and}\qquad
 \frac{a^2}{m}\le\frac{\rho}{s}\log n+\frac{9}{10}.
\]
In particular $\abs{a}\le m$.
Set $\alpha\defeq(\rho/s)/(1-1/(2h))$.
Then $a^2/(m-\abs{a}+1)\le\alpha\log n+1$, so~\eqref{eq:binomial-estimate} gives $p\ge n^{-\alpha}/(13h\sqrt{\log n})$.
For $r=3$ we have $s\ge6$ and $h\ge49$, so $\alpha\le11/20$.
For $r\ge4$ we have $h\ge343$, so $\alpha\le71/100$.
Since $h\le\ell/6$, $r+2\le\log\ell$, and $n^{1-\alpha}/(\log n)^{3/2}$ increases for $n\ge\ell^8$, it suffices to check
\[
 \frac{\ell^{8(1-\alpha)-1}}{(\log\ell)^{5/2}}
 \ge \frac{26}{6}\cdot 8^{3/2}
\]
to get $np/2\ge(r+2)\log n$.
The left-hand side increases with $\ell$, and it exceeds $3\cdot10^4$ at $\ell=294$ with $\alpha=11/20$ if $r=3$, and $140$ at $\ell=2058$ with $\alpha=71/100$ if $r\ge4$, while $(26/6)\cdot 8^{3/2}<99$.

Thus in all cases $\Prob(F_C)\le n^{-(r+2)}$.

\proofcase{Step 5: The local lemma.}
We apply \Cref{lem:lll} to the events $B_C$ and $F_C$, each determined by the variables it uses.
We choose weights $x$ such that the neighbors of each event have total weight less than $1/2$.
Then the product in \Cref{lem:lll} is at least $1/2$, so it suffices to show $\Prob(E)\le x(E)/2$ for each event.

Permuting $C_2,\ldots,C_r$ changes intersection numbers at most by a sign, so it does not change the events $B_C$ and $F_C$, and we count each candidate center once up to this permutation.
A variable $z_U$ occurs in at most $rn^{r-1}$ events $B_C$, since one element of $U$ must be $C_1$ and each other element becomes some $C_j$ by adding one vertex.
It occurs in at most $r(1+sn)n^{r-1}\le r(s+1)n^r$ events $F_C$, since $C_1$ may also be obtained from an element of $U$ by replacing one vertex.
Each event uses at most $h+(n-\abs{C})\ell\le n\ell$ variables.

Omit the impossible events $B_C$ when $b=1$, and assign the weights
\[
 x(B_C)=4n^{-\rho}
 \qquad\text{and}\qquad
 x(F_C)=2n^{-(r+2)}.
\]
Every neighbor of an event uses one of its at most $n\ell$ variables.
Hence, by the counts above, the neighbors of type $F_C$ and those of type $B_C$ of any event have total weights at most
\[
 n\ell\cdot r(s+1)n^r\cdot2n^{-(r+2)}\le\frac{2}{\ell^6}
 \qquad\text{and}\qquad
 n\ell\cdot rn^{r-1}\cdot4n^{-\rho}\le\frac{4}{\sqrt{\ell}},
\]
respectively, by $r(s+1)\le\ell$, $r\le\sqrt{\ell}$ and $n\ge\ell^8$.
Thus the neighbors of any event have total weight less than $1/2$, since this total is at most $2/\ell^6$ if $b=1$, and at most $2/\ell^6+4/\sqrt{\ell}$ with $\ell\ge294$ if $b>1$.

By Steps~3 and~4, we have $\Prob(B_C)\le2n^{-\rho}=x(B_C)/2$ and $\Prob(F_C)\le n^{-(r+2)}=x(F_C)/2$.
Hence \Cref{lem:lll} gives a choice of $z$ avoiding every $B_C$ and $F_C$, as required.
\end{proof}

\subsection{Global disjunction and completion of the proof}\label{subsec:disjunction}

We use the following cancellation result of Avvakumov, Mabillard, Skopenkov, and Wagner, stated for our parameters, where $(r-1)k=s$ and $rk=d$ by~\eqref{eq:parameters}.
Global $r$-fold points and their signs are defined as for $\face{V}$, with simplices of the complex in place of faces.
Our map is not in general position along the boundary of the ball, so in the proof of \Cref{lem:disjunction} we also use how the proof of this result modifies the map.

\begin{theorem}[Global Disjunction Theorem~{\cite[Assertion~$(D_{k,r})$ and Theorem~1.11(a), (b)]{AMSW}}]\label{thm:AMSW}
Let $r\ge2$ and $k\ge2$ with $(r,k)\neq(2,2)$.
Let $X$ be a finite $s$-dimensional simplicial complex, let $\Omega$ be a PL $d$-ball, and let $f\colon X\to\Omega$ be a PL map in general position.
Let $\sigma_1,\ldots,\sigma_r$ be pairwise disjoint simplices of $X$, and let $x$ and $y$ be global $r$-fold points of $f$ of opposite signs in
\[
 f(\sigma_1)\cap\cdots\cap f(\sigma_r)\cap\inte\Omega.
\]
Then there is a PL map $f'\colon X\to\Omega$ in general position with the following properties.
\begin{enumerate}
 \item $f'$ agrees with $f$ outside the interiors of $\sigma_1,\ldots,\sigma_r$.
 \item The global $r$-fold points of $f'$, with their signs, are those of $f$ other than $x$ and $y$.
\end{enumerate}
\end{theorem}

Fix $z\in\Z^{\mathcal{U}}$ as in \Cref{prop:vanishing} and take the corresponding $f_z$ from \Cref{lem:insertion}.

\begin{lemma}\label{lem:disjunction}
If $(r,k)\neq(2,2)$, there is a piecewise linear map $f\colon K\to\overline{H_+}$ with $f|_L=f_z|_L$ and $f^{-1}(H)=L$ such that
\begin{equation}\label{eq:geometric-zero}
 c_z(A_1,\ldots,A_r)=0
 \quad\Longrightarrow\quad \bigcap_{i=1}^r f\bigl(\face{A_i}\bigr)=\varnothing
\end{equation}
for every balanced tuple $(A_1,\ldots,A_r)$, where $c_z$ is the intersection number under $f_z$.
\end{lemma}

\begin{proof}
We apply \Cref{thm:AMSW} to $X=K$, whose $s$-faces are its top-dimensional simplices.
Since $f_z^{-1}(H)=L$, we can choose $R>0$ so large that $f_z$ maps the interiors of all $s$-faces into the open box
\[
 W\defeq(-R,R)^{d-1}\times(0,R).
\]
Let $\Omega$ be the closure of $W$.
Then $f_z$ maps $K$ into the PL $d$-ball $\Omega$, and it is in general position in $W$ by construction.

\Cref{thm:AMSW} does not apply directly, for two reasons.
First, $f_z$ is not in general position along $H$, which contains the bottom face of $\Omega$.
Second, the theorem does not keep the interiors of the $s$-faces away from $H$.
Both points are settled by its proof in~\cite[Section~2.1]{AMSW}.
That proof changes $f$ only on disks in the interiors of $\sigma_1,\ldots,\sigma_r$, and it maps these disks into small regular neighborhoods of embedded $2$-disks.
It uses general position only near these $2$-disks.
Each such $2$-disk is bounded by a loop in the images of the interiors of $\sigma_1,\ldots,\sigma_r$.
If these images lie in the convex open set $W$, then the $2$-disks and their neighborhoods can be chosen in $W$.
Hence the conclusion of \Cref{thm:AMSW} holds if $f$ is only in general position in $W$, rather than in all of $\Omega$, maps the interiors of all $s$-faces into $W$, and has $x,y\in W$.
Then $f'$ again has the first two properties.

Since $f_z$ has no global $r$-fold points on $L$, all its global $r$-fold points lie in $W$.
For a balanced tuple with $c_z=0$, these points split into pairs of opposite signs.
We cancel these pairs one at a time, for every such tuple.
Before each cancellation, the current map is in general position in $W$, sends the interiors of all $s$-faces into $W$, and agrees with $f_z$ on $L$, so all its global $r$-fold points lie in $W$, and the weaker form of \Cref{thm:AMSW} above applies and preserves these properties.
Each cancellation keeps all other global $r$-fold points with their signs and creates no new ones, so after finitely many steps the resulting map $f$ satisfies~\eqref{eq:geometric-zero}.
All modifications take place in $W\subseteq H_+$ on the interiors of $s$-faces, so $f$ agrees with $f_z$ on $L$ and satisfies $f^{-1}(H)=L$.
\end{proof}

\begin{proof}[Completion of the proof of \Cref{thm:family}]
Extend the map $f$ of \Cref{lem:disjunction} from $K=\skel_s\face{V}$ inductively to all faces $\sigma$ of dimension at least $s+1$ by coning $\partial\sigma$ to a point $a_\sigma\in H_+$.
Since every $a_\sigma$ lies in $H_+$, the resulting map $f\colon\face{V}\to\overline{H_+}$ still satisfies $f^{-1}(H)=L$, and $f|_L=f_z|_L$ has no global $r$-fold points by \Cref{lem:insertion}.
Thus \Cref{lem:height} applies to $f$.

By the discussion after \Cref{lem:height}, every candidate center not of type~\eqref{eq:center-pattern} is blocked by every outside vertex.
Let $(C_1,\ldots,C_r)$ be a candidate center of type~\eqref{eq:center-pattern}.
It is blocked by any outside vertex $v$ for which $\face{C_1\cup\{v\}},\face{C_2},\ldots,\face{C_r}$ have no common image point.
\Cref{prop:vanishing} gives an outside vertex $v$ with $c_z(C_1\cup\{v\},C_2,\ldots,C_r)=0$, so this extension has no common image point by \Cref{lem:disjunction}, and $v$ blocks the candidate center.
Thus every candidate center is blocked, and $f$ has no universal $((r-1)(d+1))$-vertex center.
\end{proof}

\section{Proof of the rounding lemma}\label{app:rounding-proof}

The proof of \Cref{lem:general-round} combines Mendelson's partial coloring theorem~\cite[Theorem~3.5]{Men}, iterated on the uncolored sites, with Doerr's passage from two colors to $\abs{A}$ colors~\cite[Lemma~5]{Doerr}.
On a restriction to $m$ sites, the right-hand side of~\eqref{eq:general-packing} is of order $m$ at Hamming scale $h=m^{1-1/k}$, whose Euclidean counterpart $\sqrt{h}=m^{1/2-1/(2k)}$ bounds the entropy integral, and these scales sum to $O(\rerr)$ over the iteration.
Beyond the two-color setting of~\cite[Theorem~1.2]{MatousekHalfspaces}, the real-valued corrections are handled by weighting each row according to $u_g$, and the size of $\cF$ matters only below a cutoff scale.

\begin{proof}[Proof of \Cref{lem:general-round}]
The correction to an indicator is supported on $u_g$ vertices. We first scale each row so that the Euclidean norms of all corrections have a common bound. Put $B\defeq\rerr^{3/2}$. For each word let $w_g$ be the largest
power of two at most $(1+u_g/B)^{-1}$. Then
$w_g\sqrt{u_g}\le\sqrt{B}$ and $1/w_g\le2(1+u_g/B)$.

On any $m$ coordinates consider the restrictions of all $w_gR_{g,a}$
together with zero. Let $P(\tau)$ be their Euclidean packing number.
For $\tau>C\sqrt{B}$ and a fixed weight $w$, a $\tau$-packing of rows
gives a Hamming packing of their underlying sets at distance $h=\tau^2/(4w^2)$. Indeed each weighted correction has norm at most $\sqrt{B}$, so the weighted indicators are at least $\tau-2\sqrt{B}\ge\tau/2$ apart. Since $u_gw^2\le B$,
the condition $u_g\le\eta h$ in \eqref{eq:general-packing} holds for
large $C$. All rows with $2w\sqrt{m}<\tau/2$ together with zero
contribute at most one point. For each remaining weight $h\le4m$;
when $h>m$ at most one point occurs and $m/h\ge1/4$. Summing the
bound over weights, using $\sum_w w^{2k}=O(1)$, gives
\[
 P(\tau)\lesssim 1+(m/\tau^2)^k
             \max\{1,m^{1-1/k}/\tau^2\}^{E}.
\]
For smaller $\tau$ we use $P(\tau)\le1+\abs{A}\abs{\cF}$.

By Mendelson's partial coloring theorem~\cite[Theorem~3.5]{Men}, we can assign signs to at least $m/4$ coordinates with discrepancy bounded by a constant times an entropy integral. Its integrand is bounded above by
\[
 \begin{cases}
 \sqrt{\log(eP(\tau)/m)},& P(\tau)\ge m,\\
 C\exp(-c\sqrt{m/P(\tau)}),& P(\tau)<m.
 \end{cases}
\]
Put $\rho\defeq m^{1/2 - 1/(2k)}$. Below $C\sqrt{B}$ the entropy integrand is $O(\log(en))$.
Above that cutoff, for $\tau\le\rho$ the packing bound gives
$P(\tau)/m\lesssim(\rho/\tau)^{2(k+E)}$, so the integrand is
$O(\sqrt{1+\log(\rho/\tau)})$. For $\tau\ge\rho$, up to the diameter
$4\sqrt{m}$, it gives $P(\tau)/m\lesssim(\rho/\tau)^{2k}$.
Here the integrand is $O(\exp[-c(\tau/\rho)^k])$ after increasing
the implied constant on $\rho\le\tau\le C'\rho$. Both latter integrals are $O(\rho)$ by substituting $\tau=\rho x$. The discrepancy at this step is therefore $O(m^{1/2 - 1/(2k)}+\sqrt{B}\log(en))$, also for bounded $m$ by adjusting the constant.

Iterate on the uncolored coordinates. Since their numbers decrease geometrically, the terms $m^{1/2 - 1/(2k)}$ sum to $O(\rerr)$, and there are only $O(\log(en))$ terms $\sqrt{B}\log(en)$. Hence on every subset one can choose signs with signed sum $O(\rerr+\sqrt{B}\log^2(en))=O(\rerr)$ on every weighted row. Thus the matrix of weighted rows has hereditary two-color discrepancy $O(\rerr)$. By Doerr~\cite[Lemma~5]{Doerr}, its discrepancy in $\abs{A}$ colors is $O_{\abs{A}}(\rerr)$. Dividing by $w_g$ gives the assertion.
\end{proof}

\section{Finite rainbow bounds}\label{app:finite}

\begin{proposition}\label{prop:colored-finite}
Let $f\colon\Delta(V)\to\R^d$ be continuous on $N$ classes of $r$ vertices each. Put $m\defeq(r-1)d$, and let $q\ge r$ be any prime power. A rainbow partition tolerating $t$ deletions exists under each of the following conditions.
\begin{align}
 t&< N/r-2\sqrt{Nm}\log(eN/m) &&\text{(whole classes, equal coefficients)},\label{eq:colored-equal-finite}\\
 t&< p_rN-\sqrt{Nr\tvk}\log(erN/\tvk) &&\text{(whole classes)},\label{eq:colored-ordinary-finite}\\
 t&< N-r\sqrt{Nr\tvk}\log(erN/\tvk) &&\text{(individual vertices)}.\label{eq:colored-vertex-finite}
\end{align}
The first inequality assumes that $r$ is a prime power and $N\ge m+1$. The other two assume $rN\ge\tvk+1$.
\end{proposition}

\begin{proof}
For \eqref{eq:colored-equal-finite}, write $r=p^a$ and index each color class by $G\defeq(\Z/p\Z)^a$ as $C_u=\{v_{u,h}:h\in G\}$.
A tuple of shifts $s_u\in G$ defines the rainbow partition whose part $h$ contains $v_{u,h-s_u}$ for each $u\in[N]$.
Call a partial shift assignment $s\in(G\cup\{*\})^{[N]}$ bad if there are no coefficients $\lambda_u\ge0$, summing to $1$ and vanishing whenever $s_u=*$, such that the points $f\bigl(\sum_{u:s_u\ne *}\lambda_u v_{u,h-s_u}\bigr)$ ($h\in G$) all coincide.
On any $(m+1)$-element color subset $W\subseteq[N]$, applying~\eqref{eq:obstruction} to the $G$-equivariant map $\Phi_h\bigl(\sum_{u\in W}\lambda_u(u,s_u)\bigr)\defeq f\bigl(\sum_{u\in W}\lambda_u v_{u,h-s_u}\bigr)$ shows that some shift assignment on $W$ is good, and any extension of it remains good (by setting new coefficients to zero).
Thus the bad partial assignments fully $r$-shatter no $(m+1)$-set of colors.

By \Cref{lem:avoidance}, there is an avoidance net on $[N]$ of size at most $B_{r,m}(N)$.
\Cref{lem:agreement-tail} applied with the $N$ colors as sites and the shift alphabet $G$, together with~\eqref{eq:net-entropy}, gives a shift vector agreeing with every net member on at least $N/r-2\sqrt{Nm}\log(eN/m)$ colors.
Any color deletion destroying the equal-coefficient intersection must delete all agreements with some net member, proving~\eqref{eq:colored-equal-finite}.

For \eqref{eq:colored-ordinary-finite} and \eqref{eq:colored-vertex-finite}, let $\cH\subseteq([r]\cup\{*\})^V$ be the family of bad partial \emph{vertex} labelings from \Cref{sec:bad-net}; by \Cref{lem:bad-net}\ref{it:bad-net-net}, it admits an avoidance net $\cF\subseteq[r]^V$ of size $\abs{\cF}\le B$, where $B\defeq B_{r,\tvk}(rN)$.
Independently for each color class $C_u$, choose a uniformly random bijection $\chi|_{C_u}\colon C_u\to[r]$.
For each $g\in\cF$ and $u\in[N]$, set
\[
 X_{u,g}\defeq\abs[\big]{\{x\in C_u:\chi(x)=g(x)\}},\qquad
 Z_{u,g}\defeq\ind{X_{u,g}>0}.
\]
Variables from distinct color classes are independent, with $0\le X_{u,g}\le r$ and $\Ex[X_{u,g}]=1$.
Moreover, $\Ex[Z_{u,g}]\ge p_r$ by Sober\'on's permutation lemma~\cite[Lemma~4.3]{SoberonRandom} (the minimum probability that a random bijection agrees somewhere with a prescribed function is attained when the function is itself a bijection).
By Hoeffding's inequality~\cite[Theorem~2]{Hoeffding},
\[
 \Prob\!\left(\sum_{u=1}^N Z_{u,g}<p_rN-a\right)\le e^{-2a^2/N},\qquad
 \Prob\!\left(\sum_{u=1}^N X_{u,g}<N-ra\right)\le e^{-2a^2/N}.
\]
Setting $a=\sqrt{(N/2)\log(2B)}\le\sqrt{Nr\tvk}\log(erN/\tvk)$ (by~\eqref{eq:net-entropy}) and taking a union bound over $g\in\cF$ gives rainbow partitions satisfying $\sum_u Z_{u,g}\ge p_rN-a$ and $\sum_u X_{u,g}\ge N-ra$ for all $g\in\cF$, respectively.
Any deletion destroying the intersection produces a bad partial labeling avoided by some $g\in\cF$, so all agreements $\chi(x)=g(x)$ must be deleted---requiring at least $\sum_u Z_{u,g}$ whole colors or at least $\sum_u X_{u,g}$ individual vertices, respectively.
\end{proof}

\end{document}